\documentclass[11pt, reqno]{amsart}
\usepackage{pifont}
\usepackage{geometry}
\usepackage{titletoc}
\usepackage{amssymb,mathrsfs}

\usepackage{amsmath}
\usepackage{enumitem} 
\usepackage{mathtools} 
\usepackage[table]{xcolor} 
\usepackage[all]{xy} 
\usepackage{tikz} 
\usepackage{tikz-cd}
\usepackage{indentfirst} 
\usepackage[english]{babel} 
\usepackage{needspace}
\usepackage{setspace} 

\usepackage[colorlinks,linkcolor=red,anchorcolor=green,citecolor=blue]{hyperref} 
\hypersetup{linktocpage = true} 

\usepackage{rotating} 

\usepackage{ytableau} 
\usepackage{longtable} 
\newcolumntype{M}[1]{>{\centering\arraybackslash}m{#1}} 

\allowdisplaybreaks
\usepackage{fancyhdr}

\newcommand\cA{{\mathcal A}}
\newcommand\cB{{\mathcal B}}
\newcommand\cC{{\mathcal C}}
\newcommand\cD{{\mathcal D}}
\newcommand\cE{{\mathcal E}}

\newcommand\cH{{\mathcal H}}

\newcommand\cL{{\mathcal L}}

\newcommand\cP{{\mathcal P}}

\newcommand\cR{{\mathcal R}}

\newcommand\cU{{\mathcal U}}
\newcommand\cV{{\mathcal V}}

\theoremstyle{plain}
\newtheorem{thm}{Theorem}[section]
\newtheorem{lemma}[thm]{Lemma}
\newtheorem{prop}[thm]{Proposition}
\newtheorem{cor}[thm]{Corollary}
\newtheorem{defn}[thm]{Definition}

\theoremstyle{definition}
\newtheorem{example}[thm]{Example}
\newtheorem{remark}[thm]{Remark}
\newtheorem*{remark*}{Remark}

\newcommand{\btheorem}{\begin{thm}}
    \newcommand{\etheorem}{\end{thm}}
\newcommand{\bproposition}{\begin{prop}}
    \newcommand{\eproposition}{\end{prop}}
\newcommand{\bdefinition}{\begin{defn}}
    \newcommand{\edefinition}{\end{defn}}
\newcommand{\bcorollary}{\begin{cor}}
    \newcommand{\ecorollary}{\end{cor}}
\newcommand{\bproof}{\begin{proof}}
    \newcommand{\eproof}{\end{proof}}
\newcommand{\bremark}{\begin{remark}}
    \newcommand{\eremark}{\end{remark}}
\newcommand{\eexample}{\end{example}}
\newcommand{\bexample}{\begin{example}}

\newcommand{\elemma}{\end{lemma}}
\newcommand{\blemma}{\begin{lemma}}

\newcommand{\Div}{\operatorname{Div}}

\renewcommand{\phi}{\varphi}

\newcommand{\beq}{\begin{equation}}
\newcommand{\eeq}{\end{equation}}
\newcommand{\ee}{\end{eqnarray*}}
\newcommand{\be}{\begin{eqnarray*}}

\newcommand{\bd}{\begin{enumerate}}
    \newcommand{\ed}{\end{enumerate}}

\newcommand{\R}{{\mathbb R}}

\newcommand{\ov}[1]{\overline{#1}}

\newcommand{\Ric}{\mathrm{Ric}}

\newcommand{\tr}{\mathrm{tr}}

\newcommand{\sgn}{\mathrm{sgn}}

\setlist[itemize]{leftmargin=*}
\setlist[enumerate]{leftmargin=*}

\numberwithin{equation}{section} 

\newcommand{\proofstep}[2]{%
  \par\Needspace{5\baselineskip}\addvspace{10pt}%
  \noindent\textbf{Step #1.}\enspace\textit{#2.}\par\nobreak
  \noindent\ignorespaces}

\renewcommand{\leftmark}{{\scriptsize Rigidity for the critical $p$-Laplace equation with a subharmonic coefficient}}

\title{Rigidity for the critical $p$-Laplace equation \\with a subharmonic coefficient}

\subjclass[2020]{53C21, 35J92, 35B33, 58J05}
\keywords {critical $p$-Laplace equation, subharmonic coefficient, Ricci curvature, rigidity}

\author[J. He]{Jie He}
\address{College of Mathematics and Physics, Beijing University of Chemical Technology, Beijing 100029, China}
\email{hejie@amss.ac.cn}

\author[L. Sun]{Linlin Sun}
\address{School of Mathematics and Computational Science, Xiangtan University, Xiangtan 411105, China}
\email{sunll@xtu.edu.cn}

\author[Y. Wang]{Youde Wang}
\address{School of Mathematics and Information Sciences, Guangzhou University, Guangzhou 510006, China}
\address{State Key Laboratory of Mathematical Sciences (SKLMS), Academy of Mathematics and Systems Science, Chinese Academy of Sciences, Beijing 100190, China}
\address{School of Mathematical Sciences, University of Chinese Academy of Sciences, Beijing 100049, China}
\email{wyd@math.ac.cn}

\author{Guodong Wei}

\address{School of Mathematics (Zhuhai), Sun Yat-Sen University,
Zhuhai, Guangdong, 519082, China}
\email{weigd3@mail.sysu.edu.cn}

\newcommand{\ip}[2]{\langle #1,#2\rangle}
\newcommand{\en}{\cE}
\newcommand{\cJ}{{\mathcal J}}

\renewcommand{\Div}{\operatorname{div}}
\providecommand{\fint}{\mathop{\ooalign{$\int$\cr\hfil$-$\hfil\cr}}\nolimits}
\begin{document}

\begin{abstract}
We study the rigidity and classification of positive weak solutions of
the critical equation $-\Delta_p u=K u^{p^*-1}$ on a complete noncompact
Riemannian manifold $(M^n,g)$ with nonnegative Ricci curvature, where
$1<p<n$ and $p^*=np/(n-p)$. Suppose that $K\in C^2(M)$ is nonnegative
and subharmonic, with $K\not\equiv0$. We show that $K$ is constant,
$(M^n,g)$ is isometric to $\R^n$ and $u$ is an Aubin--Talenti bubble.

\end{abstract}

\maketitle

\medskip
\section{Introduction}\label{sec:result}\label{sec:reduction}

In this article, we are concerned with the rigidity and classification
of positive solutions to the following quasilinear elliptic equation
on a complete noncompact Riemannian manifold $(M^n,g)$,
\begin{equation}\label{eq:pde}
              -\Delta_p u=K u^{p^*-1},
       \qquad 1<p<n,\qquad p^*=\frac{np}{n-p},
\end{equation}
where $K\in C^2(M)$ is the potential function and
\[
       \Delta_p u=\Div\bigl(|\nabla u|^{p-2}\nabla u\bigr).
\]
When $p=2$, \eqref{eq:pde} reduces to the critical semilinear equation
\begin{equation}\label{eq:semilinear}
                   -\Delta u=K u^{\frac{n+2}{n-2}} .
\end{equation}
On $\R^n$, this equation arises in the problem of prescribing the
scalar curvature of a metric conformal to the Euclidean metric.

When $M=\R^n$ and $K\equiv1$, the positive solutions of
\eqref{eq:semilinear} were classified by Caffarelli, Gidas, and
Spruck \cite{GidasRemove}. For the critical $p$-Laplace equation,
the functions
\[
       u(x)=\bigl(a+b|x-x_0|^{\frac{p}{p-1}}\bigr)^{-\frac{n-p}{p}}
\]
solve \eqref{eq:pde} with $K\equiv1$ provided $a,b>0$ and
\[
        n\left(\frac{n-p}{p-1}\right)^{p-1}ab^{p-1}=1.
\]
An important question in the classification of positive solutions
is whether one can dispense with the finite energy assumption
\[
       \int_{\R^n}|\nabla u|^p\,dx+\int_{\R^n}u^{p^*}\,dx<\infty.
\]
We refer the reader to Catino, Monticelli, and Roncoroni \cite{CMR}
and Ou \cite{Ou} for results in this direction.

On a complete noncompact Riemannian manifold with nonnegative
Ricci curvature, one may further ask whether the existence of a
positive solution forces the manifold to be isometric to $\R^n$.
For $p=2$ and $K\equiv1$, Ciraolo, Farina, and Polvara \cite{CFP}
proved this rigidity result in dimensions three, four and five
without any assumption at infinity. For general $p$, Sun and Wang
\cite{SW} studied this problem by means of the $P$-function method.
Recently, He, Sun, and Wang \cite[Theorem~1.1]{HSW} obtained the
following result.

\btheorem[\textup{\cite{HSW}}]\label{thm:HSW}
Let $(M^n,g)$ be a complete, connected, noncompact Riemannian
manifold without boundary and with nonnegative Ricci curvature.
Let $1<p<n$. If
\[
                   -\Delta_p u=u^{p^*-1}\quad\text{on }M
\]
admits a positive weak solution, then $(M^n,g)$ is isometric to
$\R^n$ and $u$ is an Aubin--Talenti bubble.
\etheorem

For a variable potential, Catino and Monticelli
\cite[Theorems~1.8 and~1.9]{CM} studied \eqref{eq:semilinear} under
the assumptions
\begin{equation}\label{eq:potential}
              K\ge0,\qquad K\not\equiv0,\qquad \Delta K\ge0
              \quad\text{on }M .
\end{equation}
For instance, if $u$ has finite energy, they obtained the constancy
of $K$ and the Euclidean rigidity of $M$ under either of the conditions
\[
       K(x)\le C(1+r(x)^2),\qquad
       |\nabla K(x)|\le \frac{C}{r(x)}K(x)
\]
outside a compact set, where $r(x)$ denotes the distance from $x$
to a fixed point of $M$. They also gave pointwise conditions on
$u$ and $K$ in place of the finite energy assumption.
For related results we refer to Si and the present author \cite{SiWei}.

For $p=2$, the present author obtained the following result
without any assumption on the energy of $u$ or on the behavior
of $u$ and $K$ at infinity.

\btheorem[Theorem~1.4 in \textup{\cite{WeiLaplace}}]\label{thm:semilinear}
Let $(M^n,g)$, $n\geq3$, be a complete, connected, noncompact
Riemannian manifold without boundary and with nonnegative Ricci
curvature. Suppose that $K\in C^2(M)$ satisfies
\[
       K\geq0,\qquad K\not\equiv0,\qquad \Delta K\geq0
                  \quad\text{on }M .
\]
If the equation
\[
              -\Delta u=K u^{\frac{n+2}{n-2}}\quad\text{on }M
\]
admits a positive weak solution $u\in W_{\mathrm{loc}}^{1,2}(M)$,
then $K\equiv K_0$ for some constant $K_0>0$ and $(M^n,g)$ is
isometric to $\R^n$. Moreover, under this isometry,
\[
        u(x)=\frac{1}{\bigl(a+b|x-x_0|^2\bigr)^{\frac{n-2}{2}}},
                    \qquad x\in\R^n ,
\]
where $x_0\in\R^n$ is the unique maximum point of $u$ and
$a,b>0$ satisfy $n(n-2)ab=K_0$.
\etheorem

The purpose of this paper is to extend Theorem~\ref{thm:semilinear}
to the critical $p$-Laplace equation for the whole range $1<p<n$
under the same assumptions on $K$.

\btheorem\label{thm:p}
Let $(M^n,g)$ be a complete, connected, noncompact Riemannian
manifold without boundary and with nonnegative Ricci curvature.
Suppose that $1<p<n$ and that $K\in C^2(M)$ satisfies
\eqref{eq:potential}. If \eqref{eq:pde} admits a positive weak
solution $u\in W^{1,p}_{\mathrm{loc}}(M)$, then $K\equiv K_0$ for
some constant $K_0>0$ and $(M^n,g)$ is isometric to $\R^n$.
Moreover, under this isometry,
\begin{equation}\label{eq:answer}
        u(x)=\frac{1}{\bigl(a+b|x-x_0|^{\frac p{p-1}}\bigr)^{\frac{n-p}p}},
          \qquad x\in\R^n ,
\end{equation}
where $x_0$ is the unique maximum point of $u$ and $a,b>0$ satisfy
\[
        n\left(\frac{n-p}{p-1}\right)^{p-1}ab^{p-1}=K_0 .
\]
\etheorem

\Needspace{7\baselineskip}
\begin{remark*}
The potential is allowed to vanish at some points in the hypotheses
of Theorem~\ref{thm:p}. If $K\equiv0$, any positive constant solves
\eqref{eq:pde}, for instance on $\R\times\mathbb T^{n-1}$.
The sign assumption on $K$ is also necessary in general.
Indeed, when $p=2$ and $n=6$, the functions
\[
        u(x)=1+|x|^2,\qquad K(x)=-12(1+|x|^2)^{-2}
\]
satisfy $-\Delta u=Ku^2$ and $\Delta K=288(1+|x|^2)^{-4}>0$ on $\R^6$.
\end{remark*}

\medskip
\noindent\emph{Idea of the proof.}
The proof of Theorem~\ref{thm:semilinear} in \cite{WeiLaplace}
first shows that the pressure is constant and then deduces the
constancy of $K$. We shall prove these two assertions in the
reverse order. To explain the reason, put
\begin{equation}\label{eq:pressure}
 w=\left(\frac{n-p}{p}\right)^{\frac{p-1}{p}}u^{-\frac p{n-p}},
 \qquad W=|\nabla w|^{p-2}\nabla w,\qquad P=\Div W .
\end{equation}
We call $P$ the pressure. With this choice of $w$, \eqref{eq:pde} becomes
\begin{equation}\label{eq:P}
                 wP=K+\frac{n(p-1)}p|\nabla w|^p .
\end{equation}

When $p=2$, the identity in \cite[Lemma~2.1]{SiWei} and
$\Delta K\geq0$ imply that $P$ satisfies the maximum principle
and that $u(H-P)$ is superharmonic wherever $P\leq H$.
In \cite{WeiLaplace} one chooses a ball centered at $x$ with
$H$ close to $P(x)$. Suppose that $w$ first touches a
quadratic lower barrier. Comparison using $u(H-P)$ then gives
$P<P(x)$ on a smaller concentric sphere.
This contradicts the maximum principle.

For $p\ne2$, the difficulty occurs even away from the critical
points of $w$. Indeed, at a point where $\nabla K=0$ and
$\nabla w\ne0$, the term involving $K$ in the pressure identity
of Subsection~\ref{sec:field} is
\[
 |\nabla w|^{p-2}\big(\Delta K+(p-2)\nabla^2K(e,e)\big),
              \qquad e=\frac{\nabla w}{|\nabla w|}.
\]
Even when the trace of $\nabla^2 K$ is zero, its value in the
direction $e$ can have either sign. Thus $\Delta K\geq0$ alone
does not give the pointwise comparison used in \cite{WeiLaplace}.

\Needspace{7\baselineskip}
\medskip
\noindent\emph{Harmonic replacement.}
We retain the first contact argument by studying the mean of
$H-P$. To this end, we prescribe the values of $P$ on a level
set of $u$ and extend them harmonically into the superlevel set.
More precisely, let $D\Subset M$ be a smooth domain and put
$\Omega_t=D\cap\{u>t\}$ for $t>\max_{\partial D}u$. For
$F\in W^{1,2}(D)$, its harmonic replacement $H_tF$ in $\Omega_t$
is defined by
\[
       \Delta H_tF=0\quad\text{in }\Omega_t,\qquad
       H_tF-F\in W^{1,2}_0(\Omega_t).
\]
Thus $H_tF$ minimizes the Dirichlet energy among functions with
the same boundary values as $F$. This formulation requires no
regularity of $\partial\Omega_t$.

The choice of the domain and of the operator is important here.
On $\partial\Omega_t$ we have $u=t$, so $w$ has a constant
value $w_t$ and $|\nabla w|^p$ is a constant multiple of
$|\nabla u|^p$. Hence by \eqref{eq:P} and linearity, $w_tH_tP$
is the sum of $H_tK$ and a constant multiple of
$H_t(|\nabla u|^p)$. The advantage of using the ordinary
Laplacian is that $H_tK-K$ has zero boundary values and satisfies
\[
                 -\Delta(H_tK-K)=\Delta K\geq0 .
\]
In this way we avoid the term $\nabla^2K(e,e)$ which caused
the difficulty above.

The main step in Proposition~\ref{prop:weak} is to compare the
changes in the integrals of $P$ and $K$ under harmonic replacement.
Let $\tau_t$ solve $-\Delta\tau_t=n$ in $\Omega_t$ with zero
boundary values. We prove that
\[
 w_t\int_{\Omega_t}(H_tP-P)\,d\mu
       \geq\int_{\Omega_t}(H_tK-K)\,d\mu
       =\frac1n\int_{\Omega_t}\tau_t\Delta K\,d\mu\geq0 .
\]
The equality follows by integration by parts. Moreover, the
left hand side multiplied by $t^{p^*}$ is nonincreasing in $t$.
If $P\leq H$ on $\Omega_t$, then $H_tP\leq H$ by the maximum
principle. Thus the integral of $H-P$ on $\Omega_t$ controls the
weighted integral of $\Delta K$ on every $\Omega_z$ with $z\geq t$.

There is a second use of the comparison. By linearity,
$H-H_tP$ is the harmonic replacement of $H-P$. Its mean is
at most that of $H-P$, which gives the required sign when we
differentiate a weighted mean of $H-P$ in Section~\ref{sec:cut}.
The minimizing property controls the terms involving the gradient
of the replacement. Together these estimates rule out the increase
in the mean that a first contact would force.

\medskip
\noindent\emph{Why a nonconstant potential forces slow decay.}
For $p=2$ the interior pressure estimate in
\cite[Theorem~1.5]{WeiLaplace} holds on every ball. Our estimate
in Lemma~\ref{lem:pack-press} requires a weighted integral
$\cL(B)$ of $\Delta K$ to be small. To see how this condition
is met, suppose that $K$ is nonconstant. By the Liouville theorem
for positive harmonic functions, $\Delta K>0$ on some ball.
Thus $\cL(B_R(o))$ is bounded away from zero for large $R$.
Writing $B_R=B_R(o)$, Proposition~\ref{prop:global} gives
\[
  0<c\leq\cL(B_R)\leq
  C\left(R^{\frac{n-p}{p}}\inf_{B_{2R}}u\right)^p
                         \frac{\mu(B_{2R})}{R^n}.
\]
Both factors on the right are bounded above by
Lemma~\ref{lem:auto} and volume comparison. Hence each is also
bounded away from zero. This determines the decay of the minimum
of $u$ and gives Euclidean volume growth.

The nondecreasing quantity $\cL(B_R)$ therefore has a finite limit.
For $r=d(o,x)$, comparison of the torsion functions on disjoint
balls gives
\[
  \cL(B_{r/4}(x))\leq\cL(B_{2r})-\cL(B_{3r/4})\longrightarrow0 .
\]
The preceding lower bounds now allow us to apply
Lemma~\ref{lem:pack-press}, giving $P(x)\leq C/r$. The bound on
the minimum gives $w(x)\leq Cr$. For the reverse inequality, $K$
is bounded by \eqref{eq:min-coeff} and approaches its positive
supremum in the mean by \eqref{eq:meanK}. Thus for any small
fixed $\epsilon>0$ and all large $r$, there is a point
$y\in B_{\epsilon r}(x)$ with $K(y)\geq\frac12\sup_M K$.
By \eqref{eq:P}, $w(y)\geq cr$ and $|\nabla w|\leq C$ at
infinity. Taking $\epsilon$ small gives $w(x)\geq cr$. Hence
\[
   c r^{-\frac{n-p}{p}}\leq u(x)\leq C r^{-\frac{n-p}{p}},
   \qquad |\nabla u(x)|\leq C r^{-n/p}.
\]

\medskip
\noindent\emph{Exclusion of slow decay.}
Under these bounds $\{u>t\}$ has volume at most $Ct^{-p^*}$
and $|\nabla u|^p\leq Ct^{p^*}$ on its boundary. Thus the
monotone quantity of Proposition~\ref{prop:weak} has a finite
limit as $t\downarrow0$. After rescaling, its variation on each
fixed interval of positive levels tends to zero. For smooth
approximations this variation controls a weighted Dirichlet
integral of the harmonic replacement of $|\nabla u|^p$.
On the component containing $o$, we deduce that the boundary
values of $|\nabla u|^p$ are nearly constant in the integral
sense of Lemma~\ref{lem:slow-slope}.

In Proposition~\ref{prop:tor-slow} we multiply the source integral
on this component by $t$ and add a constant given by the limit
of the monotone quantity. Dividing by the volume of the component
times $t^{p^*}\sup_M K$ gives a quotient $Y_j$ bounded independently
of the range of levels. Write $t=e^{-s}$. As $s$ increases, other components may join the
chosen one, causing its volume to jump. We compare successive
regular levels $s_i,s_{i+1}$ and use the near constancy just
described to account for all the joining components at once.
Their contributions cancel up to a summable error. The change
of scale and the contribution of the intervening layer give
\[
 Y_j(s_{i+1})-Y_j(s_i)\geq
       \frac{p}{n-p}(s_{i+1}-s_i)-|e_i|,
             \qquad \sum_i |e_i|\longrightarrow0 .
\]
Summing over a sufficiently long interval contradicts the
uniform bound for $Y_j$.

It follows that $K$ is constant. The pressure estimate now
holds on every ball. In Section~\ref{sec:center} we use it to
prove that $u$ has finite energy and that $P$ is constant.
The equality case in the pressure identity then gives the
radial symmetry of $u$ and the Euclidean rigidity of $M$.

\medskip

\section{Preliminaries}\label{sec:pre}

Unless otherwise stated, $(M^n,g)$, $u$ and $K$ satisfy the
hypotheses of Theorem~\ref{thm:p}. We denote the Riemannian
volume measure by $\mu$ and put
\[
 q=\frac{p}{p-1},\qquad k=\frac{n-p}{p},\qquad
 \alpha=kq,\qquad \sigma=p^*-1,\qquad \beta=\frac{p^*}{q}.
\]
In particular, $kp^*=n$ and $k\beta=n/q$. These two identities
will be used in passing from $u$ to the pressure.

Let $o\in M$. We write $r=d(o,\cdot)$, $B_R=B_R(o)$ and
$m(R)=\inf_{B_R}u$. For $B=B_s(z)$ and $a>0$ we put $aB=B_{as}(z)$
and use the notation
\[
       h_B=\fint_B h\,d\mu=\frac1{\mu(B)}\int_B h\,d\mu,\qquad
       \|h\|_{a,B}=\left(\fint_B|h|^a\,d\mu\right)^{1/a}.
\]
We omit $d\mu$ when there is no danger of confusion. The letters
$C$ and $c$ denote positive constants which may change from line
to line.

\medskip
\subsection{Weak solutions and comparison}

Put $A_p(X)=|X|^{p-2}X$ for $X\ne0$ and $A_p(0)=0$. By a positive
weak solution of \eqref{eq:pde} in an open set $\Omega$, we mean
a function $u\in W^{1,p}_{\rm loc}(\Omega)$, positive almost
everywhere, such that
\[
       \int_\Omega\ip{A_p(\nabla u)}{\nabla\eta}\,d\mu
          =\int_\Omega K u^\sigma\eta\,d\mu
          \qquad\text{for all }\eta\in C_c^\infty(\Omega).
\]

\begin{lemma}\label{lem:regular}
Every such solution has a positive $C^{1,\theta}_{\rm loc}$
representative for some $\theta>0$ locally. Moreover, $u$ is
locally of class $C^{2,\theta}$ on $\{\nabla u\ne0\}$.
\end{lemma}

\begin{proof}
Since the exponent is critical, we first improve the integrability
of $u$. By the Sobolev inequality,
\[
 -\Delta_p u=Vu^{p-1},\qquad V=Ku^{p^*-p}\in L^{n/p}_{\rm loc}.
\]
On a precompact coordinate ball let $s\ge1$, $u_j=\min(u,j)$
and $F=u u_j^{s-1}$. For a nonnegative cut-off $\eta$ the test $\eta^p u u_j^{p(s-1)}$ is admissible
by density, since $Ku^\sigma\in L^{(p^*)'}_{\rm loc}$. Young's
inequality and the local Sobolev inequality give
\[
 \|\eta F\|_{p^*}^p\le C_s\left(
 \int F^p(|\nabla\eta|^p+\eta^p)+
 \int V(\eta F)^p\right).
\]
In fact, on $\{u<j\}$ we have $\nabla F=su^{s-1}\nabla u$, and on
$\{u\ge j\}$ we have $\nabla F=j^{s-1}\nabla u$. Thus the gradient term on
the left before applying Young's inequality dominates $s^{-p}\eta^p|\nabla F|^p$.
For each fixed $s$ we choose $L$ so large that we can absorb the term
\[
 \int_{\{V>L\}} V(\eta F)^p
 \le \|V\mathbf1_{\{V>L\}}\|_{n/p}\,\|\eta F\|_{p^*}^p .
\]
Letting $j\to\infty$ improves local $L^{ps}$ to $L^{p^*s}$.
Repeating the argument on smaller balls, we obtain
$u\in L^b_{\rm loc}$ for every finite $b$. In particular,
$K u^\sigma$ belongs locally to $L^a$ for some $a>n/p$.
The interior boundedness theorem \cite{Serrin} gives $u\in L^\infty_{\rm loc}$.
The right hand side is now locally bounded. The gradient estimate
in \cite{Tolksdorf} and the strong minimum principle give the first
assertion. The second follows by interior Schauder estimates on
the open set where $\nabla u\ne0$.
\end{proof}

Hereafter we use the representative given by Lemma~\ref{lem:regular}.

\begin{lemma}\label{lem:auto}
For every positive continuous weak supersolution of $-\Delta_p u\ge0$
on $M$, we have
\begin{equation}\label{eq:growmin}
       m(LR)\ge L^{-\alpha}m(R)\qquad (L\ge1).
\end{equation}
In particular,
\begin{equation}\label{eq:lower}
       u(x)\ge c_{u,o}(1+r(x))^{-\alpha}.
\end{equation}
Under the assumptions of Theorem~\ref{thm:p}, we also have
\begin{equation}\label{eq:min-coeff}
       \sup_{B_{R/2}}K\le C R^{-p}m(R)^{-p/k}.
\end{equation}
Consequently, for any fixed $o\in M$ and $R\ge1$,
\begin{equation}\label{eq:autogrowth}
       m(R)\le C_{u,o}R^{-k},\qquad
       \sup_{B_R}K\le C_{u,o} R^q .
\end{equation}
\end{lemma}

\begin{proof}
Fix $0<R<T$. On $B_T\setminus\ov B_R$ we compare $u$ with
\[
       b(x)=m(R)R^\alpha\bigl(r(x)^{-\alpha}-T^{-\alpha}\bigr).
\]
Since $(\alpha+1)(p-1)=n-1$, $A_p(\nabla b)$ is a negative
constant times $r^{1-n}\nabla r$. By the Laplacian comparison
theorem \cite{Pet}, $\Delta r\le(n-1)/r$ in the sense of measures.
It follows that $\Delta_p b\ge0$, including at the cut locus.
For $\delta>0$, $(b-u-\delta)_+$ has compact support in the annulus.
Using this function as a test and letting $\delta\downarrow0$ gives
$b\le u$. Letting $T\to\infty$ gives \eqref{eq:growmin}, and
\eqref{eq:lower} follows by taking $R=1$.

For a solution of \eqref{eq:pde}, we use $\eta^p u^{1-p}$ as a test,
where $\eta$ is a nonnegative compactly supported Lipschitz function.
Applying $pa^{p-1}b-(p-1)a^p\le b^p$ with $a=\eta|\nabla\log u|$
and $b=|\nabla\eta|$, we obtain
\begin{equation}\label{eq:pic}
             \int_M K u^{p^*-p}\eta^p\le\int_M|\nabla\eta|^p .
\end{equation}
Taking $\eta=1$ on $B_{3R/4}$, supported in $B_R$ and satisfying
$|\nabla\eta|\le C/R$, we deduce from $p^*-p=p/k$ and the mean
value inequality for $K$ \cite{LS} that
\[
   \sup_{B_{R/2}} K\le C\fint_{B_{3R/4}} K\le C R^{-p}m(R)^{-p/k}.
\]
Here we used Bishop--Gromov volume comparison. Since $K$ is
positive somewhere, this gives the first inequality in
\eqref{eq:autogrowth} for large $R$. Applying \eqref{eq:min-coeff}
at $2R$ and using \eqref{eq:lower} and $\alpha p/k-p=q$ gives the other.
\end{proof}

\medskip
\subsection{Local integral estimates}

For later use we recall the following scale invariant inequalities
under the assumption $\Ric\ge0$ \cite{CC,SC,SCbook}.
For a ball $B=B_s(z)$,
\[
 \begin{aligned}
 \|h-h_B\|_{m,B}&\le Cs\|\nabla h\|_{m,\lambda B}
                       &&(m\ge1),\\
 \|h\|_{m\chi_m,B}&\le Cs\|\nabla h\|_{m,B}
                       &&(h\in W^{1,m}_0(B)).
 \end{aligned}
\]
Here $\lambda\ge1$ is a fixed dilation. We take $1<m<N$, $N\ge n$ and $\chi_m=N/(N-m)$ in the second line.
The first inequality for $m=1$ follows from the segment
inequality. To absorb the
lower order term in local Sobolev, extend by zero and use
Poincar\'e on $2B$. A ball of radius $s/4$ on a ray from $z$ shows
that $2B\setminus B$ occupies a fixed fraction of $2B$.

In particular, the constants are independent of the volume of $B$.

Suppose that $v>0$ is a weak supersolution of $-\Delta_p v\ge0$ on $8B$.
We will use the weak Harnack inequality
\begin{equation}\label{eq:pwh}
         \|v\|_{a,B}\le C_a\inf_{2B}v,\qquad 0<a<n/\alpha .
\end{equation}
For a symmetric measurable tensor $B_0$ with
$0<\lambda_0 I\le B_0\le\Lambda_0 I$, set $\mathscr L h=\Div(B_0\nabla h)$.
We use the following two estimates on $4B$,
\begin{align}
    \fint_{2B}v&\le C\inf_Bv
         &&\text{if }\mathscr L v\le0,\quad v\ge0,\label{eq:wh}\\
    \sup_B h_+&\le C\|h_+\|_{2,4B}
         &&\text{if }\mathscr L h\ge0.\label{eq:linear-max}
\end{align}
Here and below the infimum and supremum are understood in the
essential sense for measurable functions. The constants in the
linear estimates may depend on $\lambda_0$ and $\Lambda_0$.

We recall the iteration \cite{Trudinger,SC} to specify the range
in \eqref{eq:pwh}. For homogeneous supersolutions take $m=p$
or $m=2$ in the linear case, and $v_\delta=v+\delta$.
Testing with $\eta^m v_\delta^{d-m+1}$ for $d<m-1$ gives
\[
 \int\eta^m v_\delta^{d-m}|\nabla v|^m
 \le\frac{C_m}{(m-1-d)^m}\int v_\delta^d|\nabla\eta|^m .
\]
In particular, using $d=0$ and a cut-off in $2B$, we obtain
for any positive continuous $p$-supersolution $v$ on $2B$,
\begin{equation}\label{eq:allp-proj-energy}
            \int_B|\nabla\log v|^p\le Cs^{-p}\mu(B).
\end{equation}
For either value of $m$, the same test bounds the mean oscillation of $\log v_\delta$
by Poincar\'e. Local John--Nirenberg on doubling balls gives, for
some $a_0>0$ on interior balls $B'$,
\[
 \|v_\delta\|_{a_0,B'}\|v_\delta^{-1}\|_{a_0,B'}\le C .
\]
For $d<0$ apply Sobolev to $\eta v_\delta^{d/m}$ and iterate
with $d=-a_0\chi_m^j$. The factors have logarithms
$O((j+1)\chi_m^{-j})$ for geometrically shrinking gaps. Thus
the reciprocal has interior supremum bounded by its $a_0$-mean.
For $0<d<m-1$ the same step raises $d$ to $d\chi_m$. To reach any permitted exponent, we iterate the same inequality on concentric balls. Working back
from any $a<(m-1)\chi_m$ to an input below $a_0$ takes finitely
many steps. Use $N=n$ for $m=p$ and $N>2$, $N\ge n$, for $m=2$.
Cover $2B$ by balls of a fixed small fraction of its radius and
join their centers to the center of $B$ along minimizing segments.
Doubling bounds the number of balls and makes overlaps along
the chains comparable in volume. Applying the local estimate
along these chains inside $3B$ gives the stated radii.
Let $\delta\downarrow0$.

For \eqref{eq:linear-max}, testing with $\eta^2 h_+^{d-1}$
by truncation, $d\ge2$, gives
\[
       \int |\nabla(\eta h_+^{d/2})|^2
             \le C d^2\int h_+^d|\nabla\eta|^2 .
\]
Iteration of the Sobolev inequality starting at $d=2$ gives
\eqref{eq:linear-max}.

We also need the zero boundary estimate for
$\mathscr L z=F+\Div G$ in $B$. For $Q_0>\max\{n,2\}$ and
$z\in W^{1,2}_0(B)$, we have
\begin{equation}\label{eq:dirichlet}
       \|z\|_\infty\le C\cD_B,\qquad
       \cD_B=s^2\|F\|_{Q_0/2,B}+s\|G\|_{Q_0,B}.
\end{equation}
Indeed, choose $N\ge n$ with $2<N<Q_0$ and set $E_l=\{|z|>l\}$.
Using $\sgn(z)(|z|-l)_+$ as a test, followed by H\"older's
inequality and the zero boundary Sobolev inequality, we obtain
\[
       \|(|z|-l)_+\|_{2\chi_2,B}
         \le C\cD_B
                \left(\frac{\mu(E_l)}{\mu(B)}\right)^{1/2-1/Q_0}.
\]
Here the exponent from $F$ is $1-2/Q_0-1/(2\chi_2)\ge1/2-1/Q_0$.
For $b>l$, the left hand side is at least
$(b-l)(\mu(E_b)/\mu(B))^{1/(2\chi_2)}$.
Since $2\chi_2(1/2-1/Q_0)>1$, iteration at
$l_j=C_0\cD_B(1-2^{-j})$ gives $\mu(E_{l_j})\to0$ for $C_0$
sufficiently large if $\cD_B>0$. The case $\cD_B=0$
follows by uniqueness. In particular, the torsion function of $B$
is bounded by $Cs^2$.

We conclude this subsection with a bound for the source of a positive
supersolution.

\begin{lemma}\label{lem:allp-projection}
If $-\Delta_p u=g\ge0$ on $B_{32R}$ with $g$ locally bounded and
$u>0$ continuous, set $v=u/m(R)$ and $G=g\,m(R)^{1-p}$. Then
\begin{equation}\label{eq:allp-proj-source}
 \fint_{B_{2R}}\big(R^p G+R^{p-1}|\nabla v|^{p-1}\big)\le C .
\end{equation}
\end{lemma}
\begin{proof}
Choose $0<\theta<p-1$ with $(1+\theta)(p-1)<n/\alpha$.
Test $-\Delta_p v=G$ with $\eta^p v^{-\theta}$, cutting off
from $B_{3R}$ to $B_{4R}$. Young's inequality and \eqref{eq:pwh}
give
\[
 \int_{B_{3R}}v^{-1-\theta}|\nabla v|^p
 \le C R^{-p}\int_{B_{4R}}v^{p-1-\theta}
 \le C R^{-p}\mu(B_R).
\]
H\"older with the moment of order $(1+\theta)(p-1)$ from
\eqref{eq:pwh} bounds $\int_{B_{3R}}|\nabla v|^{p-1}$
by $CR^{1-p}\mu(B_R)$. Testing once more with a cut-off between
$B_{2R}$ and $B_{3R}$ gives \eqref{eq:allp-proj-source}.
\end{proof}

\medskip
\subsection{An identity for the pressure}\label{sec:field}\label{sub:critical}

We first establish an estimate for the derivative of the flux.
We shall also use this estimate in Section~\ref{sec:tor-slow}, where
it is important that the bound does not involve the derivative of
the right hand side.

\begin{lemma}\label{lem:flux}
On an open set $U\subset M$, let $v\in C^1(U)$ be $C^2$ where $\nabla v\ne0$, and let
$Y=A_p(\nabla v)$ satisfy $-\Div Y=g\in L^2_{\rm loc}$.
Then $Y,|\nabla v|^p\in W^{1,2}_{\rm loc}$, and for every
Lipschitz function $\eta$ compactly supported in $U$,
\[
 \int \eta^2|\nabla Y|^2
  \le C_p\int\big(\eta^2 g^2+|\nabla\eta|^2 |Y|^2\big).
\]
\end{lemma}

\begin{proof}
On $\{Y\ne0\}$ put $N_v=\nabla Y$ and $d=\Div Y$.
Let $e=\nabla v/|\nabla v|$ and view the Hessian as an endomorphism
by raising one index. Then
\[
       N_v=|\nabla v|^{p-2}\cA\nabla^2v,\qquad
       \cA=I+(p-2)e\otimes e .
\]
In an orthonormal frame with $e_1=e$, the entries
$N_{ij}=\ip{N_v(e_j)}{e_i}$ satisfy $N_{1j}=(p-1)N_{j1}$
for $j>1$ and $N_{ij}=N_{ji}$ for $i,j>1$. Pairing the off-diagonal
entries, we obtain, for any $a\in\R$,
\begin{equation}\label{eq:matrix}
       \tr\big((N_v-aI)^2\big)\ge c_p|N_v-aI|^2,\qquad
       c_p=\frac{2(p-1)}{1+(p-1)^2}.
\end{equation}
By the Ricci commutation formula,
\begin{equation}\label{eq:commutator}
       \Div\big(\nabla_Y Y-dY\big)=\tr(N_v^2)+\Ric(Y,Y)-d^2 .
\end{equation}
Indeed, for a smooth vector field, the terms involving $\nabla d$
cancel upon expanding the divergence. Approximation in $C^1$
gives the formula in distributions on $\{Y\ne0\}$. Moreover,
\[
 \nabla_Y Y=\frac{|Y|}{p-1}\,\cA\nabla|Y|,
 \qquad \ip{\nabla_Y Y}{\nabla|Y|}\ge0 .
\]
For $\delta>0$, take a smooth nondecreasing $\zeta$ equal to zero below $\delta$
and one above $2\delta$, with $s\zeta'(s)\le C$.
Test the commutator with $\eta^2\zeta(|Y|)^2$. In the term
differentiating $\zeta$, the part from $\nabla_Y Y$ is nonpositive
after integration by parts. The part from $dY$ is bounded by
$C\eta^2\zeta |d||N_v|$. The terms in which $\eta$ is differentiated are bounded by
\[
       C\int|\eta|\zeta^2|\nabla\eta||Y|(|N_v|+|d|).
\]
Using $\Ric\ge0$, \eqref{eq:matrix} and Young's inequality, we obtain
\[
 \int_{\{Y\ne0\}}\eta^2\zeta^2 |N_v|^2
 \le C_p\int\big(\eta^2g^2+|\nabla\eta|^2|Y|^2\big).
\]
Fatou gives local square integrability of $N_v$ extended by zero.
The derivatives of $\zeta(|Y|)Y$ converge to this extension a.e.
and are bounded by $C|N_v|$. The fields converge locally uniformly
to $Y$, proving the assertion for $Y$ and then for $|Y|^q$ by
the chain rule.
\end{proof}

We return to $w,W$ defined in \eqref{eq:pressure}. Set
\[
          A=\frac nq,\qquad t=|\nabla w|^p=|W|^q,\qquad D=K+At.
\]
By \eqref{eq:pressure}, $\nabla w=-w\nabla u/(ku)$ and
$w^pu^{p^*-p}=k^{p-1}$. Hence
\[
       W=-L A_p(\nabla u),\qquad L=\left(\frac w{ku}\right)^{p-1}
           =\frac{1}{wu^\sigma},\qquad
       \nabla\log L=A\frac{\nabla w}{w}.
\]
Taking the divergence gives \eqref{eq:P}. In particular, $P\geq0$
and, since $K\geq0$,
\begin{equation}\label{eq:root}
           |\nabla w^{1/q}|^p\leq\frac{P}{nq^{p-1}} .
\end{equation}
Since
$w^nu^{p^*}=k^{n/q}$ and $A=k\beta$, we also obtain
\begin{equation}\label{eq:den}
       P w^{1-n}=D w^{-n}
       = k^{-n/q}\big(Ku^{p^*}+\beta|\nabla u|^p\big).
\end{equation}

\begin{prop}\label{prop:pressure}
Let $N(X)=\nabla_XW$ and set
\[
       E=N-\frac Pn I,\qquad Q=\tr(E^2)+\Ric(W,W),\qquad
       \cJ=w^{1-n}E(W).
\]
Then $W,P\in C^0\cap W^{1,2}_{\rm loc}$ and $Q\ge c_p|E|^2$
almost everywhere. Moreover,
\begin{align}
       w\nabla P&=\nabla K+n E^*\nabla w,\label{eq:gradP}\\
       \Div\cJ&=w^{1-n}Q+\frac{n-1}{n}w^{-n}\ip W{\nabla K}.
       \label{eq:basic}
\end{align}
Here $E^*$ denotes the adjoint of $E$, and the second identity
holds in the sense of distributions.
\end{prop}

\begin{proof}
Lemma~\ref{lem:flux} applied to $w$ with $g=-D/w$ gives the
regularity of $W$ and $t$, hence of $P$. In particular,
$N=0$ almost everywhere on $\{W=0\}$, where $P=\tr N=0$ almost
everywhere as well. Applying \eqref{eq:matrix} on $\{W\ne0\}$
gives the bound for $Q$.

By the chain rule and $Aq=n$,
\[
      A\nabla t=n N^*(|W|^{q-2}W)
                =n N^*\nabla w=P\nabla w+n E^*\nabla w .
\]
Differentiating $wP=K+At$ now yields \eqref{eq:gradP}.

To apply \eqref{eq:commutator} on all of $M$, approximate $W$ locally
uniformly and strongly in $W^{1,2}$ by smooth vector fields. The
fields inside the divergence converge in $L^2_{\rm loc}$ and the
quadratic terms in $L^1_{\rm loc}$. Since
$E(W)=\nabla_WW-PW+(1-1/n)PW$, we obtain
\[
         \Div(E(W))=Q+\frac{n-1}{n}\ip W{\nabla P}.
\]
Multiplication by $w^{1-n}$ and use of \eqref{eq:gradP} give
\eqref{eq:basic}, since
$\ip{E(W)}{\nabla w}=\ip W{E^*\nabla w}$. The same approximation
shows that any compactly supported continuous $W^{1,2}$ function
may be used as a test in \eqref{eq:basic}.
\end{proof}

We record the form of the pressure identity away from the
critical set of $w$. On $\{\nabla w\ne0\}$, let
$e=\nabla w/|\nabla w|$ and put
\[
 \cA_w=D A_p(\nabla w)
     =|\nabla w|^{p-2}\big(I+(p-2)e\otimes e\big),\qquad
 \cB=w^{2-n}\cA_w .
\]
Since $N=\cA_w\nabla^2w$, we have $\cA_w E^*=E\cA_w$.
Using $\cA_w\nabla w=(p-1)W$ in \eqref{eq:gradP}, we obtain
\begin{equation*}
 \cB\left(\nabla P-\frac{\nabla K}{w}\right)=n(p-1)\cJ .
\end{equation*}
Taking the divergence and using \eqref{eq:basic} gives
\[
 w^{n-1}\Div(\cB\nabla P)
           =\Div(\cA_w\nabla K)+n(p-1)Q .
\]
Indeed, differentiating $w^{1-n}$ in
$\Div(w^{1-n}\cA_w\nabla K)$ gives
$-(n-1)(p-1)w^{-n}\ip W{\nabla K}$, which cancels the last
term of $n(p-1)\Div\cJ$. At a point where $\nabla K=0$, the
derivatives of $\cA_w$ do not contribute to $\Div(\cA_w\nabla K)$.
Contracting $\cA_w$ with $\nabla^2 K$ gives the expression in
the introduction.

\medskip

\section{A monotonicity formula and its localized version}
\label{sec:torsion}\label{sec:weak}\label{sec:lg}

Let $D$ be a relatively compact smooth open subset of $M$ and
$K\in C^2(M)$ be nonnegative and subharmonic. We assume that
$\Ric\geq0$. In the case $p=2$, one can apply the maximum
principle directly to the pressure. For general $p$, we shall
compare the pressure with its harmonic replacement on the
superlevel sets of the solution. The comparison we obtain is
an integral inequality.

\medskip

\subsection{Harmonic replacement and the two formulas}

Let $v\in C(\ov D)$ be positive in $D$. For
$t_0\geq\max_{\partial D}v$ and $t>t_0$, put
\[
    \Omega_t=D\cap\{v>t\}\Subset D.
\]
Given $F\in W^{1,2}(D)$, we denote by $H_tF$ its harmonic
replacement on $\Omega_t$. Thus $H_tF=F$ off $\Omega_t$ and
\[
    \Delta H_tF=0\quad\text{in }\Omega_t,\qquad
    H_tF-F\in W^{1,2}_0(\Omega_t).
\]
For data only locally in $W^{1,2}$ near $\ov{\Omega}_t$, one
first multiplies by a smooth cut-off equal to one near this set.
The replacement in $\Omega_t$ is independent of this choice. For a bounded nonnegative function $\chi$, let
\[
    -\Delta\tau_{\chi,t}=n\chi\quad\text{in }\Omega_t,\qquad
    \tau_{\chi,t}\in W^{1,2}_0(\Omega_t).
\]
We extend $\tau_{\chi,t}$ by zero and write $\tau_t=\tau_{1,t}$.
All integrals over the empty set are understood to be zero.

Testing the equation for $\tau_{\chi,t}$ with $H_tF-F$ and
using the harmonicity of $H_tF$, we obtain
\begin{equation}\label{eq:replacement}
    n\int_{\Omega_t}\chi H_tF
     =n\int_{\Omega_t}\chi F
       -\int_D\langle\nabla\tau_{\chi,t},\nabla F\rangle .
\end{equation}
If $\partial\Omega_t$ is smooth, integration by parts shows
that the right-hand side is
\[
    \int_{\partial\Omega_t} b F\,dS,\qquad
    b=-\partial_\nu\tau_{\chi,t},
\]
where $\nu$ is the outer unit normal.

We recall that no regularity of $\partial\Omega_t$ is needed
for the comparison principle. Indeed, if $F$ is continuous and
$F\leq c$ on $\partial\Omega_t$, then $(F-c-\delta)_+$ has
compact support in $\Omega_t$ when restricted to this set,
for every $\delta>0$. Approximating $H_tF-F$ by functions
of compact support and using the continuity of truncation in
$W^{1,2}$, we obtain
\[
    (H_tF-c-\delta)_+\big|_{\Omega_t}\in W^{1,2}_0(\Omega_t).
\]
Letting $\delta\downarrow0$ and testing the harmonic equation
with $(H_tF-c)_+$, we conclude that $H_tF\leq c$ in $\Omega_t$.
In particular, two continuous data which agree on the boundary
have the same harmonic replacement in $\Omega_t$.

\Needspace{11\baselineskip}
\begin{prop}\label{prop:weak}
Let $v=u$ be a positive weak solution of \eqref{eq:pde}. Then
\begin{equation}\label{eq:weak-P}
    \cP_D(t)=n\int_{\Omega_t} H_t(t^{p^*}K+\beta|\nabla u|^p)
                  -nt\int_{\Omega_t}K u^\sigma
\end{equation}
is right continuous and nonincreasing on $(t_0,\infty)$. Moreover,
\begin{equation}\label{eq:weak-lower}
    \cP_D(t)\geq t^{p^*}\int_D\tau_t\Delta K\geq0.
\end{equation}
Writing $w_t$ for the value of $w$ at $u=t$, we have
\begin{equation}\label{eq:weak-mean}
    \cP_D(t)=n w_t t^{p^*}
                         \int_{\Omega_t}(H_tP-P).
\end{equation}
\end{prop}

In applying the formula on a ball, the superlevel sets may
meet the boundary of the ball. We shall use a cut-off function
and apply the following proposition to solutions of an
approximating equation. We denote the right-hand side of
this equation by $g$ and the metric by $g_M$.

\Needspace{13\baselineskip}
\begin{prop}\label{prop:lg}
Suppose $v\in C^1(D)\cap C(\ov D)$ is positive in $D$ and
satisfies $-\Delta_p v=g$ weakly, where $g\geq0$ is locally
Lipschitz. Assume that $v$ is of class $C^2$ on $\{\nabla v\ne0\}$.
Set
\[
    R=g-Kv^\sigma,\qquad A_t=H_t(|\nabla v|^p).
\]
For a Lipschitz function $0\leq\eta\leq1$, put $\chi=\eta^4$ and
\begin{align*}
    Q_\chi(t)&=\int_{\Omega_t}\chi
                   \big(\beta A_t+t^{p^*}K-t K v^\sigma\big),\\
    E_\eta(t)&=\int_{\Omega_t}A_t^{1/q}
          \big(|\nabla\eta|+\sqrt{\tau_{\chi,t}}\,|\nabla\eta|^2\big).
\end{align*}
Then, for $t_0<s<t$, we have
\begin{equation}\label{eq:lg-weak}
\begin{aligned}
    Q_\chi(s)-Q_\chi(t)
    &\geq\frac{p^*}{n}\int_s^t z^\sigma
           \int_D\tau_{\chi,z}\Delta K\,d\mu\,dz
            -C_{n,p}\int_s^t E_\eta(z)\,dz\\
    &\quad+\int_s^t\int_{\Omega_z}
       \big[\langle A_p(\nabla v),\nabla\chi\rangle
               +\chi(p^*H_zR-R)\big]\,d\mu\,dz .
\end{aligned}
\end{equation}
\end{prop}

The harmonic replacements in the two propositions are well
defined by Lemma~\ref{lem:flux}, since $\ov{\Omega}_t\subset D$.

\begin{proof}[Proof of Proposition~\ref{prop:weak} assuming Proposition~\ref{prop:lg}]
Take $\eta=1$ and $R=0$. Applying \eqref{eq:replacement} to $K$
and integrating by parts, we obtain
\[
    \cP_D(t)=n Q_1(t)+t^{p^*}L(t),\qquad
    L(t)=\int_D\tau_t\Delta K.
\]
Taking the upper endpoint in \eqref{eq:lg-weak} larger than
$\max_{\ov D}u$ gives $Q_1\geq0$, which proves \eqref{eq:weak-lower}.
Since $L$ is nonincreasing by domain comparison, we have
\[
    n\big(Q_1(s)-Q_1(t)\big)
          \geq p^*\int_s^t z^\sigma L(z)\,dz
          \geq(t^{p^*}-s^{p^*})L(t).
\]
It follows that
\begin{equation}\label{eq:tor-difference}
    \cP_D(s)-\cP_D(t)\geq s^{p^*}\big(L(s)-L(t)\big)\geq0.
\end{equation}
Right continuity follows from the increasing exhaustion
$\Omega_{t+h}\uparrow\Omega_t$ as $h\downarrow0$, as we shall
see in Subsection~\ref{subsec:critical-levels}.

By \eqref{eq:den} and the expression for $W$ in
Subsection~\ref{sec:field},
\[
    K u^{p^*}+\beta|\nabla u|^p=wu^{p^*}P,\qquad
    -A_p(\nabla u)=wu^\sigma W.
\]
On $\partial\Omega_t$, $u=t$ and $w=w_t$. The first identity
therefore gives
\[
 H_t(t^{p^*}K+\beta|\nabla u|^p)=w_t t^{p^*}H_tP
                          \quad\text{in }\Omega_t .
\]
By the second identity the vector field
\[
    -A_p(\nabla u)-w_t t^\sigma W
\]
vanishes on $\partial\Omega_t$. By Lemma~\ref{lem:flux}, this
field is continuous and belongs to $W^{1,2}$ near $\ov{\Omega}_t$.
Applying the above truncation argument to both signs of each
component in local frames, we see that the field restricted to
$\Omega_t$ belongs to $W^{1,2}_0(\Omega_t)$. The integral of its
divergence therefore vanishes. Using $\Div W=P$, we obtain
\[
    t\int_{\Omega_t} K u^\sigma
       =w_t t^{p^*}\int_{\Omega_t}P.
\]
This proves \eqref{eq:weak-mean}.
\end{proof}

\medskip

\subsection{Variation of the harmonic replacement}

We first consider a positive smooth Morse function $\varphi$
on a neighborhood of $\ov D$ with $\max_{\partial D}\varphi<t_0$
and a smooth weight $0<\chi\leq2$. We use $\varphi$ in place of
$v$ in the definition of $\Omega_t$. At a nonempty regular level,
write $\Omega=\Omega_t$, $\Sigma=\partial\Omega$ and
\[
    a=|\nabla\varphi|,\qquad \psi=-\tau_{\chi,t},\qquad
    b=\partial_\nu\psi\quad\text{on }\Sigma .
\]
Let $\cH$ denote harmonic extension from $\Sigma$ to
$\Omega$, and put
\[
    \mathfrak b(F_1,F_2)
       =\int_\Omega\langle\nabla\cH F_1,\nabla\cH F_2\rangle.
\]
We omit $dS$ in surface integrals.

For $1<p<2$, the derivative of $A_p$ is singular at zero.
To treat the whole range $1<p<n$, fix $\epsilon>0$ and set
\[
    j(a)=(a^{p-1}-\epsilon^{p-1})_+,\qquad
    G(a)=\frac{(a^p-\epsilon^p)_+}{q}.
\]
The choice of $G$ is determined by $G(0)=0$ and $G'(a)=a j'(a)$
almost everywhere. Define
\[
    Z=-j(a)\frac{\nabla\varphi}{a},\qquad
    R_\varphi=\Div Z-K\varphi^\sigma,\qquad A=\cH G(a),
\]
where $Z=0$ at $a=0$. Thus $Z$ and $G(a)$ are Lipschitz for
fixed $\epsilon$. Denote by $Q_{\chi,\varphi,\epsilon}$ the
functional $Q_\chi$ with $v$ and $\beta A_t$ replaced by $\varphi$
and $p^* H_tG(a)$, respectively. By \eqref{eq:replacement},
\begin{equation}\label{eq:tor-approx}
\begin{aligned}
    \cP_{\chi,\varphi,\epsilon}(t)
       &:=nQ_{\chi,\varphi,\epsilon}(t)+t^{p^*}\int_D\tau_{\chi,t}\Delta K\\
       &=\int_\Sigma b(t^{p^*}K+p^*G(a))-nt\int_\Omega\chi K\varphi^\sigma .
\end{aligned}
\end{equation}
The first line defines the functional also at critical levels.

We use a dot to denote differentiation with respect to $-t$.
The boundary moves with outer normal velocity $1/a$. Since
$-\Delta\tau_{\chi,t}=n\chi$ is independent of $t$, differentiation
at fixed interior points gives
\[
    \Delta\dot\tau_{\chi,t}=0\quad\text{in }\Omega,\qquad
    \dot\tau_{\chi,t}=-\frac{\partial_\nu\tau_{\chi,t}}{a}
                    =\frac b a\quad\text{on }\Sigma .
\]
Indeed, one may pull the Dirichlet problem back to a fixed
domain by the flow of $-\nabla\varphi/a^2$ near $\Sigma$, cut off
in the interior. The pulled back operators are a differentiable
family of isomorphisms from $C^{2,\theta}$ functions with zero
boundary values to $C^{0,\theta}$, $0<\theta<1$. Differentiating
their inverses and subtracting the derivative due to the flow
gives the stated equation.

We now differentiate the volume integrals in \eqref{eq:replacement}.
For a fixed Lipschitz function $F$, we obtain
\begin{equation}\label{eq:tor-transport}
    n\frac{d}{d(-t)}\int_\Omega\chi H_tF
      =\int_\Sigma\left(\frac{n\chi}a F+\frac b a\partial_\nu F\right)
            -\mathfrak b(F,b/a).
\end{equation}
In fact, for smooth $F$ the boundary contribution from the last
term of \eqref{eq:replacement} is $b\,\partial_\nu F/a$, since
$\nabla\tau_{\chi,t}=-b\nu$ on $\Sigma$. The interior contribution
is $-\mathfrak b(F,b/a)$ by $\dot\tau_{\chi,t}=\cH(b/a)$
and harmonicity. On any compact interval of regular values the
identity extends to Lipschitz $F$ by smooth approximation in
$W^{1,2}$ and uniformly. The terms on the right converge in
$L^1$ in the level variable by the coarea formula and the smooth
dependence of $\cH(b/a)$ on the level. Thus the left-hand
integral is locally absolutely continuous and the formula holds
almost everywhere.

Apply \eqref{eq:tor-transport} to $G(a)$. Denote by $H$ the sum of
the principal curvatures of $\Sigma$ with respect to $\nu$, positive
on Euclidean spheres. Since $Z=j(a)\nu$ on the level sets,
\[
    \frac1a\partial_\nu G(a)=\partial_\nu j(a)
          =K t^\sigma+R_\varphi-Hj(a).
\]
These identities hold on almost every regular level by coarea,
including the chain rule on $\{a=\epsilon\}$ where $\nabla a=0$
almost everywhere. The other two integrands in $Q_{\chi,\varphi,\epsilon}$
cancel on $\Sigma$ since $t\varphi^\sigma=t^{p^*}$ there. We are
therefore left with the two terms involving $t^\sigma K$,
\[
    p^*t^\sigma\left(\int_\Sigma b K-n\int_\Omega\chi K\right)
       =p^*t^\sigma\int_\Omega\tau_{\chi,t}\Delta K,
\]
and the terms involving $G,j,R_\varphi$ and the source integral.
By the divergence theorem,
\[
    \int_\Omega\chi K\varphi^\sigma
       =\int_\Sigma\chi j(a)-\int_\Omega\langle Z,\nabla\chi\rangle
                              -\int_\Omega\chi R_\varphi.
\]
Combining these identities and using
$n(1+p^*/q)=p^*(n-1)$, we obtain
\begin{equation}\label{eq:lg-derivative}
\begin{aligned}
    n\dot Q_{\chi,\varphi,\epsilon}
      &=p^*t^\sigma\int_\Omega\tau_{\chi,t}\Delta K+p^*\cB_\chi\\
      &\quad-n\int_\Omega\langle Z,\nabla\chi\rangle+\cR_{\chi,\varphi},
\end{aligned}
\end{equation}
where
\begin{align*}
    \cB_\chi
      &=\int_\Sigma j(a)\big((n-1)\chi-Hb\big)-\mathfrak b(G(a),b/a),\\
    \cR_{\chi,\varphi}
      &=p^*\int_\Sigma b R_\varphi-n\int_\Omega\chi R_\varphi\\
      &\quad+np^*\int_\Sigma\chi\left(\frac{G(a)}a-\frac{j(a)}q\right).
\end{align*}

\medskip

\subsection{Estimate of the boundary integral}

In order to estimate $\cB_\chi$, we seek a function with
boundary value $b$ and outer normal derivative $(n-1)\chi-Hb$.
Writing $\tau=-\psi=\tau_{\chi,t}$, we set
\[
    V=\big(|\nabla\psi|^2+2\chi\tau\big)^{1/2}.
\]
By the maximum principle and the Hopf boundary point lemma,
$V>0$ on $\ov\Omega$. On $\Sigma$, we have
\[
    V=b,\qquad
    \partial_\nu V=\nabla^2\psi(\nu,\nu)-\chi=(n-1)\chi-Hb,
\]
where we have used $\Delta\psi=\nabla^2\psi(\nu,\nu)+Hb=n\chi$.

Set
\[
    \Phi(y)=(qy+\epsilon^p)^{1/q}-\epsilon^{p-1},\qquad
    B=\Phi(A).
\]
Since $\Phi(G(a))=j(a)$ and $\Phi'(G(a))=1/\max(a,\epsilon)$,
we have on $\Sigma$
\[
    B=j(a),\qquad \frac b a=V\Phi'(A)+\zeta,\qquad
    \zeta=b\left(\frac1a-\frac1\epsilon\right)_+.
\]
Observe that $\mathfrak b(G(a),\zeta)\leq0$. Indeed, $G(a)$ and
$\zeta$ are nonnegative and have zero product. Thus
$|\cH(G(a)-\zeta)|$ has boundary value $G(a)+\zeta$.
Comparing its Dirichlet energy with that of $\cH(G(a)+\zeta)$
and expanding the squares proves the assertion.

By the harmonicity of $A$, we obtain
\begin{align*}
    \mathfrak b(G(a),b/a)-\mathfrak b(G(a),\zeta)
        &=\int_\Omega\langle\nabla A,\nabla(V\Phi'(A))\rangle\\
        &=\int_\Omega\langle\nabla B,\nabla V\rangle
                           +\int_\Omega V\Phi''(A)|\nabla A|^2 .
\end{align*}
Integrating $\int_\Sigma B\partial_\nu V$ by parts, we conclude that
\begin{equation}\label{eq:lg-pair}
    \cB_\chi=\int_\Omega B\Delta V
       +\int_\Omega V(-\Phi''(A))|\nabla A|^2-\mathfrak b(G(a),\zeta).
\end{equation}
The last two terms are nonnegative by the concavity of $\Phi$
and the preceding comparison.

Put $X=\nabla\psi$ and $S=\nabla^2\psi-\chi g_M$, regarded as
an endomorphism. Using $\Delta\psi=n\chi$, we deduce from the
Bochner formula that
\begin{align*}
    V\nabla V&=SX+\tau\nabla\chi,\\
    V\Delta V&=|S|^2+\Ric(X,X)-|\nabla V|^2
                +(n-2)\langle X,\nabla\chi\rangle+\tau\Delta\chi .
\end{align*}

\medskip
\noindent\emph{The case $\chi=1$.}
Since $|X|\leq V$, the first identity gives $|\nabla V|\leq|S|$.
Consequently,
\begin{equation}\label{eq:tor-root}
    V\Delta V=|S|^2+\Ric(X,X)-|\nabla V|^2\geq0 .
\end{equation}
Differentiating the first line of \eqref{eq:tor-approx} and
using \eqref{eq:lg-derivative} and \eqref{eq:lg-pair}, we obtain
\begin{equation}\label{eq:tor-error}
\begin{aligned}
    \dot{\cP}_{1,\varphi,\epsilon}
       &=t^{p^*}\int_\Omega\cH(b/a)\Delta K
                            +p^*\int_\Omega B\Delta V\\
       &\quad+p^*\int_\Omega V(-\Phi''(A))|\nabla A|^2\\
       &\quad-p^*\mathfrak b(G(a),\zeta)+\cR_{1,\varphi}.
\end{aligned}
\end{equation}
The first four terms are nonnegative. In particular, since
$V\geq\sqrt{2\tau}$, the third term controls a weighted Dirichlet
integral of $A$. We shall use this fact in Section~\ref{sec:tor-slow}.

\medskip
\noindent\emph{The case $\chi=\eta^4+\delta$.}
Let $0\leq\eta\leq1$ be smooth and $0<\delta<1$. We integrate
the term containing $\Delta\chi$ by parts, observing that
$\tau=0$ on $\Sigma$. Since $\nabla\tau=-X$, this gives
\begin{align*}
    \int_\Omega B\Delta V
       &=\int_\Omega\frac{B}{V}
           \left(|S|^2-\frac{\langle SX,\nabla V\rangle}{V}
                  +\Ric(X,X)\right)\\
       &\quad+(n-1)\int_\Omega\frac{B}{V}\langle X,\nabla\chi\rangle
                   -\int_\Omega\frac{\tau}{V}\langle\nabla B,\nabla\chi\rangle .
\end{align*}
Here the derivative of $1/V$ combines with $-|\nabla V|^2$
by the identity $V\nabla V-\tau\nabla\chi=SX$.

To estimate the first integral, we use $V^2-|X|^2=2\chi\tau$.
Completing the square, we have
\begin{align*}
    V^2|S|^2-V\langle SX,\nabla V\rangle
       &=V^2|S|^2-|SX|^2-\tau\langle SX,\nabla\chi\rangle\\
       &\geq 2\chi\tau|S|^2-\tau|S|\,|X|\,|\nabla\chi|\\
       &\geq-\frac{\tau |X|^2}{8\chi}|\nabla\chi|^2 .
\end{align*}
For the last integral put $B_+=B+\epsilon^{p-1}$. Since
$\Phi'(A)^2/(-\Phi''(A))=B_+/(q-1)$, Young's inequality gives
\[
    \frac{\tau}{V}|\nabla B|\,|\nabla\chi|
       \leq\frac12 V(-\Phi''(A))|\nabla A|^2
               +C_p B_+\frac{\tau^2}{V^3}|\nabla\chi|^2 .
\]
The first term is absorbed in \eqref{eq:lg-pair}. Moreover,
\[
    \frac{\tau |X|^2}{\chi V^3}+\frac{\tau^2}{V^3}
       \leq C\sqrt{\tau}\,\chi^{-3/2},\qquad
    \chi^{-3/2}|\nabla\chi|^2\leq16|\nabla\eta|^2 .
\]
Combining these inequalities and using $|\nabla\chi|\leq4|\nabla\eta|$,
we obtain, independently of $\delta$,
\begin{equation}\label{eq:lg-geom}
    \cB_\chi\geq-C_{n,p}\int_\Omega B_+
              \big(|\nabla\eta|+\sqrt\tau\,|\nabla\eta|^2\big).
\end{equation}

\medskip

\subsection{Integration across critical values}\label{subsec:critical-levels}

We first integrate the formulas for a fixed Morse function
$\varphi$. This requires continuity from both sides at a critical
level. For the passage to a weak solution in the next subsection,
continuity from the right will suffice.

\medskip
\noindent\emph{The error on the regular levels.}
Let $R$ be a fixed Lipschitz function on $\ov D$. We separate
this function from $R_\varphi$ before estimating the error, since
we shall have only $L^2$ convergence of the residuals. By coarea,
a representative of $R_\varphi$ is defined up to surface null sets
on almost every regular level. Applying \eqref{eq:replacement} to
$R$ gives
\[
    \cR_{\chi,\varphi}
       =n\int_\Omega\chi(p^*\cH R-R)
          +\widetilde{\cR}_{\chi,\varphi}.
\]
Write $b_1=-\partial_\nu\tau_t$. Since $0<\chi\leq2$,
comparison gives $0<b\leq2b_1$. For $\chi=1$, we have
$\dot\tau_t=\cH(b_1/a)$. By the zero boundary value of
$\tau_t$ and \eqref{eq:replacement},
\[
    -n\frac{d}{dt}\int_D\tau_t
          =n\int_\Omega\cH(b_1/a)=\int_\Sigma\frac{b_1^2}{a}.
\]
The function $\int_D\tau_t$ is nonincreasing by comparison.
Integrating only on intervals of regular values, we obtain
\begin{equation}\label{eq:tor-b2}
    \int_{t_0}^\infty\int_\Sigma\frac{b_1^2}{a}\,dS\,dt
                                  \leq n\int_D\tau_D ,
\end{equation}
where $\tau_D$ denotes the torsion of $D$.

Put $R_0=R_\varphi-R$ and set
\[
\begin{aligned}
    \cE_\varphi(t)
         &=p^*\int_\Sigma b_1|R_0|+n\int_\Omega|R_0|\\
         &\quad+np^*\int_\Sigma
                 \left|\frac{G(a)}a-\frac{j(a)}q\right|.
\end{aligned}
\]
The inequality $b\leq2b_1$ gives
$|\widetilde{\cR}_{\chi,\varphi}|\leq2\cE_\varphi$, with factor
one if $\chi=1$. Applying Cauchy--Schwarz
to $b_1/\sqrt a$ and $\sqrt a\,|R_0|$, we get by
\eqref{eq:tor-b2} and coarea
\[
    \int_{t_0}^\infty\int_\Sigma b_1|R_0|\,dS\,dt
        \leq\left(n\int_D\tau_D\right)^{1/2}\|a R_0\|_{L^2(D)} .
\]
For the other terms, Fubini's theorem and coarea give
\[
 \begin{aligned}
    \int_{t_0}^\infty\int_\Omega |R_0|\,d\mu\,dt
      &=\int_D(\varphi-t_0)_+ |R_0|\,d\mu,\\
    \int_{t_0}^\infty\int_\Sigma
       \left|\frac{G(a)}a-\frac{j(a)}q\right|dS\,dt
      &=\frac{\epsilon^{p-1}}q
                  \int_{\{\varphi>t_0\}}(a-\epsilon)_+\,d\mu .
 \end{aligned}
\]
In the second line we used $qG(a)-aj(a)=\epsilon^{p-1}(a-\epsilon)_+$.
It follows that
\begin{equation}\label{eq:R-small}
    \int_{t_0}^\infty\cE_\varphi(t)\,dt
       \leq C_D\big(\|R_\varphi-R\|_{L^2(D)}+\epsilon^{p-1}\big),
\end{equation}
where $C_D$ may also depend on a bound for $\|\varphi\|_{C^1(\ov D)}$.

\medskip
\noindent\emph{Continuity of the functionals.}
For an open set $U\subset D$, let $\Pi_UF=F-H_UF$ be the
Dirichlet projection onto $W^{1,2}_0(U)$, extended by zero.
For $U\subset U'$ we have by orthogonality
\[
    \|\nabla(\Pi_{U'}F-\Pi_UF)\|_2^2
      =\|\nabla\Pi_{U'}F\|_2^2-\|\nabla\Pi_UF\|_2^2 .
\]
In particular, $\tau_U=\Pi_U\tau_D$ satisfies
\begin{equation}\label{eq:torsion-nesting}
    \|\nabla(\tau_{U'}-\tau_U)\|_2^2=n\int_D(\tau_{U'}-\tau_U).
\end{equation}
For weighted torsions the same assertion holds with $\chi$
inserted on the right. Domain comparison follows by testing the
difference of the equations with $(\tau_U-\tau_{U'})_+$, which
belongs to $W^{1,2}_0(U)$ by approximation of $\tau_U$ and the
nonnegativity of $\tau_{U'}$. The same argument applies to the
weighted torsions.

Thus the projections form a Cauchy sequence in $W^{1,2}_0(D)$
along any nested sequence of open sets. If $U_i\uparrow U$, the
limit belongs to $W^{1,2}_0(U)$ and agrees with $\Pi_U F$, since
every test function in $C_c^\infty(U)$ is admissible in $U_i$
for large $i$. In particular, $\{v>t+h\}\uparrow\{v>t\}$ as
$h\downarrow0$ for any continuous $v$. This proves right continuity
of the projections, and also of $\mathbf1_{\Omega_t}H_tF$ in
$L^2(D)$ by pointwise convergence of the indicators.

For left continuity, let $U_i=\{\varphi>t-1/i\}$ for large $i$
and let $F$ be bounded, continuous and in $W^{1,2}(D)$. The limit
$L$ of $\Pi_{U_i}F$ satisfies $|L|\leq 2\|F\|_\infty$ by comparison.
It vanishes almost everywhere on $\{\varphi<t\}$. Near a regular
point of $\{\varphi=t\}$ the level separates a coordinate ball into
two sides. The traces of $L$ agree from both sides and the trace
from below is zero.

The remaining points are finite in number and have zero
$W^{1,2}$ capacity. For $n>2$ we cut off in balls of radius $\delta$
at an energy cost of $O(\delta^{n-2})$ per point. For $n=2$ we use a
cut-off linear in $\log r$ between $\delta^2$ and $\delta$, with
energy $O(1/|\log\delta|)$. Multiplication by these cut-offs
gives functions converging to $L$ in $W^{1,2}(D)$ by the boundedness
of $L$ and the absolute continuity of the integral of $|\nabla L|^2$.
Each belongs to $W^{1,2}_0(\Omega_t)$ by a partition of unity and
the trace theorem in the regular charts. Thus $L$ belongs to the
same space. Testing against $C_c^\infty(\Omega_t)$ identifies
$L=\Pi_{\Omega_t}F$.

Every Morse level has zero volume. Applying the preceding argument
to $G(a)$ and to the weighted torsion of $D$ therefore gives
continuity of $Q_{\chi,\varphi,\epsilon}$ and
$\cP_{\chi,\varphi,\epsilon}$, including at critical levels.
We may now integrate \eqref{eq:lg-derivative}
with \eqref{eq:lg-geom} on compact intervals of regular values
and pass to the endpoints by \eqref{eq:R-small} and boundedness
of the volume terms. In \eqref{eq:tor-error} we use monotone
convergence for the four nonnegative terms. Summing over the
finitely many regular intervals gives the integrated inequality
and the integrated identity, respectively, for all
$t_0<s<t$, including critical endpoints.

\medskip
\phantomsection\label{obs:level-components}
\noindent\emph{Restriction to components.}
For $\chi=1$ and $R=0$, denote the sum of the four nonnegative
terms in \eqref{eq:tor-error} by $\cD_\varphi$. In particular,
\[
    \cP_{1,\varphi,\epsilon}(s)-\cP_{1,\varphi,\epsilon}(t)
          =\int_s^t(\cD_\varphi+\cR_{1,\varphi})\,dz .
\]
Fix a regular value $s$ and a union $U$ of components of $\Omega_s$.
Write $\cP^U(z)$ for the functional computed on $U\cap\Omega_z$.
For $t>s$ we claim
\[
    |\cP^U(s)-\cP^U(t)|
           \leq\int_s^t(\cD_\varphi+\cE_\varphi)\,dz .
\]
Indeed, $\partial U$ is smooth and $\varphi=s$ there. For
$0<h<t-s$ apply the integrated identity on the fixed open set
$U$ from $s+h$ to $t$, with lower threshold $s+h/2$. For $z>s$,
$U\cap\Omega_z$ is a union of components of $\Omega_z$.
All the Dirichlet problems split over these components. Hence
the four nonnegative terms on this union sum to at most
$\cD_\varphi(z)$, and the absolute remainders sum to at most
$\cE_\varphi(z)$. Let $h\downarrow0$ and use right continuity.
This proof needs no correspondence between the components at
different levels.

\medskip

\subsection{Proof of Proposition~\ref{prop:lg}}

\begin{proof}
Fix $t_0<s<t$ and take $s'\in(t_0,s)$. We may replace $D$ by a
smaller smooth open set containing $\{v\geq s'\}$ and compactly
contained in the original domain. Thus $v$ is positive and $C^1$
near $\ov D$, $v<s'$ on $\partial D$ and $R$ is Lipschitz on
$\ov D$. We use $s'$ as the lower threshold in the preceding
calculation.

\proofstep{1}{Approximation from below}
By Lemma~\ref{lem:flux}, $Y=A_p(\nabla v)$ and $|Y|^q=|\nabla v|^p$
belong to $W^{1,2}(D)$. The radial truncation
\[
    T_\epsilon(Y)=\left(1-\frac{\epsilon^{p-1}}{|Y|}\right)_+Y,
    \qquad T_\epsilon(0)=0,
\]
is $1$-Lipschitz and $|T_\epsilon(Y)-Y|\leq\epsilon^{p-1}$.
Choose $\epsilon_i\downarrow0$ such that
$\mu(\{|\nabla v|=\epsilon_i\})=0$. Off $\{Y=0\}$ the differential
of $T_{\epsilon_i}$ tends to the identity, while $\nabla Y=0$
almost everywhere on $\{Y=0\}$. Since
$|\nabla(T_{\epsilon_i}(Y))|\leq|\nabla Y|$, dominated convergence
gives strong convergence in $W^{1,2}$. The same conclusion, together
with uniform convergence, holds for
\[
     G_{\epsilon_i}(|\nabla v|)=\frac1q(|Y|^q-\epsilon_i^p)_+
                \longrightarrow\frac1q|Y|^q .
\]

Fix $i$. The compact set
$L_i=\{x\in\ov D:|\nabla v(x)|\geq\epsilon_i/2\}$ lies in the
open set where $v$ is $C^2$. Local smoothing followed by an arbitrarily
small Morse perturbation gives smooth Morse functions tending to
$v$ in $C^1(\ov D)$ and in $C^2$ on $L_i$. Off $L_i$ the
truncated quantities eventually vanish. On $L_i$ their first
derivatives are bounded for fixed $i$ and converge almost everywhere,
since the level $|\nabla v|=\epsilon_i$ has measure zero.

Choosing a diagonal sequence, we obtain $\varphi_i\to v$ in
$C^1(\ov D)$ with
\begin{equation}\label{eq:tor-diagonal}
    Z_i\longrightarrow -A_p(\nabla v),\qquad
    G_{\epsilon_i}(|\nabla\varphi_i|)\longrightarrow|\nabla v|^p/q
\end{equation}
uniformly and strongly in $W^{1,2}(D)$. We may require the
uniform error in the functions to be less than $2^{-i-2}$ before subtracting
$3\cdot2^{-i-2}$ from each approximant. This translation leaves
\eqref{eq:tor-diagonal} unchanged and gives
\[
    2^{-i-1}<v-\varphi_i<2^{-i},\qquad
    \{\varphi_i>z\}\uparrow\{v>z\}\quad\text{for every }z.
\]
Discarding finitely many terms ensures $\varphi_i>0$. In particular,
\[
 R_{\varphi_i}-R
    =\Div\big(Z_i+A_p(\nabla v)\big)-K(\varphi_i^\sigma-v^\sigma)
             \longrightarrow0\quad\text{in }L^2(D).
\]
Thus \eqref{eq:R-small} gives $\int_{s'}^\infty\cE_{\varphi_i}\to0$.
When the hypotheses hold near $\ov D$, with $v>0$ there and
$v<t_0$ on $\partial D$, the construction applies on $D$ itself
with lower threshold $t_0$.

\proofstep{2}{Passage to the limit}
Fix $z\in[s,t]$. Write $\Pi_i$ and $\Pi$ for the projections
on $\{\varphi_i>z\}$ and $\{v>z\}$, respectively. For data
$F_i\to F$ in $W^{1,2}(D)$ we have
\[
 \|\nabla(\Pi_i F_i-\Pi F)\|_2
   \leq\|\nabla(F_i-F)\|_2+\|\nabla(\Pi_i F-\Pi F)\|_2\longrightarrow0
\]
by the increasing exhaustion in Step~1. Poincar\'e on $D$ gives
convergence in $W^{1,2}$. Apply this to the data in the second
limit of \eqref{eq:tor-diagonal}, to $R$ and to the weighted
torsion of $D$. In particular, writing
$A_i=(1-\Pi_i)G_{\epsilon_i}(|\nabla\varphi_i|)$, we have
\[
    B_{+,i}=(qA_i+\epsilon_i^p)^{1/q}\longrightarrow A_z^{1/q}
                       \quad\text{in measure on }D .
\]
By comparison $B_{+,i}$ and the harmonic replacements of $R$
are uniformly bounded, and the torsions are bounded by $2\tau_D$.
The indicators converge pointwise even when $\{v=z\}$ has positive
volume.

Fix smooth $\eta$ and $\chi=\eta^4+\delta$. In the integrated
inequality from \eqref{eq:lg-derivative} and \eqref{eq:lg-geom},
first use \eqref{eq:R-small} to get
$\int_s^t|\widetilde{\cR}_{\chi,\varphi_i}|\,dz=o(1)$. For the remaining
volume terms use bounded convergence in measure in space. Right
continuity gives measurability in $z$, so dominated convergence
applies on $[s,t]$. After division by $n$ the residual contributes
\[
    \int_s^t\int_{\Omega_z}\chi(p^*H_zR-R)\,d\mu\,dz .
\]
The sign of the flux term follows from the minus sign in
\eqref{eq:tor-diagonal}.

Finally, let $\delta\downarrow0$ using
$\tau_{\eta^4+\delta,z}=\tau_{\eta^4,z}+\delta\tau_z$. Approximate
a Lipschitz $\eta$ uniformly and strongly in $W^{1,2}$ by smooth
$[0,1]$-valued functions, using local mollification and a partition
of unity. By comparison the change in the torsion is bounded by
the uniform change of the weight times $\tau_D$. The gradients
and their squared norms converge in $L^1$. This proves
\eqref{eq:lg-weak}.
\end{proof}

\medskip

\Needspace{13\baselineskip}
\section{An interior estimate for the pressure}\label{sec:cut}

To state the estimate, we measure the contribution of $\Delta K$
on the superlevel sets of $u$ inside a ball. For $B=B_s(y)$,
put $m(B)=\inf_B u$. For each $t>0$, let
\[
     -\Delta\tau_{B,t}=n\quad\text{in }B\cap\{u>t\},\qquad
     \tau_{B,t}\in W^{1,2}_0(B\cap\{u>t\}).
\]
We extend $\tau_{B,t}$ by zero and set
\begin{equation}\label{eq:main-mass}
     \cL(B)=\int_0^\infty t^{p^*-1}
               \left(\int_B\tau_{B,t}\Delta K\,d\mu\right)dt .
\end{equation}
We denote by $\tau_B$ the solution of $-\Delta\tau_B=n$ in $B$
with zero boundary values. Since $0\leq\tau_{B,t}\leq\tau_B$
and $\tau_{B,t}=0$ for $t\geq\sup_B u$, the integral is finite.
It vanishes whenever $K$ is constant. Since $\tau_{B,t}$
decreases as $t$ increases, integration over $(0,t)$ gives
\begin{equation}\label{eq:single-level}
        t^{p^*}\int_B\tau_{B,t}\Delta K\,d\mu\le p^*\cL(B).
\end{equation}

The following estimate is the main result of this section.

\Needspace{7\baselineskip}
\begin{lemma}\label{lem:pack-press}
There exist positive constants $\epsilon_*$ and $C$, depending
only on $n$ and $p$, such that for every $B=B_s(y)$,
\begin{equation}\label{eq:pack-press}
 \cL(B)\le \epsilon_*s^{-p}m(B)^p\mu(B)
 \quad\Longrightarrow\quad
 s^p\sup_{B_{s/2}(y)}P\le C(\sup_B w)^{p-1}.
\end{equation}
\end{lemma}

We adapt the point selection and first contact arguments of
He, Sun, and Wang \cite{HSW}. After rescaling, we have
$P(x)=w(x)=1$ and $P\leq H=1+o(1)$ on balls whose radii tend
to infinity. We first prove that $w\geq c r^q$ on an annulus,
where $r$ is the distance from a point $x'$ near $x$. To show
that $w$ cannot touch a smaller multiple of $r^q$ beyond this
annulus, we use Proposition~\ref{prop:weak} twice, first to
estimate $\Delta K$ and then to control the mean of $1-P/H$.

\medskip

\subsection{Choice of a point and rescaling}
We argue by contradiction. Under the change
\[
 g\mapsto s^{-2}g,\qquad u\mapsto u/m,\qquad
 K\mapsto s^p m^{p/k}K ,
\]
where $s,m>0$, $P$ is multiplied by $s^pm^{(p-1)/k}$.
The factors due to the metric in $\tau$ and $\Delta K$ cancel.
Since $p^*-p/k=p$, changing variables in \eqref{eq:main-mass}
gives, for any ball $B$,
\begin{equation}\label{eq:mass-scale}
 \cL_{\rm new}(B)=s^{p-n}m^{-p}\cL_{\rm old}(B).
\end{equation}
Hence \eqref{eq:pack-press} is invariant under this change.
If the lemma is false, we may take $\epsilon_*=1/j$ and $C=j$
and normalize the radius and the infimum of $u$ to be one.
We obtain a sequence of unit balls $B=B_1(y)$, possibly on
different manifolds, such that
\[
 \inf_B u=1,\qquad
 \cL(B)/\mu(B)\to0,\qquad \sup_{B/2}P\to\infty .
\]
We omit the subscript $j$. By \eqref{eq:pic} with a cut-off
supported in $B$ and equal to one on $(7/8)B$, we have
$\fint_{(7/8)B}K\leq C$. By the mean value inequality,
\[
 \sup_{(3/4)B}K\leq C,\qquad \sup_B w=k^{1/q} .
\]

Let $x$ be a maximum point of
\[
 (3/4-d(y,\cdot))^pP\qquad\text{on }\ov B_{3/4}(y).
\]
Putting $h=3/4-d(y,x)$, $w_x=w(x)$, $P_x=P(x)$ and
$D_x=w_xP_x$, we obtain
\[
 h^pP_x\geq 4^{-p}\sup_{B/2}P\longrightarrow\infty.
\]
We make a second change with $s=\lambda=(w_x^{p-1}/P_x)^{1/p}$
and $m=w_x^{-k}$. Then
\[
 w_{\rm new}=\frac{w_{\rm old}}{w_x},\qquad
 P_{\rm new}=\frac{P_{\rm old}}{P_x},\qquad
 K_{\rm new}=\frac{K_{\rm old}}{D_x}.
\]
Set $U=h/\lambda$ and $S=(\sup_B w_{\rm old})/w_x\geq1$. Since
\[
 \left(\frac{U}{S^{1/q}}\right)^p
   =\frac{h^pP_x}{(\sup_B w_{\rm old})^{p-1}}\to\infty ,
\]
we may take $T=(US^{1/q})^{1/2}$, so that
\[
 T\to\infty,\qquad T/U\to0,\qquad S=o(T^q).
\]
In what follows all quantities are taken in the new metric,
and we write $B_s=B_s(x)$. On $B_{4T}$ the original distance
from $y$ is at most $3/4-h+4T\lambda$. By the choice of $x$,
\begin{equation}\label{eq:hp-peak}
 w(x)=P(x)=1,\quad w\leq S\ \text{on }B_{4T},\quad
 1\leq H:=\sup_{B_{4T}}P\leq(1-4T/U)^{-p}\to1 .
\end{equation}
Put $L_\rho=(H/(nq^{p-1}))^{1/p}$. By \eqref{eq:P}, we have
$|\nabla w|^p\leq qwH/n$. Thus integrating along minimizing
geodesics from $x$, we obtain on $B_{4T}$
\begin{equation}\label{eq:hp-upper}
 |\nabla w^{1/q}|\leq L_\rho,\qquad
 0\leq K\leq Hw\leq H(1+L_\rho d(x,\cdot))^q .
\end{equation}

\begin{lemma}\label{lem:fixed-potential}
After passing to a subsequence there exists $a\in[0,1]$ such
that, for each fixed $L>0$,
\begin{equation}\label{eq:hp-freeze}
 \fint_{B_L}|K-a|\,d\mu\to0,\qquad \sup_{B_L}K\leq a+o(1).
\end{equation}
\end{lemma}

\begin{proof}
Passing to a subsequence, we may assume that $D_x\to\infty$
or that $D_x$ is bounded. In the first case $K\leq C/D_x$
on $B_{4T}$ and we take $a=0$. In the second case, writing
$\widetilde B$ for the original unit ball after rescaling, we have
\[
 \cL(\widetilde B)=D_x^k\cL_{\rm old}(B),\qquad
 \mu(B_1)=\lambda^{-n}\mu_{\rm old}(B^{\rm old}_\lambda(x))
              \geq c\mu_{\rm old}(B)
\]
by \eqref{eq:mass-scale}, $(w_x/\lambda)^p=D_x$ and volume
comparison. Thus $\cL(\widetilde B)=o(\mu(B_1))$.

By \eqref{eq:hp-upper}, we may choose $\ell>0$ depending only
on $L,n,p$ such that $B_{2L}\subset\widetilde B\cap\{u>\ell\}$
for all large $j$. By Laplacian comparison,
\[
 -\Delta\left(\frac{(2L)^2-d(x,\cdot)^2}{2}\right)\leq n .
\]
The function in parentheses belongs to $W^{1,2}_0(B_{2L})$
by truncation. Hence $\tau_{\widetilde B,\ell}\geq 3L^2/2$ on
$B_L$. By \eqref{eq:single-level},
\begin{equation}\label{eq:hp-smallmass}
 \int_{B_L}\Delta K\leq C_L\cL(\widetilde B)=o(\mu(B_1)).
\end{equation}

Take a further subsequence with $\fint_{B_1}K\to a$ and denote
by $h_J$ the harmonic replacement of $K$ on $B_{4J}$ for fixed
$J>2$. Since $h_J-K\geq 0$ has zero boundary values, testing with
the torsion of $B_{4J}$ gives
\[
 n\int_{B_{4J}}(h_J-K)
 =\int_{B_{4J}}\tau_{B_{4J}}\Delta K
 \leq CJ^2\int_{B_{4J}}\Delta K=o(\mu(B_1)).
\]
Here we have used the zero boundary estimate of
Section~\ref{sec:pre}. In particular $\fint_{B_1}h_J\to a$.
For $1\leq L\leq J/2$, the Harnack inequality gives
\[
 \sup_{B_L}h_J-\inf_{B_L}h_J
 \leq C(L/J)^\theta\sup_{B_J}h_J
 \leq C'(L/J)^\theta\fint_{B_1}h_J .
\]
The first inequality follows by applying Harnack to the
difference between $h_J$ and its infimum on successively smaller
balls and iterating the oscillation estimate. Since $K\leq h_J$,
we obtain
\[
 \limsup_j\left(\fint_{B_L}|K-a|+(\sup_{B_L}K-a)_+\right)
 \leq C(L/J)^\theta a .
\]
Letting $J\to\infty$ gives \eqref{eq:hp-freeze} for $L\geq 1$
and hence for every $L>0$ by volume comparison. Taking averages
in \eqref{eq:hp-upper} and then letting $L\downarrow0$ gives $a\leq 1$.
\end{proof}

\medskip

\subsection{A comparison for the pressure on fixed balls}
We introduce the functions
\begin{equation}\label{eq:rho}
 \rho=\frac{w^{1/q}}{L_\rho},\qquad
 \rho_0=\frac{(w-a)_+^{1/q}}{L_\rho},\qquad
 \pi=\frac PH,\qquad d=1-\pi .
\end{equation}
Here $d$ is the pressure deficit, while $d(x,y)$ denotes distance.
Since
\[
 |\nabla\rho|^p=\pi-\frac{K}{Hw}\leq 1,
\]
$\rho$ is locally $1$-Lipschitz on $B_{4T}$ and $w$ is uniformly
Lipschitz on each fixed ball. Together with \eqref{eq:hp-upper} and \eqref{eq:hp-freeze}
this yields
\begin{equation}\label{eq:upper}
 w\geq a-o(1)\quad\text{on each fixed ball},\qquad
 w\leq(1+L_\rho d(x,\cdot))^q\quad\text{on }B_{4T}(x).
\end{equation}
Indeed a fixed gap below $a$ would persist on a ball of fixed
radius. As $K\leq Hw$ and $H\to1$, relative volume comparison
would contradict \eqref{eq:hp-freeze} on a larger fixed ball.

The chain rule and $\Div W=P$ give
\begin{equation}\label{eq:radius-flux}
 X=\rho A_p(\nabla\rho)=nW/H,\qquad
 \Div X=n\pi,\qquad |X|\leq\rho.
\end{equation}
Where $\rho_0>0$ the same flux is $\rho_0 A_p(\nabla\rho_0)$.
Concavity gives
\[
 0\leq\rho-\rho_0\leq a^{1/q}/L_\rho .
\]

The estimate \eqref{eq:hp-freeze} gives only a one-sided
pointwise bound for $K$. To estimate $|\nabla\rho_0|$, we
replace $K$ in $P$ by a constant $c$ and write
\[
 g_c=K-c,\qquad Y_c=\frac{At+c}{w}=P-\frac{g_c}{w},\qquad
 t=|\nabla w|^p,\quad A=n/q.
\]
On $\{t>0\}$ we use the identity for $\cB\nabla P$ at the end
of Subsection~\ref{sec:field}. Since $\nabla g_c=\nabla K$,
differentiation gives
\[
 \cB\nabla Y_c=n(p-1)\cJ+(p-1)w^{-n}g_c W .
\]
We subtract $n(p-1)w^{-n}g_cW$ from both sides and take the
divergence. The term involving $\nabla g_c$ cancels the last
term in $n(p-1)\Div\cJ$ by \eqref{eq:basic}. Hence
\begin{equation}\label{eq:frozen}
\begin{aligned}
 \Div\big(\cB\nabla Y_c-n(p-1)w^{-n}g_c W\big)
 &=n(p-1)w^{1-n}Q\\
 &\quad -(n-1)(p-1)w^{-n}g_c(P-nt/w).
\end{aligned}
\end{equation}

From now on we take $c=Ha$ and set
\[
 D_c=1-\frac{Y_c}{H}=d+\frac{g_c}{Hw}.
\]
On $\{\rho_0>0\}$ we have
\begin{equation}\label{eq:frozen-radius}
 |\nabla\rho_0|^p=\frac{At}{H(w-a)}
       =1-\frac{w}{w-a}D_c .
\end{equation}

\begin{lemma}\label{lem:frozen-local}
Fix $l>1$ and $\delta>0$. On $B_l(x)\cap\{\rho_0\geq\delta\}$,
\begin{equation}\label{eq:band-lower}
 D_c\geq-o(1),\qquad |\nabla\rho_0|\leq 1+o(1).
\end{equation}
Moreover, there exist $h>0$ and $0<\upsilon<1/8$, independent
of $j$, such that for $Y=\min((D_c)_+,\upsilon)$,
\begin{equation}\label{eq:small-ball-H}
 \fint_{B_{2h}(y)}Y\leq C\inf_{B_h(y)}Y+o(1)
\end{equation}
uniformly for $y$ in this set.
\end{lemma}

\begin{proof}
By the Lipschitz bound for $w$ on $B_{l+1}(x)$ we may choose
$h>0$ such that $B_{16h}(y)\subset B_{l+1}(x)\cap\{\rho_0>\delta/2\}$.
On this ball $c_\delta\leq w-a\leq w\leq C_l$. By
\eqref{eq:hp-upper}, \eqref{eq:hp-freeze} and volume comparison,
for fixed $Q_0>\max(n,2)$ we have
\[
 \|g_c\|_{Q_0,B_{16h}(y)}=o(1).
\]
Choose $\upsilon$ so small that
\[
 D_c<3\upsilon\quad\Longrightarrow\quad
 At=H(w-a-wD_c)\geq Hc_\delta/2 .
\]
On this open set $\cB$ is uniformly elliptic. Since $Q\geq 0$,
\eqref{eq:frozen} gives
$\Div(\cB\nabla D_c)\leq F+\Div B_0$, where
\[
 F=\frac{(n-1)(p-1)}{H}w^{-n}g_c(P-nt/w),\qquad
 B_0=-\frac{n(p-1)}{H}w^{-n}g_c W .
\]
Extend $\cB$ measurably to $B_{16h}(y)$ with the same
ellipticity bounds and $F,B_0$ by zero. Let $\xi$ solve
$\Div(\cB\nabla\xi)=F+\Div B_0$ on this ball with zero
boundary values. By \eqref{eq:dirichlet},
\[
 \|\xi\|_\infty\leq
 C\big(h^2\|F\|_{Q_0/2,B_{16h}(y)}+h\|B_0\|_{Q_0,B_{16h}(y)}\big)=o(1).
\]
It follows that $Z=\min(D_c-\xi,\upsilon)$ is a supersolution
of the homogeneous equation on $B_{16h}(y)$. Indeed, this follows
by truncation on $\{D_c<3\upsilon\}$, and $Z=\upsilon$ a.e. on
$\{D_c>2\upsilon\}$ for all large $j$.

Since $d\geq 0$, we have $Z_-\leq |g_c|/(Hw)+\|\xi\|_\infty$.
By \eqref{eq:linear-max} applied to the subsolution $-Z$,
\[
 \|Z_-\|_{\infty,B_{4h}(y)}\leq C\|Z_-\|_{2,B_{16h}(y)}=o(1).
\]
Thus $D_c\geq-o(1)$ on $B_{4h}(y)$ by continuity, which gives
\eqref{eq:band-lower} by \eqref{eq:frozen-radius}. Moreover,
on $B_{4h}(y)$ the nonnegative supersolution
$Z+\|Z_-\|_{\infty,B_{4h}(y)}$ differs from $Y$ by $o(1)$ a.e.
Applying \eqref{eq:wh} to this supersolution and using continuity
of $Y$, we obtain \eqref{eq:small-ball-H}.
\end{proof}

\medskip

\subsection{A lower bound for $w$ on an annulus}\label{sec:pick}
The preceding lemma applies where $w-a$ has a positive lower
bound. When $a=1$, we have $w(x)=a$ and we must first move the
center a bounded distance.

\begin{lemma}\label{lem:contact-annulus}
There exists a point $x'\in B_2(x)$ such that, writing
$r=d(x',\cdot)$, $B_s=B_s(x')$ and $\mu_1=\mu(B_1)$, we have
$\int_{B_1}\pi\geq c\mu_1$ for large $j$. There are radii
$A_*,B_*$ with
\[
 A_*\longrightarrow\infty,\qquad B_*/A_*\longrightarrow\infty,
 \qquad B_*<T/4
\]
such that
\begin{equation}\label{eq:initial-band}
 \rho\geq 4r/5\quad(A_*\leq r\leq B_*),\qquad
 \int_{A_*<r<B_*}d=o(\mu_1).
\end{equation}
\end{lemma}

\begin{proof}
\proofstep{1}{Choice of $x'$}
We claim that we may choose $x'\in B_2(x)$ with
\begin{equation}\label{eq:band-seed}
 D_c(x')=o(1),\qquad 0<c_2'\leq\rho_0(x')\leq C .
\end{equation}
If $a<1$, take $x'=x$. By \eqref{eq:hp-freeze},
\[
 \rho_0(x)=\frac{(1-a)^{1/q}}{L_\rho},\qquad
 D_c(x)=1-\frac1H+\frac{g_c(x)}{H}\leq o(1).
\]
Use \eqref{eq:band-lower} for the reverse bound.
The constants may depend on $a$.

We now consider $a=1$. In this step only we write $r=d(x,\cdot)$ and $B_s=B_s(x)$.
Set
\[
 U(t)=1+(L_\rho t)^q,\qquad B(t)=tU(t)^{-A}.
\]
By \eqref{eq:band-lower}, $\max(\rho_0,\delta)$ is locally
$(1+o(1))$-Lipschitz on every fixed ball. Integrate this bound from $x$
along minimizing segments, then let $\delta\downarrow0$.
By \eqref{eq:upper}, on fixed balls
\[
 \rho_0\leq r+o(1),\qquad 1-o(1)\leq w\leq U(r)+o(1).
\]
The fluxes satisfy
\[
 \Div(w^{-A}X)=n(K/H)w^{-A-1},\qquad
 \Div(B(r)\nabla r)\leq n U(r)^{-A-1}.
\]
Indeed, $\ip X{\nabla w}=qw|\nabla\rho|^p$ and
$|\nabla\rho|^p=\pi-K/(Hw)$ give the first identity by
\eqref{eq:radius-flux}. The second follows from Laplacian
comparison and $B'(r)+(n-1)B(r)/r=nU(r)^{-A-1}$. There is no mass at the
center since $B(r)=O(r)$.

Fix $0<s<1/2$ so small that $B$ increases on $[0,3s]$
for large $j$. Testing both relations with a cut-off equal to one on $B_s$
and decreasing linearly to zero at $2s$, we obtain
\[
 \frac1s\int_{s<r<2s}w^{-A}\ip{X}{\nabla r}
 \geq \frac1s\int_{s<r<2s}B(r)-o(\mu(B_{2s})).
\]
Here we have used $K/H\to1$ in mean and $w\leq U(r)+o(1)$.
The annulus contains a ball of radius $s/4$ centered on a ray.
Thus by volume comparison,
\[
 \fint_{s<r<2s} w^{-A}|X|\geq\fint_{s<r<2s} B(r)-o(1).
\]
By Chebyshev's inequality, $K/H=1+o(1)$ uniformly off a set of
relative volume $o(1)$. Both integrands are bounded, so the last
inequality gives a point $x'$ outside this set at which
\[
 B(r)-o(1)\leq w^{-A}|X|
 \leq w^{-A}\frac{(w-K/H)^{1/q}}{L_\rho}
 = B(\rho_0)+o(1)\leq B(r)+o(1).
\]
Here we used $w\geq 1-o(1)$, $\rho_0\leq r+o(1)$ and the
monotonicity of $B$ on $[0,3s]$. Since $B(r)\geq B(s)\geq c_s>0$,
we have $\rho_0(x')\geq c'_s>0$. At this point
$w^{-A}|X|=B(\rho_0)|\nabla\rho_0|^{p-1}$, so
$|\nabla\rho_0(x')|\to1$. Now \eqref{eq:frozen-radius} gives
\eqref{eq:band-seed}.

\proofstep{2}{Propagation of the estimate for the pressure}
From now on $r=d(x',\cdot)$ and $B_s=B_s(x')$. Set
$d_0=\rho(x')\leq C$. By $|\nabla\rho|\leq 1$,
\[
 \rho\leq r+d_0\quad\text{on }B_{2T}.
\]
Also $\rho$ is $1$-Lipschitz on $B_{3T/2}$, since minimizing
geodesics between its points stay in $B_{3T}\subset B_{4T}(x)$.

Fix $0<\delta<1/8$ with $\rho_0(x')>8\delta$ by
\eqref{eq:band-seed}. For fixed large $L$ let $U_L$ be the
component of $B_{2L}\cap\{\rho_0>\delta\}$ containing $x'$.
Choose a smooth nondecreasing cut-off $\chi_0$ equal to zero
below $2$ and one above $3$. Set
\[
 \chi=
 \begin{cases}
 \chi_0(\rho_0/\delta)&\text{on }U_L,\\
 0&\text{on }B_{2L}\setminus U_L .
 \end{cases}
\]
It is locally Lipschitz since it vanishes near the relative
boundary of $U_L$. We claim
\begin{equation}\label{eq:initial}
 \mu_1^{-1}\int_{B_L}\chi d\,d\mu\longrightarrow0
 \qquad(L\text{ fixed}).
\end{equation}

Apply Lemma~\ref{lem:frozen-local} with $l=2L+2$. Choose a
maximal $h/8$-separated subset of $U_L$ containing $x'$.
The number of its points is bounded in terms of $L,\delta$
by volume comparison. Their $h/4$-balls cover $U_L$ and
their intersection graph is connected, since each ball meets
the connected set $U_L$. If two such balls meet, the $h$-ball
about the second center lies in the $2h$-ball about the first.
Thus its infimum of $Y$ is bounded by a fixed multiple of the
mean of $Y$ on the latter ball. Starting from $Y(x')=o(1)$
and applying \eqref{eq:small-ball-H} successively, we deduce
that all these means tend to zero. Since $w\geq c_\delta$ on $U_L$
and
\[
 0\leq d\leq \upsilon^{-1}Y+\frac{|g_c|}{Hw},
\]
\eqref{eq:initial} follows from \eqref{eq:hp-freeze} and the
covering. By \eqref{eq:band-seed} and the local Lipschitz
bound for $\max(\rho_0,\delta)$, $\chi=1$ on a ball of fixed
positive radius about $x'$ contained in $B_1$. In particular
$\int_{B_1}\pi\geq c\mu_1$ for all large $j$.

\proofstep{3}{Comparison with the distance}
Choose $L\to\infty$ diagonally so slowly that $L<T/4$ and
\eqref{eq:initial} still holds. Use this $L$ in $\chi$.

Wherever $\nabla\chi$ can be nonzero,
we have $X=\rho_0 A_p(\nabla\rho_0)$. Hence
\[
 \ip{X}{\nabla\chi}\geq 0,\qquad \Div(\chi X)\geq n\chi\pi .
\]
Write $V(s)=\int_{B_s}\chi$. Coarea makes $V$ locally absolutely
continuous. Testing with radial cut-offs approaching $\mathbf1_{B_s}$
gives for almost every $1\leq s\leq L$
\[
 nV(s)-o(\mu_1)\leq\int_{\partial B_s}\chi\ip X{\nabla r}
 \leq\int_{\partial B_s}\chi\rho .
\]
The error is uniform by \eqref{eq:initial} and the sphere integrals
are understood by coarea. Subtracting from $(s+d_0)V'(s)$ gives
\begin{equation}\label{eq:volume-diff}
 \left(\frac{V(s)}{(s+d_0)^n}\right)'
 \geq\frac{\int_{\partial B_s}\chi(s+d_0-\rho)-o(\mu_1)}
           {(s+d_0)^{n+1}} .
\end{equation}

The integrand is nonnegative. Since $V(1)\geq c\mu_1$ by Step~2, we may integrate
\eqref{eq:volume-diff} first from $1$ to $s$, then from $s$ to $2s$.
By the Bishop--Gromov volume comparison theorem this gives
\[
 \begin{aligned}
 c s^n\mu_1\leq V(s)&\leq\mu(B_s)\leq s^n\mu_1 &&(1\leq s\leq L),\\
 V(2s)-V(s)&\geq c' s^n\mu_1 &&(1\leq s\leq L/2).
 \end{aligned}
\]
Indeed $((2s+d_0)/(s+d_0))^n$ is uniformly greater than one.
Retaining the nonnegative term in \eqref{eq:volume-diff} yields
\[
 \int_{1<r<L}\frac{\chi(r+d_0-\rho)}{(r+d_0)^{n+1}}\,d\mu
 \leq C\mu_1 .
\]
Divide $[\sqrt L,L]$ into $\lfloor\sqrt{\log L}\rfloor$ intervals
of equal logarithmic length. On one interval $[A_0,B_0]$ the
integral is $o(\mu_1)$ and
\[
 A_0\to\infty,\qquad B_0/A_0\to\infty,\qquad B_0\leq L .
\]

We shall use two consequences of this choice.
For large indices, each shell $A_0\leq s<r<2s\leq B_0$ contains
a point in $U_L$ with $\rho_0>9r/10$. Otherwise
$r+d_0-\rho\geq r/10-C$ wherever $\chi>0$ on the shell, since
$\rho-\rho_0$ is bounded. The lower bound for $V(2s)-V(s)$ would then give
a contribution of at least $c\mu_1$ to the integral on $[A_0,B_0]$.

Conversely no point of $U_L$ with $2A_0<r<B_0/2$ can satisfy
\[
 \tfrac12\leq\rho_0/r\leq\tfrac45 .
\]
Indeed, writing $s$ for its radius, the Lipschitz bound for $\rho$
would give on the ball of radius $s/100$ about this point
\[
 \rho_0\geq s/2-s/100-C>3\delta,\qquad
 r+d_0-\rho\geq s/5-2s/100-C\geq s/10.
\]
This connected ball lies in $U_L$ with $\chi=1$ and has volume
at least $cs^n\mu_1$ by relative comparison, again impossible.

\proofstep{4}{The lower bound on the whole annulus}
Let $\lambda$ denote the dilation in the $L^1$ Poincar\'e
inequality. We claim that, for fixed $C_1>8\lambda$ and
sufficiently small $c_1\in(0,1/4)$, the shell
$s\leq r\leq 2s$ lies in one component of
$\{c_1s<r<C_1s\}$ whenever $c_1s\geq 1$ and $C_1s\leq L$.
Otherwise let $U$ be one of the components meeting this shell.
Consider the function
\[
 \mathbf1_U\min\{1,(r/(c_1s)-1)_+\}\quad\text{on } B_{4\lambda s}.
\]
It is locally Lipschitz, since $4\lambda<C_1$ and it vanishes
at the inner boundary. It takes the values zero and one on
two balls of radius $s/8$ in $B_{4s}$, each of volume
at least $cs^n\mu_1$. Poincar\'e on $B_{4s}$ gives
\[
 c s^n\mu_1\leq C c_1^{-1}\mu(B_{2c_1s})
           \leq C' c_1^{n-1}s^n\mu_1 ,
\]
a contradiction for small $c_1$.

When $c_1s>2A_0$ and $C_1s<B_0/2$, join a point where
$\rho_0/r>9/10$ to
any point of the shell by a path in this larger annulus.
A first point with $\rho_0/r=4/5$ would still be in $U_L$,
since up to that point $\rho_0>\delta$. The gap just proved
excludes this. Consequently $\rho\geq\rho_0\geq 4r/5$ and $\chi=1$
on the whole shell. Taking $A_*=3A_0/c_1$ and
$B_*=B_0/(3C_1)$ and using \eqref{eq:initial}, we obtain
\eqref{eq:initial-band}.
\end{proof}

\medskip

\subsection{The first radius of contact}\label{sec:neck}
Let $x',r,B_s$ and $\mu_1$ be as in Lemma~\ref{lem:contact-annulus}.
By \eqref{eq:hp-peak} and \eqref{eq:initial-band},
\[
 \tfrac45 B_*\leq\sup_{B_{2T}}\rho\leq S^{1/q}/L_\rho=o(T).
\]
Thus on the sphere of radius $3S^{1/q}/L_\rho>B_*$ we have
$\rho<r/2$. Let $R$ be the first radius beyond $A_*$ at which
$\rho\leq r/2$ somewhere. Compactness and continuity along minimizing
segments give $B_*<R=o(T)$ and a point $y_c$ of radius $R$ with
\begin{equation}\label{eq:contact}
 \rho(y_c)=R/2,\qquad \rho\geq r/2\quad(A_*\leq r\leq R).
\end{equation}
In particular
\begin{equation}\label{eq:comparability}
\begin{gathered}
 c r^q\leq w\leq C r^q\qquad (A_*\leq r\leq R),\\
 0\leq P\leq H,\quad 0\leq K\leq Hw,\quad \rho\leq r+C
     \qquad\text{in } B_R .
\end{gathered}
\end{equation}

We shall use the divergence of two vector fields, $X$ and
$\rho^{-n}X$. Put
\[
 e_0=\frac{K}{Hw},\qquad z=|\nabla\rho|,\qquad z^p=\pi-e_0=1-d-e_0.
\]
Since $\ip{X}{\nabla\rho}=\rho z^p$, we have
\begin{equation}\label{eq:vc-source}
 \Div(\rho^{-n}X)=n\rho^{-n}(\pi-z^p)=n\rho^{-n}e_0\geq 0 .
\end{equation}

\begin{lemma}\label{lem:contact-volume}
With $V(s)=\mu(B_s)$ and $N_s=s^n\mu_1$, we have
\begin{equation}\label{eq:forcedvol}
 cN_s\leq V(s)\leq N_s\qquad (1\leq s\leq R).
\end{equation}
Moreover, setting $I(s)=\int_{B_s}d$, we have for a.e. $s\leq R$
\begin{equation}\label{eq:propagate-ball}
 \begin{aligned}
 \frac{s}{q}\int_{\partial B_s}(d+e_0)&\leq nI(s)+d_0 V'(s),\\
 \int_{\partial B_s}(s+d_0-\rho)&\leq nI(s)+d_0 V'(s),
 \end{aligned}
\end{equation}
where $d_0=\rho(x')$.
\end{lemma}

\begin{proof}
Choose a fixed $b>1+\sup_j d_0$ and take a nonincreasing
function $\eta$ equal to one on $[0,b]$ and zero on $[2b,\infty)$.
Since $A_*/R\to0$, $\rho\geq r/2$ on $R/2\leq r\leq R$ for large $j$.
Thus $\eta(\rho)$ on $B_R$, extended by zero, is supported in
$B_{R/2}$. We may take $\eta$ smooth. Since $\eta(\rho)=1$ on $B_1$,
\begin{align*}
 \int_{B_{R/2}}\Div(\rho^{-n}X)
 &\geq -\int_{B_R}\eta'(\rho)\rho^{-n}\ip X{\nabla\rho}\\
 &\geq (2b)^{-n}\int_{B_R}\eta(\rho)\Div X\\
 &\geq n(2b)^{-n}\int_{B_1}\pi\geq c\mu_1 .
\end{align*}
Here we used \eqref{eq:vc-source}, $\ip X{\nabla\rho}\geq 0$
and Lemma~\ref{lem:contact-annulus}. Testing \eqref{eq:vc-source}
instead with a cut-off from $B_{R/2}$ to $B_R$, and using
$|X|\leq\rho$ and $\rho\geq R/4$ on the intervening annulus, we get
\[
 c\mu_1\leq \frac C R\int_{B_R\setminus B_{R/2}}\rho^{1-n}
        \leq CR^{-n}V(R).
\]
Now \eqref{eq:forcedvol} follows by Bishop--Gromov volume comparison.

Testing $\Div X=n\pi$ with radial cut-offs gives for a.e. $s\leq R$
\[
 nV(s)-nI(s)\leq\int_{\partial B_s}\rho(1-d-e_0)^{1/q}.
\]
Using $\rho\leq s+d_0$, the concavity estimate
$(1-d-e_0)^{1/q}\leq 1-(d+e_0)/q$ and $sV'(s)\leq nV(s)$ gives
the first inequality in \eqref{eq:propagate-ball}. Bounding
$(1-d-e_0)^{1/q}$ by one gives the second.
\end{proof}

By the first inequality in \eqref{eq:propagate-ball},
$I'\leq nq I/s+C\mu_1s^{n-2}$ on $[1,R]$. Multiplying by
$s^{-nq}$ and integrating gives, for each fixed $A>1$,
\begin{equation}\label{eq:finite-propagate}
 \frac{I(t)}{N_t}\leq C_A\left(\frac{I(s)}{N_s}+s^{-1}\right)
 \qquad (1\leq s\leq t\leq\min(As,R)).
\end{equation}

Take $s_-=\sqrt{A_*B_*}$. For $s$ any fixed positive multiple of $s_-$,
\[
 I(s)/N_s\to0,\qquad N_s^{-1}\int_{B_s}e_0\to0 .
\]
Indeed $B_{A_*}$ contributes at most $(A_*/s)^n$ to the first
mean and \eqref{eq:initial-band} controls the rest. For the second,
integrate \eqref{eq:propagate-ball} on $[\kappa s,s]$ with
$0<\kappa<1$ fixed, using $I(t)\leq I(s)$ there. The remaining
ball contributes at most $\kappa^n$ since $e_0\leq 1$. Let
$\kappa\downarrow0$.

For Sobolev--Poincar\'e on enlarged balls choose
\[
 N=n+1,\quad m=\frac{2N}{N+1},\quad m^*=\frac{2N}{N-1},\quad
 \theta=\frac1N .
\]
Let $\lambda$ be the $L^m$ Poincar\'e dilation. Fix
$\Lambda>64\lambda$ and $C_*=2048\Lambda$. In order to rule out \eqref{eq:contact}, it suffices to show that
\begin{equation}\label{eq:no-mean}
 \max_{s_-\leq s\leq R/C_*}\frac{I(s)}{N_s}\longrightarrow0 .
\end{equation}
Indeed, \eqref{eq:finite-propagate} would then give $I(R)=o(N_R)$,
whereas the second inequality in \eqref{eq:propagate-ball}
would imply
\[
 \int_{B_R\setminus B_{R/2}}(r+d_0-\rho)
 \leq nR I(R)+d_0V(R)=o(R N_R).
\]
On a minimizing geodesic from $x'$ to $y_c$ take $y$ at
distance $15R/16$ from $x'$. By \eqref{eq:contact} and the
Lipschitz bound for $\rho$, on $B_{R/32}(y)$ we have
\[
 r\geq 29R/32,\qquad \rho\leq 19R/32,\qquad r+d_0-\rho\geq R/4 .
\]
This ball lies in the annulus and has volume at least $cN_R$
by relative volume comparison and \eqref{eq:forcedvol}.
Since $r+d_0-\rho\geq 0$ on $B_R$, we obtain a contradiction.

The interval in \eqref{eq:no-mean} is nonempty for large $j$
since $R/s_-\to\infty$. Assume that \eqref{eq:no-mean} fails.
We may take a subsequence on which the maximum exceeds a
fixed positive number. For any sufficiently small $\varepsilon>0$
below this number let $s_+$ be the first radius in $[s_-,R/C_*]$
at which $I(s)/N_s$ reaches $\varepsilon$. Since $I(s_-)/N_{s_-}\to0$,
continuity and \eqref{eq:finite-propagate} give
\[
 I(s_+)=\varepsilon N_{s_+},\qquad s_+/s_-\longrightarrow\infty.
\]
Put $S_0=128\Lambda s_+$, so $2S_0\leq R/8$. Then
\begin{equation}\label{eq:bootstrapmean}
 I(s)\leq C\varepsilon N_s\qquad(s_-/8\leq s\leq 2S_0).
\end{equation}
Use monotonicity of $I$ below $s_-$, the definition up to $s_+$
and \eqref{eq:finite-propagate} with fixed ratio $256\Lambda$
thereafter.

We shall bound $I(s_+)/N_{s_+}$ by
$C\varepsilon^{1+\theta/2}+o(1)$. Throughout, constants are
independent of $\varepsilon$ and the sequence index. All $o(1)$
terms tend to zero for fixed $\varepsilon$.

\medskip

\subsection{Estimates for the potential and the pressure}
\label{subsec:tor-transfer}
In Lemma~\ref{lem:fixed-potential} the radius of the ball
was fixed. For the estimates between $s_-$ and $s_+$, we first
use a single outer level to control $\Delta K$ on the smaller
balls. We then use \eqref{eq:basic} with one test function
supported in a large annulus. Put
\[
 \cU=\{s_-/8<r<4\Lambda s_+\},\qquad
 \cV=\{s_-<r<\Lambda s_+/2\},\qquad
 g=\frac{r|\nabla K|}{Hw}.
\]

\begin{lemma}\label{lem:contact-weight}
For all sufficiently large $j$, we have
\begin{equation}\label{eq:clear-source}
 \int_{\cU}r^{-n}(e_0+g)\leq C\varepsilon\mu_1,\qquad
 \int_{\cU}r^{-n}(e_0^2+g^2)\leq C\varepsilon^2\mu_1
\end{equation}
and
\begin{equation}\label{eq:clear-gradient}
 \int_{\cV} r^{2-n}(\varepsilon+d)^{-\theta}
          |\nabla d|^2\leq C\varepsilon\mu_1 .
\end{equation}
\end{lemma}

\begin{proof}
\proofstep{1}{An estimate for $\Delta K$}
Choose a smooth domain $B_{2R/3}\Subset D\Subset B_R$.
For $0<s\leq S_0$ put
\[
 t_s=k^{k/q}(L_\rho s)^{-\alpha},
 \qquad \{u>t_s\}=\{\rho<s\}.
\]
On $\partial D$ we have $\rho\ge R/3>S_0$ by \eqref{eq:contact}.
Also $D\cap\{\rho<S_0\}\subset B_{2S_0}$ since $A_*<2S_0$.
At the outer level $t_{S_0}$, harmonic comparison gives
$H_{t_{S_0}}P-P\leq H-P=Hd$. Thus \eqref{eq:weak-mean} and
\eqref{eq:bootstrapmean} imply
\[
 0\leq\cP_D(t_{S_0})
 \leq C S_0^{-q(n-1)}I(2S_0)
 \leq C\varepsilon\mu_1 S_0^{-\alpha},
\]
since $q(n-1)-n=\alpha$.

For $s$ larger than a fixed constant and $s\leq S_0$,
$B_{s/2}\subset D\cap\{\rho<s\}$ since $\rho\leq r+C$.
Comparison with $((s/2)^2-r^2)/2$ on this ball gives
$\tau_{t_s}\ge 3s^2/32$ on $B_{s/4}$. Since $t_s\geq t_{S_0}$
and $t_s^{p^*}=k^{n/q}(L_\rho s)^{-qn}$, Proposition~\ref{prop:weak} gives
\[
 c s^{2-qn}\int_{B_{s/4}}\Delta K
     \leq\cP_D(t_s)\leq\cP_D(t_{S_0}) .
\]
In particular,
\begin{equation}\label{eq:massf-s}
 \int_{B_{s/4}}\Delta K
 \leq C\varepsilon\mu_1 S_0^{-\alpha}s^{qn-2}.
\end{equation}

We pass from the integral of $\Delta K$ to a bound for $K$ by
one radial test. For $2\leq b\leq S_0/4$ set
\[
 \phi_b(r)=\int_{\min(r,b)}^b
       \left(\min(t^n,1)-(t/b)^n\right)t^{1-n}\,dt .
\]
Since $\phi_b'\leq0$, Laplacian comparison gives in distributions
\[
 \Delta\phi_b\geq n b^{-n}\mathbf1_{B_b}-n\mathbf1_{B_1}.
\]
Indeed, the right hand side is $\phi_b''+(n-1)\phi_b'/r$.
The derivative is continuous at $1,b$ and is $O(r)$ at zero.
As $K\geq0$, integration by parts and Fubini's theorem give
\[
 \begin{aligned}
 n b^{-n}\int_{B_b}K
 &\leq n\int_{B_1}K+\int\phi_b\Delta K\\
 &\leq C\mu_1+\int_0^b\min(t^n,1)t^{1-n}
                                   \int_{B_t}\Delta K\,dt\\
 &\leq C\mu_1\big(1+\varepsilon S_0^{-\alpha}b^{qn-n}\big).
 \end{aligned}
\]
In the last line use \eqref{eq:massf-s} with $s=4t$ for large
$t$ and with a fixed sufficiently large $s$ for bounded $t$.
Taking $b=2s$ and using \eqref{eq:forcedvol}, the mean value
inequality and $qn-n=q+\alpha$, we obtain for $1\leq s\leq S_0/8$
\begin{equation}\label{eq:osc-new}
 s^{-q}\sup_{B_s}K\leq C\big(s^{-q}+\varepsilon(s/S_0)^\alpha\big).
\end{equation}

\proofstep{2}{Proof of \eqref{eq:clear-source}}
Take the annuli $s<r<2s$ with $s=2^i s_-/8$, $i\geq0$,
and $s<4\Lambda s_+$. They cover $\cU$ up to null sets.
Here $s_-/8>A_*$ for large $j$, and $4s\leq S_0/8$.
Using $w\geq c r^q$ from \eqref{eq:comparability} and
\eqref{eq:osc-new}, we obtain
\[
 e_0\leq C\omega_s,\qquad
 \omega_s=s^{-q}+\varepsilon(s/S_0)^\alpha .
\]
Testing $\Delta K\geq 0$ with $K$ times the square of a cut-off from $B_{2s}$
to $B_{4s}$ and using \eqref{eq:osc-new} and \eqref{eq:forcedvol}, we get
\[
 \int_{B_{2s}}|\nabla K|^2
 \leq Cs^{-2}\int_{B_{4s}} K^2
 \leq C\mu_1 s^{n-2+2q}\omega_s^2 .
\]
Consequently
\[
 \int_{s<r<2s} r^{-n}g^2\leq C\mu_1\omega_s^2,
 \qquad \sum_s\omega_s\leq C(s_-^{-q}+\varepsilon)\leq C'\varepsilon
\]
for fixed $\varepsilon$ and large $j$. Each term in $\omega_s$
sums geometrically from one end of the range. On each annulus
$\int r^{-n}\leq C\mu_1$. Applying Cauchy--Schwarz there and
then summing proves \eqref{eq:clear-source}.

\proofstep{3}{Proof of \eqref{eq:clear-gradient}}
By Step~2, $e_0\leq C\varepsilon$ on $\cU$. Thus for
$\varepsilon$ sufficiently small,
\[
 z^p=1-d-e_0\geq 1/4\qquad\text{on }\cU\cap\{d<1/2\}.
\]
We shall use the ellipticity of $\cB$ only on this set.

Choose a smooth $0\leq\chi\leq 1$ supported in $(s_-/4,2\Lambda s_+)$
with
\[
 \chi(\rho)=1\quad(s_-/2\leq\rho\leq\Lambda s_+),\qquad
 |\rho\chi'|+|\rho^2\chi''|\leq C.
\]
Use $\chi(\rho)$ inside $B_R$ and extend by zero. The bounds
$r/2\leq\rho\leq r+C$ on the annulus in \eqref{eq:contact} and the
upper bound throughout $B_R$ put its support in $\cU$ and
give $\chi=1$ on $\cV$. Test \eqref{eq:basic} with
\[
 \zeta(\rho)\psi(d),\qquad \zeta(\rho)=\rho^\alpha\chi(\rho),\qquad
 \psi(y)=1+\int_{\min(y,1/2)}^{1/2}(\varepsilon+t)^{-\theta}\,dt .
\]
This is a continuous compactly supported $W^{1,2}$ test for fixed
$\varepsilon$, and $1\leq\psi\leq C$ since $\theta<1$. We obtain
\[
 \int \zeta\psi w^{1-n}Q+\int \zeta\ip{\cJ}{\nabla\psi}
 =-\int\psi\ip{\cJ}{\nabla \zeta}
   -\frac{n-1}{n}\int \zeta\psi w^{-n}\ip W{\nabla K}.
\]

We estimate the two terms on the left together. Write
$\omega_0=(\varepsilon+d)^{-\theta}$. Throughout $\cU$ we have
\[
 c r^{-n}\leq\rho^\alpha w^{1-n}\leq C r^{-n},\qquad
 r|\nabla d|\leq C(|E|+g)
\]
by $\alpha-q(n-1)=-n$, \eqref{eq:gradP} and
$|\nabla w|/w\leq C/r$. On $\{d\geq1/2\}$, $\nabla\psi(d)=0$
almost everywhere and $\omega_0\leq2^\theta$. Thus on this set
$Q\ge c_p|E|^2$ controls the gradient up to the error from $g$.

On $\cU\cap\{d<1/2\}$ we have
$c r^{q-1}\leq|\nabla w|\leq C r^{q-1}$. Since
$\alpha+q(2-n)+(q-1)(p-2)=2-n$, we obtain for every tangent vector $Y$
\[
 c r^{2-n}|Y|^2
     \leq \rho^\alpha\ip{\cB Y}{Y}
     \leq C r^{2-n}|Y|^2 .
\]
By the identity at the end of Subsection~\ref{sec:field},
\[
 n(p-1)\cJ=-H\cB\left(\nabla d+\frac{\nabla K}{Hw}\right).
\]
Since
$\nabla\psi(d)=-\omega_0\nabla d$ here, Young's inequality gives
\[
 \rho^\alpha\ip{\cJ}{\nabla\psi}
   \geq c r^{2-n}\omega_0|\nabla d|^2-C r^{-n}\omega_0 g^2 .
\]
Combining both regions and using $\chi=1$ on $\cV$, we obtain
\[
 \begin{aligned}
 \int\zeta\psi w^{1-n}Q+\int\zeta\ip{\cJ}{\nabla\psi}
 &\geq c\int_{\cV} r^{2-n}\omega_0|\nabla d|^2\\
 &\quad-C\varepsilon^{-\theta}\int_{\cU}r^{-n}g^2 .
 \end{aligned}
\]
The error is $O(\varepsilon^{2-\theta}\mu_1)$ by
\eqref{eq:clear-source}. The term containing $\ip W{\nabla K}$
on the right of the tested identity is bounded in absolute value
by $C\int_{\cU}r^{-n}g$, since $|W|\leq C\rho$.

It remains to estimate the term involving $\nabla\zeta$.
By \eqref{eq:gradP}, $\nabla\rho=\rho\nabla w/(qw)$ and $W=HX/n$,
\[
 \ip{\cJ}{\nabla\rho}=
 -\frac{H^2}{n^2q}\rho w^{1-n}
 \left\langle X,\nabla d+\frac{\nabla K}{Hw}\right\rangle .
\]
The term containing $\nabla K$ is again bounded in absolute value by $C\int_{\cU}r^{-n}g$.
Write
\[
 B(\rho)=\alpha\chi+\rho\chi',\qquad
 \Psi(y)=\int_0^y\psi(t)\,dt .
\]
Since $w=(L_\rho\rho)^q$, the remaining integral is a bounded
constant times
\[
 \begin{aligned}
 \int_{B_R}\rho^{-n}B(\rho)\ip{X}{\nabla\Psi(d)}
   &=-\int_{B_R}\rho^{-n}\Psi(d)
      \big(nB(\rho)e_0+\rho B'(\rho)z^p\big),
 \end{aligned}
\]
by \eqref{eq:vc-source} and $\ip{X}{\nabla\rho}=\rho z^p$.
Here $B(\rho)$ vanishes near $\partial B_R$. We have
$|\Psi(d)|\leq Cd$, $|B|+|\rho B'|\leq C$, and $B'(\rho)$ can
be nonzero only in the two annuli
\[
  s_-/8<r<s_-,\qquad \Lambda s_+/2<r<4\Lambda s_+ .
\]
This follows from $r/2\leq\rho\leq r+d_0$ on $\cU$.
Using \eqref{eq:clear-source} for the term with $e_0$ and
\eqref{eq:bootstrapmean} on these two annuli for the other, we
bound the absolute value by $C\varepsilon\mu_1$. Since
$2-\theta>1$, the asserted estimate \eqref{eq:clear-gradient}
follows.
\end{proof}

\medskip

\subsection{An integral estimate for the oscillation of the pressure}
\label{subsec:tor-sum}
For $4s_-\leq s\leq 2s_+$ let $c_s=\fint_{B_{2s}}d$. Then
$0\leq c_s\leq C\varepsilon$ by \eqref{eq:forcedvol} and
\eqref{eq:bootstrapmean}. Set
\[
 \begin{aligned}
 Z(s)&=\frac1{N_s}\int_{B_{2s}}\big((d-c_s)^2+e_0^2\big),\\
 G(s)&=\frac{s^2}{N_s}\int_{B_{2s}\setminus B_{s/4}}|\nabla d|^2 .
 \end{aligned}
\]

\begin{lemma}\label{lem:contact-osc}
With the supremum and the integrals in $s$ taken on
$[4s_-,2s_+]$, we have
\begin{align}
 \sup_s Z(s)+\int Z(s)\frac{ds}s&\leq C\varepsilon^{1+\theta}+o(1),
       \label{eq:clear-Z}\\
 \int\left(G(s)+N_s^{-1}\int_{B_{2s}}e_0\right)\frac{ds}s
       &\leq C\varepsilon+o(1).\label{eq:clear-G}
\end{align}

\end{lemma}

\begin{proof}
In the integral of $G(s)$, a point occurs only for
$r/2<s<4r$. Hence, by Fubini's theorem and
\eqref{eq:clear-gradient},
\[
 \int G(s)\frac{ds}s
 \leq \frac{C}{\mu_1}\int_{\cV}r^{2-n}|\nabla d|^2
 \leq C\varepsilon .
\]
For $e_0$ and $e_0^2$, the supremum and the integral in $ds/s$
of $s^{-n}\mathbf1_{B_{2s}}$ are both bounded by $C(s_-+r)^{-n}$.
Use \eqref{eq:clear-source} off $B_{2s_-}$ and the vanishing
mean of $e_0$ in that ball. This proves \eqref{eq:clear-G}
and bounds the contribution of $e_0^2$ to \eqref{eq:clear-Z}
by $C\varepsilon^2+o(1)$.

We now estimate $d-c_s$. Let $\xi$ be a radial cut-off equal
to zero on $B_{s_-}$ and one outside $B_{2s_-}$ with
$|\nabla\xi|\leq 2/s_-$, and put $h=\xi d$. Since
$d^2(\varepsilon+d)^{-\theta}\leq d$, it follows from
\eqref{eq:clear-gradient} that
\begin{align*}
 \int_{B_{\Lambda s_+/2}}r^{2-n}(\varepsilon+d)^{-\theta}
                |\nabla h|^2
 &\leq C\varepsilon\mu_1+Cs_-^{-n} I(2s_-)\\
 &\leq (C\varepsilon+o(1))\mu_1 .
\end{align*}
Recall $N=n+1$, $m=2N/(N+1)$ and $\theta=1/N$. Since
$c_s$ minimizes the square oscillation of $d$, we obtain
\[
 \fint_{B_{2s}}|d-c_s|^2
 \leq C s^2\|\nabla h\|_{m,B_{4\lambda s}}^2
    +C N_s^{-1} I(2s_-).
\]
Indeed, compare with $h_{B_{4s}}$, and use $|d-h|^2\leq d$
on $B_{2s_-}$. For $h-h_{B_{4s}}$, apply the Sobolev inequality
with exponent $m^*=2N/(N-1)>2$ to the product with a cut-off
from $B_{2s}$ to $B_{4s}$. The term involving the derivative
of this cut-off is controlled by the $L^m$ Poincar\'e inequality.

It remains to gain a power of $\varepsilon$ without introducing
a factor $\log(s_+/s_-)$. Put $B'=B_{4\lambda s}$ and choose the
weight
\[
       \omega=\left(\frac{r}{s(\varepsilon+d)}\right)^\theta .
\]
Since $m/(2-m)=N$ and $\nabla h=0$ on $B_{s_-}$, H\"older's
inequality gives
\[
 \|\nabla h\|_{m,B'}^2
 \leq\left(\fint_{B'}\omega|\nabla h|^2\right)
     \left(\frac1{\mu(B')}\int_{B'\setminus B_{s_-}}
                         \omega^{-N}\right)^{1/N}.
\]
Our choice $\theta=1/N$ gives $\omega^{-N}=s(\varepsilon+d)/r$.
On $t/2<r<t$ with $s_-\leq t\leq 4\lambda s$, we have
\[
 \frac1{\mu(B')}\int_{t/2<r<t}\omega^{-N}
 \leq\frac{2s}{t}\frac{\varepsilon\mu(B_t)+I(t)}{\mu(B')}
 \leq C\varepsilon(t/s)^{n-1}
\]
by \eqref{eq:forcedvol} and \eqref{eq:bootstrapmean}. Summing for
$t=4\lambda s\,2^{-i}\geq s_-$ costs at most $C\varepsilon$
since $n\geq2$. Hence, with $\kappa=n-2+\theta>0$,
\[
 s^2\|\nabla h\|_{m,B'}^2
 \leq\frac{C\varepsilon^\theta}{\mu_1}
 \int_{B'}(r/s)^\kappa r^{2-n}(\varepsilon+d)^{-\theta}|\nabla h|^2 .
\]
All the balls $B'$ lie in $B_{\Lambda s_+/2}$. Since $r/s\leq4\lambda$
on $B'$, the right hand side is at most
$C\varepsilon^{1+\theta}+o(1)$. The same bound holds after
integration in $ds/s$ by Fubini's theorem and
\[
 \int_{r/(4\lambda)}^\infty (r/s)^\kappa\frac{ds}{s}
          =\frac{(4\lambda)^\kappa}{\kappa}\qquad (r>0).
\]
Finally, $I(2s_-)/N_s=o(1)(s_-/s)^n$, whose integral in $ds/s$
is $o(1)$. This proves \eqref{eq:clear-Z}.
\end{proof}

\Needspace{8\baselineskip}\medskip

\subsection{Completion of the proof}
\begin{proof}[Proof of Lemma~\ref{lem:pack-press}]
To prove \eqref{eq:no-mean}, let $s_+$ be the first radius selected
above. For $4s_-\leq s\leq 2s_+$ we have
\[
 \Omega_s=B_R\cap\{\rho<s\},\qquad
 B_{s/2}\subset\Omega_s\subset B_{2s}
\]
by \eqref{eq:contact} and $\rho\leq r+d_0$. In the domain $D$ of
Lemma~\ref{lem:contact-weight}, $\Omega_s$ is the superlevel set at
$t_s$. Let $h_s$ be the harmonic replacement of $d=1-P/H$ there.
By \eqref{eq:weak-mean} and \eqref{eq:weak-lower},
\[
 \int_{\Omega_s}(h_s-d)\leq 0.
\]

\proofstep{1}{Differentiation with respect to $s$}
Set
\[
 D(s)=\int_{\Omega_s} z^p d,\qquad F(s)=D(s)/N_s.
\]
By coarea, for $4s_-\leq a<b\leq2s_+$,
\[
 D(b)-D(a)=\int_a^b\int_{B_R\cap\{\rho=t\}}
                 z^{p-1}d\,d\mathcal H^{n-1}\,dt .
\]
Indeed, $z=|\nabla\rho|$, so the critical set contributes nothing.
In particular $D$ is absolutely continuous. For
$\xi\in C_c^\infty((4s_-,2s_+))$ put
$\eta(t)=\int_t^\infty\xi(s)\,ds$. The test $d\,\eta(\rho)$
on $B_R$ vanishes near its boundary by \eqref{eq:contact}.
Using $\Div X=n\pi$ and $\ip X{\nabla\rho}=\rho z^p$, we get
\[
 \begin{aligned}
 \int sD'(s)\xi(s)\,ds
   &=\int_{B_R}\rho z^p d\,\xi(\rho)\\
   &=\int_{B_R}\eta(\rho)\big(n\pi d+\ip X{\nabla d}\big).
 \end{aligned}
\]
By Fubini's theorem this gives, for almost every $s$,
\[
 sD'(s)=n\int_{\Omega_s}\pi d+
             \int_{\Omega_s}\ip X{\nabla d}.
\]
Since $h_s-d\in W^{1,2}_0(\Omega_s)$, testing $\Div X=n\pi$
with $h_s-d$ shows that
\[
 sD'(s)=n\int_{\Omega_s}\pi h_s+
             \int_{\Omega_s}\ip X{\nabla h_s}.
\]
Since $\rho>s$ near $\partial B_R$, the functions
$((s^2-\rho^2)/2-\delta)_+$ on $\Omega_s$ have compact support
there and converge in $W^{1,2}$ to $(s^2-\rho^2)/2$ as
$\delta\downarrow0$. Thus we can test the harmonic equation for
$h_s$ with this limit even at a critical level. We get
\[
 \int_{\Omega_s}\rho\ip{\nabla\rho}{\nabla h_s}=0 .
\]
Since $c_s\le C\varepsilon<1/4$, put $\lambda_s=(1-c_s)^{(p-2)/p}$.
Using $z^p=\pi-e_0$, we get
\begin{align*}
 sD'(s)-nD(s)
 &=n\int_{\Omega_s}\pi(h_s-d)+n\int_{\Omega_s}e_0d\\*
 &\quad+\int_{\Omega_s}\ip{X-\lambda_s\rho\nabla\rho}{\nabla h_s}.
\end{align*}

\proofstep{2}{An upper bound for the derivative}
Since $\int_{\Omega_s}(h_s-d)\leq0$ and $1-c_s>0$, subtracting
$1-c_s$ from $\pi$ in the first integral gives an upper bound.
Thus its new coefficient is $c_s-d$. In the second integral write
$e_0d=e_0(d-c_s)+c_s e_0$. For the last one we use
\[
 |X-\lambda_s\rho\nabla\rho|\leq Cs(|d-c_s|+e_0).
\]
Indeed, for $y=z^p$ the norm on the left is
$\rho|y^{1/q}-\lambda_s y^{1/p}|$, also at $y=0$ by continuity.
The difference inside the absolute value vanishes at $1-c_s$
and has bounded derivative on $[1/4,1]$. For $y<1/4$ it is
bounded and $|y-(1-c_s)|\geq 1/2$.

To avoid gradients at the center, use the competitor
\[
 v_s=c_s+\eta(d-c_s)
\]
with $\eta=0$ on $B_{s/4}$, $\eta=1$ off $B_{3s/8}$ and
$|\nabla\eta|\leq C/s$. Then $v_s-d$ has compact support in
$\Omega_s$ and
\[
 \int_{\Omega_s}|\nabla h_s|^2\leq\int_{\Omega_s}|\nabla v_s|^2
        \leq C s^{-2}N_s\big(Z(s)+G(s)\big).
\]
By Poincar\'e for the zero extension of $h_s-v_s$ to $B_{2s}$
and $|v_s-d|\leq |d-c_s|$, we get
\[
 \|h_s-d\|_{L^2(\Omega_s)}
     +s\|\nabla h_s\|_{L^2(\Omega_s)}
 \leq C N_s^{1/2}\big(Z(s)^{1/2}+G(s)^{1/2}\big).
\]
Divide the identity for $sD'-nD$ by $N_s$ and use Cauchy--Schwarz
in the three integrals to get
\[
 \frac{dF}{d\log s}
 \leq C\left(Z(s)+\sqrt{Z(s)G(s)}
                +\frac{\varepsilon}{N_s}\int_{B_{2s}} e_0\right).
\]
By \eqref{eq:clear-Z}--\eqref{eq:clear-G}, Cauchy--Schwarz combines
the exponents $1+\theta$ and $1$ into
\[
 \int_{4s_-}^{2s_+}\sqrt{Z(s)G(s)}\,\frac{ds}{s}
 \leq C\varepsilon^{1+\theta/2}+o(1).
\]
The other terms satisfy the same bound.

\proofstep{3}{Comparison at the endpoints}
Since $F(4s_-)\leq I(8s_-)/N_{4s_-}=o(1)$, integration gives
\[
 F(2s_+)\leq C\varepsilon^{1+\theta/2}+o(1).
\]
Conversely $B_{s_+}\subset\Omega_{2s_+}$ and $z^p d=d-d^2-e_0d$.
Using
\[
 2e_0d\leq e_0^2+d^2,\qquad
 d^2\leq 2(d-c_{2s_+})^2+2c_{2s_+}^2
\]
and the supremum bound in \eqref{eq:clear-Z}, we get
\[
 F(2s_+)\geq 2^{-n}\varepsilon-C\big(Z(2s_+)+\varepsilon^2\big)
           \geq 2^{-n}\varepsilon-C\varepsilon^{1+\theta}-o(1).
\]
Let $j\to\infty$ with $\varepsilon$ fixed. Comparing the two
bounds and dividing by $\varepsilon$ gives
\[
 2^{-n}\leq C(\varepsilon^\theta+\varepsilon^{\theta/2}).
\]
Since $C$ is independent of $\varepsilon$, this is impossible
for all sufficiently small $\varepsilon>0$.
Thus \eqref{eq:no-mean} holds and the first contact in
\eqref{eq:contact} cannot occur. This proves the lemma.
\end{proof}

\medskip
\section{An estimate for the harmonic replacement}\label{sec:cap-upper}

In this section we assume that $M$ admits a solution $u$ as in
Theorem~\ref{thm:p}. For a relatively compact open set $G$, we
denote by $H_G b$ the harmonic replacement of $b$ in $G$, equal
to $b$ on $M\setminus G$. We write $H_t=H_{\{v>t\}}$ when the
function $v$ is understood.

\begin{lemma}\label{lem:local-capacity}
Let $v\in C^1(M)$ be positive, with $-\Delta_p v\geq0$ locally
Lipschitz. Suppose that $\{v>t\}$ is relatively compact for every
$t>0$. Then for any $y\in M$ and $l,t>0$,
\begin{equation}\label{eq:local-capacity}
    \int_{B_l(y)\cap\{v>t\}}H_t(|\nabla v|^p)\,d\mu
       \leq C t^p l^{-p}\mu(B_l(y)),
\end{equation}
where $C$ depends only on $n$ and $p$.
\end{lemma}

The boundary values of $H_t(|\nabla v|^p)$ are prescribed on
the whole boundary of $\{v>t\}$. We first consider functions
whose source has compact support. We shall apply the resulting
estimate to the boundary values in $B_l(y)$ and then use the
mean value inequality to estimate the contribution from its
complement.

\medskip
\subsection{Approximation by functions with compactly supported sources}

Let $\cD$ be the completion of $C_c^\infty(M)$ with respect
to $\|\nabla\cdot\|_{L^p(M)}$. By \eqref{eq:pic}, this norm controls
the $L^p$ norm on a ball where $Ku^{p^*-p}$ has a positive lower
bound. The Poincar\'e inequality on any larger ball controls the
difference of the two averages. Hence $\cD$ embeds continuously
in $W^{1,p}_{\rm loc}(M)$ and is reflexive, since the gradient identifies
it with a closed subspace of $L^p(TM)$.

\begin{lemma}\label{lem:approx-local}
Let $V\in C^1(M)$ be positive and $g=-\Delta_p V\geq0$ continuous.
Given $B_l=B_l(y)$, there exist $z_i\in\cD\cap C^1(M)$
satisfying
\[
   0<z_i\leq V,\qquad h_i=-\Delta_p z_i\geq0,\qquad
   \operatorname{supp}h_i\subset B_{3l},
\]
where $h_i$ is locally Lipschitz. Moreover,
\[
    z_i\longrightarrow V\quad\text{in }C^1(\ov{B}_l),
    \qquad h_i\longrightarrow g\quad\text{uniformly on }\ov{B}_l.
\]
If $g$ is locally Lipschitz, we may take $h_i=g$ on $B_l$.
If $V\leq 1$, then
\begin{equation}\label{eq:mass-h}
   \int_M h_i\,d\mu\leq C l^{-p}\mu(B_l).
\end{equation}
\end{lemma}

\begin{proof}
We impose the condition $z_i\leq V$ by comparison and force the
limit to agree with $V$ on an annulus. This leaves the equation
unchanged up to approximation in a neighborhood of $\ov{B}_l$.

Choose Lipschitz functions $0\leq\chi,\psi\leq1$ supported in
$B_{3l}$ such that $\chi=1$ on $B_{5l/2}$, $\psi=0$ on $B_{3l/2}$
and $\psi>0$ for $2l<d(y,\cdot)<5l/2$. Choose locally Lipschitz
$0\leq g_i\leq g$ converging uniformly to $g$ on $\ov{B}_{3l}$.
For instance, we may take $g_i(x)=\inf_z(g(z)+i\,d(x,z))$.
If $g$ is locally Lipschitz, take $g_i=g$.

For $b\in\cD$, set
\[
    I_i(b)=\frac1p\int_M|\nabla b|^p-\int_M\chi g_i b,\qquad
    J_i(b)=I_i(b)+\frac i2\int_M\psi(V-b)_+^2 .
\]
We allow the last integral to be infinite. The local embedding
gives $I_i(b)\geq \|\nabla b\|_p^p/p-C\|\nabla b\|_p$, uniformly in
$i$. By local $L^p$ convergence and Fatou's lemma the penalty is
lower semicontinuous for strong convergence in $\cD$.
Convexity gives weak lower semicontinuity. Thus $J_i$ has a unique
minimizer $z_i$, nonnegative by positive truncation.

For a compactly supported smooth $b$, convexity and the weak
equation for $V$ give
\[
 \frac1p\int_{\{b>V\}}\big(|\nabla b|^p-|\nabla V|^p\big)
 \geq\int_M\ip{A_p(\nabla V)}{\nabla(b-V)_+}
 =\int_M g(b-V)_+ .
\]
Consequently $I_i(\min(b,V))\leq I_i(b)$. For general $b\in\cD$
approximate $b$ by smooth compactly supported functions. Their minima
with $V$ are bounded in $\cD$ by coercivity and converge locally
in $L^p$ to $\min(b,V)$. Weak lower semicontinuity gives the same
inequality. Since the penalty is unchanged, uniqueness implies
$z_i\leq V$. Now $V-z_i$ is locally bounded, so we can differentiate
the penalty along smooth compactly supported variations even when
$\cD$ does not embed locally in $L^2$. This gives
\[
     -\Delta_p z_i=\chi g_i+i\psi(V-z_i)=h_i .
\]
For each $i$ this source is locally bounded. Interior regularity
\cite{Tolksdorf} gives $z_i\in C^{1,\theta}_{\rm loc}$, so $h_i$
is locally Lipschitz. The zero function cannot satisfy this equation
on $\{\psi>0\}$. The strong minimum principle thus gives $z_i>0$.

Testing the minimization problem with a compactly supported
function equal to $V$ on $B_{3l}$ gives
\[
     \int_M|\nabla z_i|^p\leq C,\qquad
     \int_M\psi(V-z_i)^2\leq C/i .
\]
Take any subsequence converging weakly in $\cD$ to $z$.
By local compactness and the penalty bound, $z=V$ almost
everywhere on $\{\psi>0\}$. Write $I$ for $I_i$ with $g_i$
replaced by $g$. Since $\chi g_i\to\chi g$ in the dual of
$\cD$, for any $b\in\cD$ equal to $V$ on $\{\psi>0\}$ we have
\[
 I(z)\leq\liminf_i I_i(z_i)\leq\limsup_i J_i(z_i)
       \leq\lim_i J_i(b)=I(b).
\]
Choose a smooth cut-off $\xi$ equal to one on $B_{2l}$ and
supported in $B_{5l/2}$. Take $b=z+\xi(V-z)$. Since $z=V$
on the intervening annulus, $b=V$ on $B_{5l/2}$ and $b=z$
outside. The equation for $V$, tested with $z-b$, and convexity give
\[
 I(z)-I(b)\geq
 \int_{B_{5l/2}}\big(\ip{A_p(\nabla V)}{\nabla(z-b)}-g(z-b)\big)=0.
\]
Strict convexity gives $z=b$. Thus every weak limit equals $V$
on $B_{2l}$.
In $B_{3l/2}$ we have $h_i=g_i$ uniformly
bounded. Interior $C^{1,\theta}$ estimates give the asserted $C^1$
convergence. Finally, if $V\leq1$, apply
\eqref{eq:allp-proj-source} to $z_i$ at radius $2l$ and use doubling
to obtain \eqref{eq:mass-h}.
\end{proof}

\Needspace{8\baselineskip}\medskip
\subsection{An integral estimate on the whole superlevel set}

\begin{lemma}\label{lem:global-slope}
Let $z\in\cD\cap C^1(M)$ be positive with $h=-\Delta_p z$
nonnegative, locally Lipschitz and compactly supported. Then
$z(x)\to0$ as $d(o,x)\to\infty$ and, for any $t>0$,
\begin{equation}\label{eq:global-slope}
    \beta\int_{\{z>t\}} H_t(|\nabla z|^p)\,d\mu
             \leq t\int_M h\,d\mu .
\end{equation}
\end{lemma}

\begin{proof}
By density the equation for $z$ holds against all tests in
$\cD$, since $h$ is bounded and compactly supported.
Thus $z$ minimizes $\int_M|\nabla b|^p/p-\int_M hb$ on
$\cD$. We claim that $z\leq C_z u$ for a sufficiently large
$C_z$. Indeed, choose $C_z$ so that this holds on
$\operatorname{supp}h$. The comparison in Lemma~\ref{lem:approx-local}
with $V=C_z u$ and zero linear term shows that replacing $z$ by
$\min(z,C_z u)$ can only decrease the energy and leaves the source
term unchanged. Thus by Lemma~\ref{lem:auto},
\[
     m_z(s):=\inf_{B_s(o)}z\leq C_z' s^{-k}
     \quad\text{for all sufficiently large }s .
\]
If $r=d(o,x)$ and $B_{r/4}(x)$ misses $\operatorname{supp}h$, the
Harnack inequality \cite[Theorem~1.2]{WZ}, relative volume comparison and \eqref{eq:pwh}
give
\begin{equation}\label{eq:outside-sup}
 z(x)\leq C\|z\|_{p-1,B_{r/8}(x)}
       \leq C'\|z\|_{p-1,B_{2r}(o)}\leq C_1m_z(r),
\end{equation}
with $C_1$ depending only on $n,p$. This proves the first assertion.
In the same region, $|\nabla z(x)|\leq C z(x)/r$ by
Wang and Zhang \cite[Theorem~1.1]{WZ}. For $n=2$, one may also
apply this estimate to $z$ extended constantly in the last variable
on $M\times\R$.

Choose $L>2$ so that $L^{-k}<1/(4C_1)$. There are arbitrarily
large $s$ with $m_z(Ls)\leq m_z(s)/(4C_1)$, since otherwise
iteration contradicts the upper bound for $m_z$. For these $s$,
\[
     z\geq m_z(s)\ \text{on }B_s(o),\qquad
     z\leq m_z(s)/4\ \text{outside }B_{Ls}(o).
\]
Apply Poincar\'e on $B_{2Ls}(o)$ to $z$ truncated between these
two heights. Each constant region occupies a fixed fraction of
the ball by relative volume comparison, using a ball on a ray
in the outer annulus. Since $\nabla z\in L^p(M)$, we obtain
\[
    s^{-p}m_z(s)^p\mu(B_{2Ls}(o))
    \leq C_L\int_{M\setminus B_s(o)}|\nabla z|^p\longrightarrow0 .
\]
For $a=m_z(s)/2$ the superlevel set $\{z>a\}$ lies in $B_{Ls}(o)$
and its boundary lies outside $B_s(o)$. By the gradient estimate
and harmonic comparison,
\[
  \int_{\{z>a\}} H_a(|\nabla z|^p)
    \leq C s^{-p}m_z(s)^p\mu(B_{Ls}(o))\longrightarrow0 .
\]
Since $h$ is locally Lipschitz, interior Schauder estimates give
$z\in C^2$ off its critical set. We may therefore apply
\eqref{eq:lg-weak} between $a$ and $t$ on a smooth bounded
domain containing $\{z\geq a\}$, with $\eta=1$ and potential zero.
The residual equals $h$, so $H_s h\geq0$ at every intermediate
level. It follows that
\[
   \beta\int_{\{z>t\}}H_t(|\nabla z|^p)
   \leq \beta\int_{\{z>a\}}H_a(|\nabla z|^p)+(t-a)\int_M h .
\]
Letting $a\to0$ along the chosen sequence gives \eqref{eq:global-slope}.
\end{proof}

\Needspace{8\baselineskip}\medskip
\subsection{Proof of Lemma~\ref{lem:local-capacity}}

\begin{proof}
Fix $t>0$ and put $\Omega=\{v>t\}$ and $F=|\nabla v|^p$.
By interior regularity where $\nabla v\ne0$ and Lemma~\ref{lem:flux},
$F\in W^{1,2}_{\rm loc}(M)$. Write $B_l=B_l(y)$ and choose a
smooth cut-off function $0\leq\xi_l\leq1$ supported in $B_l$ and
equal to one on $B_{l/2}$. Set
\[
     U_l=B_l\cap\Omega,\qquad A_l=\mathbf1_{U_l}H_{U_l}(\xi_l F).
\]

\proofstep{1}{The contribution from $B_l$}
We apply Lemma~\ref{lem:approx-local} to $V=v/(t+v)$. This is
an increasing concave function of $v$ with positive derivative.
The chain rule gives $-\Delta_p V\geq0$ continuous, and
$\Omega=\{V>1/2\}$. Let
\[
    G_i=\{z_i>1/2\},\qquad U_i'=B_l\cap G_i .
\]
Since $z_i\leq V$, we have $U_i'\subset U_l$. Every compact
subset of $U_l$ lies in $U_i'$ for all sufficiently large $i$.
On $\partial G_i\cap B_l$, $v/t\to1$ uniformly. Since
$\nabla V=t\nabla v/(t+v)^2$, the $C^1$ convergence implies
\[
    \xi_lF\leq C t^p|\nabla z_i|^p+o(1)
          \qquad\text{on }\partial G_i .
\]

For any nonnegative continuous $b\in W^{1,2}(M)$ supported
compactly in $B_l$, we have
\[
    H_{U_i'}b\leq H_{G_i}b\quad\text{in } U_i'.
\]
Indeed, the positive part of the difference, extended by zero from
$G_i$, belongs to $W^{1,2}_0(G_i)$ and is bounded above by
$H_{U_i'}b\in W^{1,2}_0(B_l)$. Approximate these two nonnegative
functions by nonnegative compactly supported functions on the
respective sets. Their minima converge in $W^{1,2}$ to the positive
part and have compact support in $U_i'$. Thus we may use the
positive part to test the difference of the two harmonic equations.

By this comparison, \eqref{eq:global-slope} and \eqref{eq:mass-h},
\[
    \int_{U_i'} H_{U_i'}(\xi_l F)
       \leq C t^p\int_{G_i}H_{G_i}(|\nabla z_i|^p)+o(1)
       \leq C t^p l^{-p}\mu(B_l)+o(1).
\]
Here the constant error is integrated only over $U_i'\subset B_l$.
For $b=\xi_l F$, put $w_i=b-H_{U_i'}b$ and $w=b-H_{U_l}b$.
Since $U_i'\subset U_l$, $w_i$ is the Dirichlet projection of
$w$ onto $W^{1,2}_0(U_i')$. Each $\varphi\in C_c^\infty(U_l)$
is eventually admissible, so
$\|\nabla(w-w_i)\|_2\leq\|\nabla(w-\varphi)\|_2$ for large $i$.
Density and Poincar\'e give strong convergence in $W^{1,2}$
without any nesting assumption. As $\mathbf1_{U_i'}\to\mathbf1_{U_l}$,
we obtain $\int_M A_l\leq Ct^p l^{-p}\mu(B_l)$.

\proofstep{2}{The contribution from the complement of $B_l$}
On $B_{l/2}$ both boundary data $\xi_l F$ and $\xi_{2l}F$ agree
with $F$. Hence $Y=A_{2l}-A_l$ equals the difference of the full
replacements there. It is harmonic in $U_{l/2}$ and has zero
Sobolev trace locally on the level boundary. Its positive part
is weakly subharmonic in $B_{l/2}$. Indeed, test the harmonic
equation with $\varphi\min(1,Y_+/\epsilon)$ for nonnegative
$\varphi\in C_c^\infty(B_{l/2})$, discard the nonnegative term
and let $\epsilon\downarrow0$. By the mean value inequality
and Step~1,
\[
    \sup_{B_{l/4}}Y_+\leq C\fint_{B_{l/2}}A_{2l}
                         \leq C t^p l^{-p} .
\]
Apply this estimate at radii $4l,8l,\ldots$ until the cut-off
function equals one on $\ov\Omega$. Summing on $B_l$ and using
Step~1 at radius $4l$, we obtain \eqref{eq:local-capacity}.
\end{proof}

\medskip
\Needspace{11\baselineskip}
\section{A bound for the torsion integral}
\label{sec:local-packing}\label{sec:close}

We now combine the localized monotonicity formula of
Proposition~\ref{prop:lg} with Lemmas~\ref{lem:pack-press}
and~\ref{lem:local-capacity} to estimate the integral
$\cL(B)$ defined in \eqref{eq:main-mass}.

\begin{prop}\label{prop:global}
There is a constant $C$ depending only on $n$ and $p$ such that
for every $o\in M$ and $R>0$,
\begin{equation}\label{eq:all-global}
   \cL(B_R(o))\le C R^{-p}m(B_{2R}(o))^p\mu(B_{2R}(o)).
\end{equation}
\end{prop}

Fix $o\in M$ and $R>0$. Write $B_s=B_s(o)$ and rescale the metric by
$R^{-2}$. Put
\[
    v=\frac{u}{m(2R)},\qquad F=R^p m(2R)^{p/k}K.
\]
In the new metric,
\[
    -\Delta_p v=Fv^\sigma,\qquad \inf_{B_2}v=1.
\]
We use the notation $\tau_{B,t}$ and $\cL(B)$ with $v,F$
in place of $u,K$. For $1\leq b\leq2$ put $H(b)=\cL(B_b)$.
If the balls $B_i\subset B_b$ have overlap at most $N_0$, then
\begin{equation}\label{eq:pack-charge}
                 \sum_i\cL(B_i)\leq N_0 H(b).
\end{equation}
Indeed, at every level $\tau_{B_i,t}\leq\tau_{B_b,t}$ by domain
comparison. Sum the integrands in \eqref{eq:main-mass} and
use $\Delta F\geq0$.

By \eqref{eq:mass-scale}, it suffices to prove
\begin{equation}\label{eq:all-local}
     H(1)\leq C V_2,\qquad V_2=\mu(B_2).
\end{equation}
To this end we shall show that, for $1\leq a<b\leq2$ and any
$0<\eta<1/64$,
\begin{equation}\label{eq:iteration}
     H(a)\leq C\eta H(b)+C_\eta(b-a)^{-N}V_2,
     \qquad N=2p(1+\alpha).
\end{equation}
The main difficulty is to estimate the terms involving the
derivatives of the cut-off function in \eqref{eq:lg-weak}.
Indeed, the bound in \eqref{eq:local-capacity} grows like $t^p$,
whereas we have no upper bound for $v$ on $B_2$. We shall use
Lemma~\ref{lem:pack-press} to choose the cut-off function.

\medskip
\subsection{Construction of the cut-off function}

Let $w,P$ be the pressure variables associated with $v,F$ and put
\[
    \varrho=w^{1/q},\qquad
    m(B)=\inf_B v,\qquad L(B)=\sup_B\varrho .
\]
Since $\varrho$ is a constant multiple of $v^{-1/\alpha}$,
\eqref{eq:growmin} and \eqref{eq:pwh} with exponent $\gamma/\alpha$
give
\begin{equation}\label{eq:pack-growth}
    L(\lambda B)\leq\lambda L(B)\quad(\lambda\geq1),\qquad
    \fint_B\varrho^{-\gamma}\leq C_\gamma L(B)^{-\gamma}
                                   \quad(0<\gamma<n).
\end{equation}
Moreover, since $\nabla\log\varrho=-\alpha^{-1}\nabla\log v$,
\eqref{eq:root} and \eqref{eq:allp-proj-energy} give
\begin{equation}\label{eq:pack-P}
    |\nabla\varrho|^p\leq\frac{P}{nq^{p-1}},\qquad
    \int_{B_s(y)}|\nabla\log\varrho|^p
                \leq C s^{-p}\mu(B_s(y)).
\end{equation}
These two estimates hold on every ball of $M$.

The next lemma applies to both error terms in \eqref{eq:lg-weak}.
We state it for a function $G$ so that the same cut-off function
can be used for all approximations of $v$.

\begin{lemma}\label{prop:pack-cost}
Let $a,b,\eta$ be as in \eqref{eq:iteration} and $D=b-a$. There
exists a Lipschitz function $0\leq\zeta\leq1$, equal to one on
$B_a$ and supported in $B_{a+3D/4}$, with the following property.
Suppose that $G\geq0$ is measurable on $B_2$ and that for every
ball $B=B_s(y)\subset B_2$ and every $h>0$,
\begin{equation}\label{eq:pack-A}
     \int_{B\cap\{v\leq h\}}G^q
           \leq C_* h^{pq}s^{-p}\mu(B).
\end{equation}
Then
\begin{equation}\label{eq:pack-cost}
     \int_{B_2}G\big(|\nabla\zeta|+|\nabla\zeta|^2\big)
        \leq C\eta H(b)+C_\eta D^{-N}V_2 .
\end{equation}
Here $C$ depends only on $n,p,C_*$ and $C_\eta$ depends in
addition on $\eta$.
\end{lemma}

\begin{proof}
Put $s_0=\eta D^2$ and $\cU=B_{a+3D/4}$. We shall choose
two large constants $A_0,M_0$ depending only on $n$ and $p$.
For $y\in\cU$ with $L(B_{s_0}(y))>A_0\varrho(y)$,
there is a unique radius $l=s_0M_0^{-j}$, $j=0,1,\ldots$, such that
\[
    L(B_{l/M_0}(y))\leq A_0\varrho(y)<L(B_l(y)).
\]
Denote the set of all such $y$ for a fixed $l$ by $E_l$ and
the remaining set $\{y\in\cU:L(B_{s_0}(y))\leq A_0\varrho(y)\}$
by $E_*$. Only finitely many $E_l$ are nonempty, since
$\varrho$ is positive and uniformly continuous on $\ov{B}_2$.

For $y\in E_l$, we have $B_{8l}(y)\subset B_b$, since
$8s_0<D/4$. Let $E_l'$ consist of the points of $E_l$ for which
$B=B_{8l}(y)$ satisfies
\[
     \cL(B)\leq\epsilon_* (8l)^{-p}m(B)^p\mu(B).
\]
These sets are measurable. Indeed, $y\mapsto\cL(B_r(y))$ is lower
semicontinuous since $B_{r-\delta}(y)\subset B_r(y')$ for
$d(y,y')<\delta$ and the torsions converge by increasing
exhaustion as $\delta\downarrow0$.
For $y\in E_l'$, put $L_y=L(B_l(y))$. Lemma~\ref{lem:pack-press}
gives
\begin{equation}\label{eq:pack-lip}
    \varrho(y)<L_y/A_0,\qquad
    |\nabla\varrho|\leq C L_y/l\quad\text{in }B_{4l}(y).
\end{equation}
Indeed, $(\sup_B w)^{p-1}=L(B)^p$ and $L(B)\leq8L_y$ by
\eqref{eq:pack-growth}. The constant in \eqref{eq:pack-lip}
is independent of $A_0,M_0$.

\proofstep{1}{A decomposition of $E_l'$}
For $0<\delta<1/1000$, declare two points of $E_l'$ equivalent
if they can be joined by a finite chain of points in $E_l'$ with
consecutive distances at most $\delta l$. We claim that for
$\delta$ sufficiently small and $A_0=1/\delta$, each equivalence
class has diameter at most $l/8$.

Otherwise, starting at some $y\in E_l'$, follow such a chain to
its first point at distance at least $l/8$ from $y$. At every
point $z$ of this part of the chain,
\[
    A_0\varrho(z)<L(B_l(z))\leq L(B_{2l}(y))\leq2L_y .
\]
Take the first points at which the distance from $y$ reaches
successive multiples of $4\delta l$. We obtain at least $c/\delta$
points separated by $2\delta l$. The balls of radius $\delta l/4$
about them are disjoint in $B_l(y)$ and each has volume at least
$c\delta^n\mu(B_l(y))$. By \eqref{eq:pack-lip}, $\varrho\leq
C\delta L_y$ on these balls. Thus for a fixed $n-1<\gamma<n$,
\[
     \fint_{B_l(y)}\varrho^{-\gamma}
        \geq c\delta^{n-1-\gamma}L_y^{-\gamma},
\]
contradicting \eqref{eq:pack-growth} for small $\delta$. We fix
$\delta,A_0$ accordingly. Distinct classes are separated by at
least $\delta l$, so their number is finite.

\proofstep{2}{Modification of a radial cut-off function}
Start with the radial function equal to one on $B_{a+D/4}$, zero
outside $B_{a+D/2}$ and linear in between. In decreasing order of
the radii $l$, we modify the current function $g$ near each class
$\cC$ of $E_l'$. Choose $y\in\cC$ and replace $g(x)$ by
\[
   g(y)+\omega\left(\frac{d(x,\cC)}{\delta l}\right)
                    (g(x)-g(y)),\qquad
   \omega(s)=\min\{1,(8s-1)_+\}.
\]
The modification is confined to the closed $\delta l/4$ neighborhood
of $\cC$, which lies in $B_{l/4}(y)$ by Step~1. These
neighborhoods are disjoint for fixed $l$. The modified function
is constant within distance $\delta l/8$ of each class. Since
$|g(x)-g(y)|\leq l\,\operatorname{Lip}(g)$ on the neighborhood,
the Lipschitz constant increases by a factor at most $C_0=1+8/\delta$.
This bound holds globally by restriction to minimizing geodesics.

Choose $M_0=C_0^{4p}$, so that $1/(M_0-1)<\delta/32$. At radius
$l$ each new value is a convex combination of values at distance
at most $l$ from the point. The sum of all subsequent radii is
$l/(M_0-1)$. Thus the final function $\zeta$ remains constant
within distance $\delta l/16$ of each class of $E_l'$. Since
\[
    \sum_{j\geq0}s_0 M_0^{-j}<D/8,
\]
we have $0\leq\zeta\leq1$, $\zeta=1$ on $B_a$ and
$\operatorname{supp}\zeta\subset\cU$.

\proofstep{3}{An integral bound for the gradient}
We claim that for any $x\in M$ and $0<r\leq s_0$,
\begin{equation}\label{eq:pack-average}
   \|\nabla\zeta\|_{2p,B_r(x)}
      \leq C D^{-1}(s_0/r)^{1/(4p)}.
\end{equation}
For $l\leq r$, let $U_l$ be the union of the closed neighborhoods
in Step~2 at radius $l$. We first prove
\begin{equation}\label{eq:pack-group}
    \mu(U_l\cap B_r(x))\leq C(l/r)^p\mu(B_r(x)).
\end{equation}
Consider a class whose neighborhood meets $B_r(x)$, and let $y$
be its representative. We have $\varrho(y)<L_y/A_0$, whereas
$\varrho>7L_y/8$ somewhere in $B_l(y)$. By \eqref{eq:pack-lip}
there are two balls of radius $cl$ in $B_{2l}(y)$ on which
\[
      \varrho\leq L_y/4,\qquad \varrho\geq3L_y/4,
\]
respectively. Each occupies a fixed proportion of $B_{2l}(y)$.
On at least one of these balls the difference between
$\log\varrho$ and its average on $B_{2l}(y)$ has absolute value
at least $(\log 3)/2$. Thus Poincar\'e with dilation $\lambda$ gives
\begin{equation}\label{eq:pack-Plow}
    \int_{B_{2\lambda l}(y)}|\nabla\log\varrho|^p
        \geq c l^{-p}\mu(B_l(y)).
\end{equation}
These enlarged balls have bounded overlap by the separation of
the representatives. They lie in $B_{(4+2\lambda)r}(x)$. Summing
\eqref{eq:pack-Plow} and using \eqref{eq:pack-P} on this last ball
gives \eqref{eq:pack-group} by doubling.

After the modification at $l=s_0 M_0^{-j}$, the Lipschitz constant
is at most
\[
     4D^{-1}C_0^{j+1}=4 C_0 D^{-1}(s_0/l)^{1/(4p)} .
\]
In particular, before the first modification with $l\leq r$ the
Lipschitz constant is at most $C D^{-1}(s_0/r)^{1/(4p)}$. For
each $l\leq r$ the change in the gradient is supported in $U_l$.
By the triangle inequality in the normalized $L^{2p}$ norm and
\eqref{eq:pack-group},
\[
 \begin{aligned}
    \|\nabla\zeta\|_{2p,B_r(x)}
      &\leq C D^{-1}(s_0/r)^{1/(4p)}
         +C D^{-1}\sum_{l\leq r}(s_0/l)^{1/(4p)}(l/r)^{1/2}\\
      &\leq C' D^{-1}(s_0/r)^{1/(4p)} .
 \end{aligned}
\]
The series converges since $1/2-1/(4p)>0$. This proves
\eqref{eq:pack-average}.

\proofstep{4}{Estimation of the integral}
Let $E=E_l$ or let $E=E_*$ with $l=s_0$, and put $B=B_l(y)$ for
$y\in E$. For every $z\in E\cap B$, we have
\[
    L(B)\leq L(B_{2l}(z))\leq 2M_0 L(B_{l/M_0}(z))
             \leq 2M_0 A_0\varrho(z) .
\]
Thus $v(z)\leq (2M_0A_0)^\alpha m(B)$. By \eqref{eq:pack-A},
\[
   \left(\frac1{\mu(B)}\int_{E\cap B}G^q\right)^{1/q}
        \leq C m(B)^p l^{1-p}.
\]
Since $D\leq1$ and $l\leq s_0$, H\"older's inequality and
\eqref{eq:pack-average} yield
\begin{equation}\label{eq:pack-one}
 \begin{aligned}
   &\int_{E\cap B}G\big(|\nabla\zeta|+|\nabla\zeta|^2\big)\\
   &\hspace{8mm}\leq C m(B)^p l^{1-p}\mu(B)
                         D^{-2}(s_0/l)^{1/(2p)} .
 \end{aligned}
\end{equation}

The integral vanishes on every $E_l'$ by Step~2. Cover
$E_l\setminus E_l'$ by $B_l(y)$ from a maximal $l$-separated
subset of $E_l\setminus E_l'$. At each center the defining
inequality of $E_l'$ fails. Since $m(B_{8l}(y))\geq8^{-\alpha}m(B)$,
\[
     m(B)^p l^{-p}\mu(B)\leq C\cL(B_{8l}(y)).
\]
Applying \eqref{eq:pack-charge} at each $l$ to these enlarged
balls of bounded overlap, we bound the sum of \eqref{eq:pack-one} over all such balls and all
radii by
\[
    C D^{-2} H(b)\sum_l l(s_0/l)^{1/(2p)}
      \leq C D^{-2} s_0 H(b)=C\eta H(b).
\]
For $E_*$ we use the same covering at radius $s_0$. In this
case $B_2\subset B_4(y)$, so \eqref{eq:growmin} gives
\[
    m(B)\leq(4/s_0)^\alpha m(B_4(y))\leq(4/s_0)^\alpha .
\]
Summing \eqref{eq:pack-one} gives at most
\[
     C D^{-2}s_0^{1-p-\alpha p}V_2
        = C\eta^{1-p-\alpha p}D^{-2p(1+\alpha)}V_2 .
\]
This proves \eqref{eq:pack-cost}.
\end{proof}

\medskip
\subsection{Estimation of the torsion integral}

\begin{proof}[Proof of Proposition~\ref{prop:global}]
Fix $a,b,\eta$ as in \eqref{eq:iteration}, and let $\zeta$ be
the cut-off function in Lemma~\ref{prop:pack-cost}. Put
$\chi=\zeta^4$. In order to use \eqref{eq:lg-weak}, we first
approximate $v$ by functions with relatively compact superlevel
sets.

\proofstep{1}{The lower levels and a bound for the torsion}
By \eqref{eq:min-coeff} and $m(B_4)\geq2^{-\alpha}$, we have
$\sup_{B_2}F\leq C$. Let $\tau_{B_2}$ denote the torsion of $B_2$.
Using \eqref{eq:replacement} in $B_2$ and harmonic comparison, we get
\[
     \int_{B_2}\tau_{B_2}\Delta F
       =n\int_{B_2}(H_{B_2}F-F)\leq C V_2 .
\]
As $\tau_{B_a,t}\leq\tau_{B_2}$, the contribution to $H(a)$ from
$0<t<s$ is at most $Cs^{p^*}V_2$ for any $s>0$. Since
$\inf_{B_2}v=1$, by \eqref{eq:pwh} with exponent $\gamma=p-1$
we can fix $s>2$ depending only on $n,p$ such that
\[
    \mu(B_4\cap\{v>s\})\leq\tfrac12\mu(B_4).
\]

For any relatively compact open $\Omega\subset\{v>s\}$, let
$\tau\in W^{1,2}_0(\Omega)$ solve $-\Delta\tau=n\chi$ and extend it
by zero to $M$. We claim that
\begin{equation}\label{eq:all-taub}
     \sup_{B_2}\tau\leq C .
\end{equation}
In fact, since $\tau$ vanishes on at least half of $B_4$, by
Poincar\'e and the equation for $\tau$,
\[
     \int_{B_4}\tau^2
       \leq C\int_M|\nabla\tau|^2
       = C n\int_{B_2}\chi\tau
       \leq C V_2^{1/2}\left(\int_{B_4}\tau^2\right)^{1/2}.
\]
Testing with $\varphi\min(1,\tau/\epsilon)$ for nonnegative
$\varphi\in C_c^\infty(M)$ and letting $\epsilon\to0$, we see
that the extension satisfies $-\Delta\tau\leq n$ weakly on $M$.
The positive part of $\tau-\tau_{B_4}$ is therefore subharmonic
in $B_4$. The mean value inequality and \eqref{eq:dirichlet}
for $\tau_{B_4}$ yield
\eqref{eq:all-taub}.

\proofstep{2}{Approximation and the boundary values of the residual}
For each large integer $J$, apply Lemma~\ref{lem:approx-local}
with $V=v$ and $l=J$. Since $Fv^\sigma$ is locally Lipschitz, we
can choose $v_J$ such that
\[
    0<v_J\leq v,\qquad \|v_J-v\|_{C^1(\ov B_J)}\leq1/J,
\]
\[
    g_J=-\Delta_p v_J\geq0,\qquad
    g_J=Fv^\sigma\text{ in }B_J,\qquad
    \operatorname{supp}g_J\subset B_{3J}.
\]
If $r=d(o,x)\geq5J$, the ball $B_{r/4}(x)$ misses the source.
Hence by \eqref{eq:outside-sup} and Lemma~\ref{lem:auto},
\[
     v_J(x)\leq C\inf_{B_J}v_J\leq C\inf_{B_J}v\leq C_v J^{-k}.
\]
Thus for all sufficiently large $J$ and $t\geq s$,
\[
   \Omega_t^J=\{v_J>t\}\subset B_{5J}\cap\{v>s\}.
\]
Denote by $H_t^J$ the harmonic replacement in $\Omega_t^J$
and by $\tau_{\chi,t}^J$ the corresponding weighted torsion.

Fix $T>\max\{s,\sup_{B_2}v\}$. The residual $R_J=g_J-Fv_J^\sigma$
is nonnegative in $B_J$ and converges to zero uniformly on $B_2$.
For $s\leq t\leq T$ and $x\in\partial\Omega_t^J$, we have
$R_J(x)\geq -F(x)t^\sigma$. By \eqref{eq:autogrowth}, it follows
that
\[
    R_J\geq-C_v T^\sigma J^q\vartheta_J
                 \quad\text{on }\partial\Omega_t^J,
\]
where $0\leq\vartheta_J\leq1$ is a Lipschitz function equal to zero
on $B_{J/2}$ and one outside $B_J$.

Set $Y=\mathbf1_{\Omega_t^J}H_t^J\vartheta_J$. As in the proof of
Lemma~\ref{lem:local-capacity}, the zero extension is subharmonic
in $B_{J/2}$, and $0\leq Y\leq1$. Since $Y$ vanishes where $v\leq s$,
the mean value inequality and \eqref{eq:pwh} with $\gamma=p-1$
give, for $1\leq l\leq J/4$,
\[
 \begin{aligned}
     \sup_{B_l}Y
       &\leq C \frac{\mu(B_{2l}\cap\{v>s\})}{\mu(B_{2l})}
                         \sup_{B_{2l}}Y \\
       &\leq C (\inf_{B_{4l}} v)^\gamma \sup_{B_{2l}}Y
        \leq C_v l^{-k\gamma}\sup_{B_{2l}}Y .
 \end{aligned}
\]
Fix an integer $d>q/(k\gamma)$. For large $J$ we apply the last
estimate $d$ times, with $l=2^{-i-1}J$ for $1\leq i\leq d$.
Since $2^{-d-1}J>2$, this gives
\[
      \sup_{B_2}Y\leq C_{v,d}J^{-dk\gamma}=o(J^{-q}).
\]
Consequently, by harmonic comparison,
\[
      H_t^J R_J\geq-o(1)\quad\text{on }B_2\cap\Omega_t^J
\]
uniformly for $s\leq t\leq T$. Here and below $v,T$ are fixed as
$J\to\infty$.

\proofstep{3}{Application of the localized formula}
Apply \eqref{eq:lg-weak} to $v_J,F,\chi$ between $s$ and $T$ on a
smooth bounded domain containing $\ov{B}_{5J}$. Since $v_J\leq v$,
$Q_\chi(T)=0$. Dropping the negative term in $Q_\chi(s)$ and using
\eqref{eq:local-capacity} and the bound for $F$ on $B_2$, we have
$Q_\chi(s)\leq C V_2$. By Step~2 the integrated residual is bounded
below by $-o(1)$. Put
\[
   A_t^J=\mathbf1_{\Omega_t^J} H_t^J(|\nabla v_J|^p),\qquad
   G_J=\int_s^T(A_t^J)^{1/q}\,dt+v|\nabla v|^{p-1}.
\]
We take jointly measurable representatives, which exist by
right continuity in $L^2$ of the replacements restricted to their
superlevel sets and extended by zero. By \eqref{eq:all-taub} and
$|\nabla\chi|\leq4|\nabla\zeta|$, we obtain
\[
 \begin{aligned}
    \frac{p^*}{n}\int_s^T t^\sigma\int_M\tau_{\chi,t}^J\Delta F\,d\mu\,dt
      &\leq C V_2+o(1)\\
      &\quad+C\int_{B_2}G_J\big(|\nabla\zeta|+|\nabla\zeta|^2\big).
 \end{aligned}
\]
Here we used $\int_s^T\mathbf1_{\Omega_t^J}\,dt\leq v_J$ and
$C^1$ convergence on $\ov B_2$ for the flux term. The resulting
error is at most $o_J(1)\|\nabla\chi\|_{L^1}$, since the cut-off
was fixed before choosing $J$.

To verify \eqref{eq:pack-A} for $G_J$, take $B=B_l(y)\subset B_2$.
On $\{v\leq h\}$ the integrand $A_t^J$ vanishes for $t\geq h$.
Extending $A_t^J$ by zero outside $[s,T]$, H\"older's inequality
and \eqref{eq:local-capacity} give
\[
    \int_{B\cap\{v\leq h\}}
      \left(\int_s^T(A_t^J)^{1/q}\,dt\right)^q
      \leq h^{q-1}\int_0^h\int_B A_t^J\,d\mu\,dt
      \leq C h^{pq}l^{-p}\mu(B),
\]
since $p+q=pq$. For the other term, \eqref{eq:allp-proj-energy}
yields
\[
    \int_{B\cap\{v\leq h\}}(v|\nabla v|^{p-1})^q
       \leq h^{pq}\int_B|\nabla\log v|^p
       \leq C h^{pq}l^{-p}\mu(B).
\]
Lemma~\ref{prop:pack-cost} now applies with a constant independent
of $J$ and $T$. We conclude that
\[
   \limsup_{J\to\infty}\int_s^T t^\sigma
              \int_M\tau_{\chi,t}^J\Delta F\,d\mu\,dt
     \leq C\eta H(b)+C_\eta(b-a)^{-N} V_2 .
\]

\proofstep{4}{Passage to the limit}
For each fixed $t\in[s,T]$, every compact subset of
$B_a\cap\{v>t\}$ lies in $\Omega_t^J$ for all sufficiently large
$J$. Since $\chi=1$ on $B_a$, comparison on relatively compact
subdomains and increasing exhaustion give
\[
    \liminf_{J\to\infty}\int_M\tau_{\chi,t}^J\Delta F
         \geq\int_{B_a}\tau_{B_a,t}\Delta F .
\]
Applying Fatou's lemma in $t$ and adding the estimate for the lower
levels in Step~1, we obtain \eqref{eq:iteration}, since $T>\sup_{B_2}v$.

Finally, fix $\eta$ so small that $2^NC\eta<1/2$. Iterating
\eqref{eq:iteration} at consecutive radii $a_j=2-2^{-j}$ gives
\[
    H(1)\leq 2^N C_\eta V_2\sum_{i=0}^{j-1}(2^NC\eta)^i
                         +(C\eta)^j H(2).
\]
Since $H(2)$ is finite for the given solution, letting $j\to\infty$
proves \eqref{eq:all-local}. This completes the proof of
Proposition~\ref{prop:global}.
\end{proof}

\medskip
\Needspace{12\baselineskip}
\section{Exclusion of slow decay}\label{sec:tor-slow}

In this section we exclude the decay rate that would follow
from Lemma~\ref{lem:pack-press} and Proposition~\ref{prop:global}
if $K$ were nonconstant.

\begin{prop}\label{prop:tor-slow}
Fix $o\in M$ and assume that $\mu(B_R(o))\geq v_0 R^n$ for some
$v_0>0$ and all sufficiently large $R$. Suppose also that
$K_\infty=\sup_M K<\infty$. There do not exist constants
$c,C>0$ such that
\begin{equation}\label{eq:slow-assume}
       c r^{-\frac{n-p}{p}}\leq u\leq C r^{-\frac{n-p}{p}},\qquad
       |\nabla u|\leq C r^{-n/p}
\end{equation}
outside a compact subset of $M$, where $r=d(o,\cdot)$.
\end{prop}

Throughout this section, we argue by contradiction and assume
that \eqref{eq:slow-assume} holds. For small $\theta>0$, the
positivity of $u$ on compact sets and \eqref{eq:slow-assume} give
\begin{equation}\label{eq:slow-balls}
       B_{c\theta^{-1/k}}\subset\{u>\theta\}\subset B_{C\theta^{-1/k}},
       \qquad |\nabla u|^p\le C\theta^{p^*}
                       \quad\text{on }\{u=\theta\}.
\end{equation}
Since $n/k=p^*$, the outer ball has volume at most $C\theta^{-p^*}$.
By harmonic comparison in \eqref{eq:weak-P}, $\cP_D(\theta)$
is bounded above independently of $\theta$, where $D$ is any
smooth bounded domain containing $\{u\ge\theta\}$. Its value is
independent of the choice of $D$, so we write
$\cP(\theta)=\cP_D(\theta)$. Using a common domain
for each pair of levels, we deduce from Proposition~\ref{prop:weak} that
\begin{equation}\label{eq:limP}
       c_0:=\frac1n\lim_{\theta\downarrow0}\cP(\theta)
                                             \in[0,\infty).
\end{equation}

We shall use the following consequence of the boundedness of $K$.
Since $K_\infty-K$ is nonnegative and superharmonic, by \eqref{eq:wh},
\begin{equation}\label{eq:meanK}
          \fint_{B_R}(K_\infty-K)
             \le C\inf_{B_{R/2}}(K_\infty-K)\longrightarrow0
               \qquad\text{as } R\to\infty .
\end{equation}

\medskip
\subsection{Rescaling and choice of a component}

Fix $S>2$, put $I=[-S,S]$ and take $R_j\to\infty$. Let
\[
          g_j=R_j^{-2}g,\qquad u_j=R_j^ku,\qquad K_j=K .
\]
In the rest of this section we use the metric $g_j$ and the
corresponding measure $\mu_j$. The equation is unchanged.
Since $kp^*=p(k+1)=n$, the functional at level $t$ for $u_j$
is the original one at level $R_j^{-k}t$. On any fixed annulus
about $o$ we have $c\leq u_j\leq C$ and $|\nabla u_j|\leq C$
for large $j$, with constants depending on the annulus.
By \eqref{eq:meanK} and volume comparison,
\[
       \int_{B_{g_j}(o,L)} |K_j-K_\infty|\,d\mu_j=o(1)
                    \quad\text{for each fixed }L>0 .
\]
Here $o(1)$ denotes a quantity tending to zero as $j\to\infty$
with $I$ fixed. Constants depending on $I$ will be denoted by $C_I,c_I$.

We write $t=e^{-s}$ and fix $0<a<e^{-S-1}$. Decrease $c$ and
increase $C$ in \eqref{eq:slow-balls} to allow a fixed margin.
Choose $b>e^{S+1}$ so large that $Cb^{-1/k}<c(e^{S+1})^{-1/k}$.
Thus in the rescaled metric the outer ball at level $b$ lies
inside the inner ball at level $e^{S+1}$. For each large $j$
take a smooth bounded domain containing $\{u_j\ge a/2\}$ and
the fixed balls used below.

Apply the approximation from below in Section~\ref{sec:torsion}
to $u_j$ on this domain. Denote a Morse approximant by $v_j$
and put
\[
 \begin{aligned}
 a_j&=|\nabla v_j|,&
 \omega_j&=(a_j^{p-1}-\epsilon_j^{p-1})_+,\\
 J_j&=\omega_j\nabla v_j/a_j,&
 F_j&=(a_j^p-\epsilon_j^p)_+ .
 \end{aligned}
\]
Set $J_j=0$ at $a_j=0$. Thus $J_j=-Z$ and $F_j=qG(a_j)$ in
Section~\ref{sec:torsion}. For each fixed $j$ we choose the approximation so that $\epsilon_j$,
the $C^1$ error in $v_j$ and the $W^{1,2}$ errors of $J_j,F_j$ relative to
$A_p(\nabla u_j),|\nabla u_j|^p$ are smaller than $1/j$.
We require the same accuracy at the two endpoints $a,b$ for the functional in \eqref{eq:tor-approx} with $\chi=1$
and for
\[
 \|-\Div J_j-K_jv_j^\sigma\|_2,\qquad
 \int_a^b\cE_{v_j}(t)\,dt .
\]
This is possible by \eqref{eq:R-small}, \eqref{eq:tor-diagonal}
and convergence of the Dirichlet projections at every level.
In particular, $v_j<a$ on the boundary of the chosen domain.
The constants in the approximation need not be uniform in $j$.

For $s\in[-S-1,S+1]$, let $\Omega_j(s)$ be the connected
component of $\{v_j>t\}$ containing $o$. For $s\in I$, it contains
the whole superlevel set $\{v_j>b\}$. Indeed, this set lies in
$B_{Cb^{-1/k}}$, where $u_j\ge e^{S+1}$ and hence $v_j>e^S$. For a regular value $t$, write $\Sigma_j(s)=\partial\Omega_j(s)$.
We denote by $A_j$ the harmonic replacement of $F_j$ on
$\Omega_j(s)$ and by $\tau_j$ the torsion function of this component.
Set
\[
 \begin{aligned}
 M_j&=\mu_j(\Omega_j(s)),&
 N_j&=\int_{\Omega_j(s)} K_jv_j^\sigma\,d\mu_j,\\
 T_j&=K_\infty t^{p^*}M_j,&
 Z_j&=tN_j .
 \end{aligned}
\]
We shall compare the two quantities
\[
       Y_j(s)=\frac{Z_j+c_0}{T_j},\qquad
       D_j(s)=\fint_{\Omega_j(s)}A_j\,d\mu_j .
\]

\begin{lemma}\label{lem:slow-init}
There exist $c_1,C_1>0$ independent of $S$ such that, for all
sufficiently large $j$ and all regular times in $I$,
\begin{equation}\label{eq:slow-both}
       c_1\le T_j,Z_j\le C_1 .
\end{equation}
Moreover, uniformly at these times,
\begin{equation}\label{eq:slow-prelimit}
       Y_j=1+\frac{\beta D_j}{K_\infty t^{p^*}}+o(1).
\end{equation}
\end{lemma}

\begin{proof}
By \eqref{eq:limP} the two approximate endpoint values tend to
$nc_0$. By the integrated identity \eqref{eq:tor-error} and
the estimate for $\cE_{v_j}$, it follows that
\begin{equation}\label{eq:small-def}
          \int_a^b \cD_{v_j}(t)\,dt=o(1),
\end{equation}
where $\cD_{v_j}$ denotes the sum of the four nonnegative terms
on the entire superlevel set. Fix a regular time $s\in I$ and apply
the \hyperref[obs:level-components]{comparison on components}
in Subsection~\ref{subsec:critical-levels} on the fixed set
$\Omega_j(s)$ between $t$ and $b$. At $b$ the restricted and
unrestricted functionals agree. Thus the functional on
$\Omega_j(s)$ is $nc_0+o(1)$ uniformly. The same conclusion
holds on the whole superlevel set.

By \eqref{eq:slow-balls} and the assumed volume growth,
\[
        c t^{-p^*}\leq M_j\leq C t^{-p^*}
\]
with constants independent of $S$. Hence
$T_j$ satisfies \eqref{eq:slow-both}. Since $v_j\ge t$ in $\Omega_j(s)$,
the mean convergence of $K_j$ implies $Z_j\ge T_j-o(1)$.
Also $K_j\le\cH K_j\le K_\infty$. Applying \eqref{eq:tor-approx}
on the component, we find that
\[
       Z_j+c_0=T_j+\beta M_jD_j+o(1).
\]
This proves \eqref{eq:slow-prelimit} and explains the choice of
$c_0$. On the boundary we have $u_j=t+o(1)$ and hence
$F_j\le Ct^{p^*}$ by \eqref{eq:slow-balls} and the $C^1$ approximation.
Comparison gives $D_j\le Ct^{p^*}$, proving the upper bound for $Z_j$.
The same proof gives the upper bound on the whole superlevel set.
\end{proof}

\medskip
\subsection{The oscillation of the boundary values}

\begin{lemma}\label{lem:slow-slope}
We have
\begin{equation}\label{eq:slow-slope}
 \int_I\int_{\Sigma_j(s)}
      |F_j-D_j(s)|^2\omega_j\,dS_j\,ds=o(1).
\end{equation}
\end{lemma}

\begin{proof}
Choose a fixed annulus $\cU$ in the scaled distances
containing the level strips for $[-S-1,S+1]$ and $\Omega_j(S)\setminus\Omega_j(-S)$, with room on both sides. This is possible by
the ball inclusions. Lemma~\ref{lem:flux} applied on a larger annulus
to $u_j$, with bounded flux and bounded source there, gives by
the chain rule and the chosen approximation
\[
 |F_j|+|J_j|\le C_I,\qquad
 \int_{\cU}(|\nabla F_j|^2+|\nabla J_j|^2)\le C_I .
\]
These bounds hold also on a slight enlargement. Using $F_j$
times an annular cut-off equal to one near all boundaries as
competitor, comparison and minimality yield
\[
 0\le A_j\le C_I,\qquad \int_{\Omega_j(s)}|\nabla A_j|^2\le C_I .
\]

\proofstep{1}{An interior estimate} The third nonnegative
term in \eqref{eq:tor-error} uses $A_j/q$ as its harmonic datum,
so the coefficient of $|\nabla A_j|^2$ contains $p^*/q^2$.
Since
\[
 -\Phi_{\epsilon_j}''(A_j/q)
   =(q-1)(A_j+\epsilon_j^p)^{1/q-2}\ge c_I>0
\]
and $|dt|=t\,ds$, we obtain from \eqref{eq:small-def}
\[
 \int_I\int_{\Omega_j(s)}
       \sqrt{2\tau_j}\,|\nabla A_j|^2=o(1).
\]
All moving quantities are measurable by pullback on the finitely
many regular intervals.

Fix $0<h<1$. The component at the earlier time $U=\Omega_j(s-h)$ is at distance
at least $c_I h$ from $\Sigma_j(s)$ by the gap $t(e^h-1)$ and
the annular gradient bound. Let $\cV$ be the $c_I h/2$ neighborhood of $U$.
Comparing $\tau_j$ with the function
$((c_Ih/2)^2-d(y,\cdot)^2)/2$ on the ball of radius $c_Ih/2$
about each $y\in\cV$, we obtain $\sqrt{2\tau_j}\ge c'_I h$. Thus
\[
 \int_I\int_{\cV}|\nabla A_j|^2=o_{j\to\infty}(1),\qquad
 \int_U |A_j-(A_j)_U|^2
       \le C_{I,h}\int_{\cV}|\nabla A_j|^2 .
\]
For the second estimate cover $U$ by balls about a maximal
$\delta$-separated set, with $\delta\ll c_Ih/\lambda$.
Volume comparison bounds their number, and connectedness gives chains of
overlapping $2\delta$ balls. Poincar\'e on common $8\delta$ balls
controls the differences of successive means. Their dilates lie
in $\cV$ and the volumes have a uniform positive lower
bound for fixed $h$ by relative comparison.

Monotonicity alone, including jumps, gives
\[
 \int_I\big(M_j(s)-M_j(s-h)\big)\,ds\le C_I h .
\]
Use $(A_j)_U$ as a competitor for $D_j$ and bound the error on
the omitted layer by its volume times $C_I$. Taking $j\to\infty$
and then $h\downarrow0$ yields
\[
 \int_I\int_{\Omega_j(s)} |A_j-D_j|^2=o(1).
\]

\proofstep{2}{The boundary estimate}
Apply the divergence theorem to $-\chi(A_j-D_j)^2J_j$, with
$\chi$ supported in $\cU$ and one near the boundaries.
The trace of $A_j$ is $F_j$, and $J_j\cdot\nu=-\omega_j$.
Thus the boundary term is the integrand in \eqref{eq:slow-slope}.
Writing $B_j=A_j-D_j$, we obtain
\[
    \int_{\Sigma_j} |F_j-D_j|^2\omega_j
     =-\int_{\Omega_j(s)}
          \left(B_j^2\Div(\chi J_j)+2\chi B_j\ip{J_j}{\nabla A_j}\right).
\]
Since $B_j$ is bounded, the Cauchy--Schwarz inequality, the
energy bound on $A_j$ and the $L^2$ bound on $\Div(\chi J_j)$
show that the absolute value of the right hand side is at most
$C_I\|B_j\|_{L^2(\Omega_j(s))}$. Integration in $s$ proves
\eqref{eq:slow-slope}.
\end{proof}

\medskip
\subsection{Comparison between two levels}

As $s$ increases, other components may join the one containing
$o$. At such a time $M_j$ and $N_j$ may jump. We compare the
quotients at two regular levels, allowing any number of critical
levels between them. The point is to treat all the components
which join in this interval at once.

We suppress the subscript $j$ on $v,F,J,\omega,K$ and on the
metric and measures. Write
\[
       f=Kv^\sigma,\qquad -\Div J=f+\cR,\qquad \|\cR\|_2=o(1).
\]
All the sets added to $\Omega_j(-S)$ up to time $S$ lie in the
annulus $\cU$ of Lemma~\ref{lem:slow-slope}. On a slightly larger
annulus $v$ is bounded above and away from zero, $|\nabla v|$,
$F$ and $J$ are bounded and $\|\nabla F\|_2+\|\nabla J\|_2\le C_I$.

\proofstep{1}{Choice of the levels}
Let $\widehat A(s)$ be the harmonic replacement of $F$ on the
whole set $\{v>e^{-s}\}$, and let $\widehat\tau(s)$ be its
torsion function. At regular times set
\[
 \cB_j(s)=\int_{\{v>e^{-s}\}}\sqrt{\widehat\tau(s)}
                      |\nabla\widehat A(s)|^2
        +\int_{\Sigma_j(s)}|F-D_j(s)|^2\omega .
\]
Then $\int_I\cB_j(s)\,ds=o(1)$. For the first term apply
Step~1 of Lemma~\ref{lem:slow-slope} on the whole superlevel set.
This is possible since $F$ is bounded on every level boundary
and \eqref{eq:small-def} includes all components. For the second
term use \eqref{eq:slow-slope}.
Choose integers $m=m_j\to\infty$ so slowly that
\[
 m\left(\int_I \cB_j(s)\,ds+
         \int_a^b(\cD_{v_j}+\cE_{v_j})(t)\,dt\right)\to0 .
\]
Divide $I$ into $m+1$ equal intervals. In the interior of each
choose a regular time $s_i$, $0\le i\le m$, at which $\cB_j$ is
at most twice its average there. Then
\[
 \sum_{i=0}^m \cB_j(s_i)=o(1),\qquad
 \max_i(s_{i+1}-s_i)=o(1),\qquad s_m-s_0=2S-o(1).
\]

For successive times write $t=e^{-s_i}$, $t'=e^{-s_{i+1}}$ and
$h_i=s_{i+1}-s_i$. Use unprimed and primed letters for the
corresponding values of $\Omega_j,M_j,T_j,Z_j,Y_j,D_j$.
As $t'<t$, the connected set $\ov\Omega$ lies in $\{v>t'\}$
and contains $o$. Thus $\ov\Omega\subset\Omega'$. Up to null
sets the difference
$\Omega'\setminus\Omega$ is the disjoint union of
\[
 W_i=\Omega'\cap\{t'<v<t\},\qquad
 V_i=(\Omega'\cap\{v>t\})\setminus\Omega .
\]
Here $V_i$ is a union of whole components at level $t$. All
these sets, for all $i$, are pairwise disjoint. In particular
$\sum_i(\mu(W_i)+\mu(V_i))\le C_I$. Our goal in the next two
steps is \eqref{eq:slow-layer}, which controls both sets using
the same number $D'$ from the outer level.

\proofstep{2}{Two estimates with the flux as weight}
Put $G=(F-D')^2$. For fixed $j$ the field $J$ is Lipschitz,
and both endpoint levels are regular. Green's formula on
$\Omega'$ with test $(t-v)_+G$ gives
\[
 \begin{aligned}
 \int_{W_i}G\ip J{\nabla v}
   &=(t-t')\int_{\partial\Omega'}G\omega\\
   &\quad+\int_{W_i}(t-v)
                \big(\ip J{\nabla G}-G(f+\cR)\big).
 \end{aligned}
\]
Here $J\cdot\nu=-\omega$ on $\partial\Omega'$. Since $f\ge0$
and $t-t'\le C_Ih_i$, the right hand side is at most
\[
 C_I h_i\left(\cB_j(s_{i+1})+
                     \int_{W_i}(|\nabla F|+|\cR|)\right).
\]
Its sum tends to zero. As $\ip J{\nabla v}\ge |J|^q$, we get
\[
 \sum_i\int_{W_i}|F-D'|^2 |J|^2=o(1).
\]
Indeed, the estimate holds first with $|J|^q$ in place of
$|J|^2$. For any $d>0$ we have
$|J|^2\le d^2+C_{I,d}|J|^q$ since $J$ is bounded on $\cU$.
Use $\sum_i\int_{W_i}G\le C_I$ and let $j\to\infty$, then
$d\downarrow0$.

On $V_i$ put $A=\widehat A(s_i)$. Since $V_i$ is a union of
components, $A$ minimizes the Dirichlet energy there with boundary
values $F$. Thus
\[
 \sum_i\int_{V_i}|\nabla A|^2\le\int_{\cU}|\nabla F|^2\le C_I.
\]
We claim that
\[
                  \sum_i\int_{V_i}|J|\,|\nabla A|=o(1).
\]
To see this, fix a small $\delta>0$. Where $v\ge t+\delta$ in
$V_i$, the gradient bound for $v$ gives an interior ball of
radius $c_I\delta$ about each point. By Laplacian comparison
with the torsion of a Euclidean ball,
$\sqrt{\widehat\tau(s_i)}\ge c'_I\delta$ there. Hence the assertion
on these sets follows from Step~1 and Cauchy--Schwarz. On the
remaining layers test the equation with $\min(v-t,\delta)$ on
each $V_i$, extended by zero. We obtain
\[
 \sum_i\int_{V_i\cap\{v<t+\delta\}} |J|^q
       \le \delta\sum_i\int_{V_i}(f+|\cR|)\le C_I\delta .
\]
Since $J$ is bounded, its $L^2$ norm on this union tends to zero
uniformly as $\delta\downarrow0$. Another application of
Cauchy--Schwarz proves the assertion.

\proofstep{3}{Removal of the weight}
On $U_i=\Omega'\setminus\ov\Omega$ put
$B=F+(A-F)\mathbf1_{V_i}$. The difference $A-F$ belongs to
$W^{1,2}_0(V_i)$, so its zero extension gives $B\in W^{1,2}(U_i)$
with trace $F$ on both boundary parts. By comparison $|B|\le C_I$.
Green's formula yields
\[
 \begin{aligned}
 \int_{U_i} f(B-D')^2
 &=\int_{\partial\Omega'}G\omega-\int_{\partial\Omega}G\omega\\
 &\quad+2\int_{U_i}(B-D')\ip J{\nabla B}
                  -\int_{U_i}\cR(B-D')^2 .
 \end{aligned}
\]
The inner boundary term is nonpositive. The sum of the outer
terms is $o(1)$ by Step~1. For the gradient term on the layers use
\[
 \sum_i\int_{W_i}|F-D'||J|\,|\nabla F|
 \le \left(\sum_i\int_{W_i}|F-D'|^2|J|^2\right)^{1/2}
                \|\nabla F\|_{L^2(\cU)}=o(1),
\]
and on $V_i$ use the last estimate of Step~2. The residual contributes
$o(1)$ by disjointness. Replacing $K$ by $K_\infty$ in the sum
on the left costs $o(1)$ for the same reason, since
$K\to K_\infty$ in $L^1(\cU)$. As $K_\infty>0$ and $v\ge c_I$,
we conclude that
\begin{equation}\label{eq:slow-layer}
 \sum_i\left(\int_{W_i}|F-D'|^2+\int_{V_i}|A-D'|^2\right)=o(1).
\end{equation}

\medskip
\subsection{Growth of the quotient}

\begin{proof}[Completion of the proof of Proposition~\ref{prop:tor-slow}]
We keep the notation of the preceding subsection. We shall write
$e_i$ for an error which may change from line to line and satisfies
\[
                    \sum_{i=0}^{m-1}|e_i|=o(1).
\]
In particular, an error bounded by $C_Ih_i(M'-M)$ or by
$C_Ih_i^2$ has this property.

Test the equation for $J$ on $\Omega'$ with
$\min(v-t',t-t')$. The contribution of $f$ on
$\Omega'\setminus\Omega$ is bounded by $C_Ih_i(M'-M)$, and the
residual costs at most $C_I h_i\|\cR\|_2$. Hence
\[
 \int_{W_i}\ip J{\nabla v}=(t-t')\int_\Omega f+e_i=h_i Z+e_i .
\]
Since $\ip J{\nabla v}=F+o(1)$ uniformly on $\cU$, disjointness,
\eqref{eq:slow-layer} and Cauchy--Schwarz give
\[
                        D'\mu(W_i)=h_iZ+e_i .
\]

On $V_i$ we use the \hyperref[obs:level-components]{comparison
on components} between $t$ and $b$. Since $\{v>b\}\subset\Omega$,
the functional on $V_i$ at $b$ vanishes. Its value at $t$ is
therefore bounded in absolute value by
$\int_a^b(\cD_{v_j}+\cE_{v_j})$. By the choice of $m$, the sum
of these bounds tends to zero. Using \eqref{eq:tor-approx}
and \eqref{eq:slow-layer}, we obtain
\[
       t\int_{V_i}f=(K_\infty t^{p^*}+\beta D')\mu(V_i)+e_i .
\]
Here the harmonic replacement of $K$ lies between $K$ and
$K_\infty$, so the total error in replacing it by $K_\infty$
is $o(1)$. We may replace $t$ by $t'$ on both sides at a cost
of at most $C_Ih_i\mu(V_i)$. On $W_i$ we have $t'<v<t$, whence
\[
       t'\int_{W_i}f= K_\infty(t')^{p^*}\mu(W_i)+e_i .
\]
Combining the last two formulas and using \eqref{eq:slow-prelimit}
at $s_{i+1}$, we conclude that
\[
 t'\int_{\Omega'\setminus\Omega}f
       -Y'K_\infty(t')^{p^*}(M'-M)
        =-\beta h_i Z+e_i .
\]
The uniform error in \eqref{eq:slow-prelimit} is multiplied by
$M'-M$, whose sum is bounded.

Finally, $Z'=e^{-h_i}Z+t'\int_{\Omega'\setminus\Omega}f$.
Using the definition of $Y$ we find
\[
 \begin{aligned}
 e^{-p^*h_i} T(Y'-Y)
   &=(e^{-h_i}-e^{-p^*h_i})Z+(1-e^{-p^*h_i})c_0\\
   &\quad+t'\int_{\Omega'\setminus\Omega}f
               -Y'K_\infty(t')^{p^*}(M'-M)\\
   &= h_i\big(Z/k+p^*c_0\big)+e_i ,
 \end{aligned}
\]
since $p^*-1-\beta=1/k$ and $\sum_i h_i^2=o(1)$.
Since $T\ge c_1$ and $Z\ge T-o(1)$ uniformly, division by
$e^{-p^*h_i}T$ preserves summability of the errors. As $c_0\ge0$,
we have $Y'-Y\ge h_i/k-|e_i|$ after enlarging the errors by
$h_i\,o(1)$. Summation gives
\[
 \frac{C_1+c_0}{c_1}\ge Y_j(s_m)-Y_j(s_0)
              \ge\frac{2S}{k}-o(1).
\]
Let $j\to\infty$ and then $S\to\infty$. The constants on the
left are independent of $S$, a contradiction.
\end{proof}

\medskip
\section{Proof of Theorem~\ref{thm:p}}\label{sec:center}

We divide the proof into three parts. We first use
Lemma~\ref{lem:pack-press} and Propositions~\ref{prop:global}
and~\ref{prop:tor-slow} to show that the potential is constant.
We then prove the constancy of $P$ and determine the center of
the solution.

\medskip
\subsection{Constancy of the potential}

\begin{prop}\label{prop:constant}
Under the assumptions of Theorem~\ref{thm:p}, $K$ is a positive constant.
\end{prop}
\begin{proof}
Suppose that $K$ is nonconstant. If $\Delta K=0$, the Harnack
inequality applied to $K-\inf_M K$ on expanding balls gives
$K\equiv\inf_M K$. Hence $\Delta K>0$ on some ball $B'$.
For $0<t<m(B')$ the torsion in \eqref{eq:main-mass} is the
torsion of $B'$ itself. Thus $\cL(B')>0$.

\proofstep{1}{Estimates for the minimum of $u$ and the volume of balls}
Set $X_R=R^km(R)$ and $\Theta_R=R^{-n}\mu(B_R)$. By
Lemma~\ref{lem:auto} and volume comparison, both are bounded
above for $R\ge1$. For all sufficiently large $R$, domain comparison
and Proposition~\ref{prop:global} give
\[
       0<\cL(B')\le\cL(B_R)
          \le C R^{-p}m(2R)^p\mu(B_{2R})
          =2^p C X_{2R}^p\Theta_{2R}.
\]
Consequently both factors are bounded away from zero.
Since $\sup_{B_{R/2}}K\le C X_R^{-p/k}$ by \eqref{eq:min-coeff},
we have proved
\begin{equation}\label{eq:lowerboth}
\begin{gathered}
 cR^n\leq\mu(B_R)\leq CR^n,\qquad cR^{-k}\leq m(R)\leq CR^{-k},\\
 0<K_\infty:=\sup_M K<\infty .
\end{gathered}
\end{equation}

\proofstep{2}{An upper bound for the pressure at infinity}
The nondecreasing function $R\mapsto\cL(B_R)$ is bounded by
Step~1. If $r(x)=R$ and $B=B_{R/4}(x)$, then $B$ and $B_{3R/4}$ are disjoint subsets of $B_{2R}$.
At each level, the torsion functions on the two smaller sets
are bounded by that on the larger set. Since $\Delta K\ge0$,
we obtain
\[
 \cL(B)\le\cL(B_{2R})-\cL(B_{3R/4})\longrightarrow0.
\]
By relative volume comparison and $m(B)\ge m(2R)$,
\[
 (R/4)^{-p}m(B)^p\mu(B)\ge cR^{-p}m(2R)^p\mu(B_{2R})\ge c'>0 .
\]
Thus the hypothesis of Lemma~\ref{lem:pack-press} holds on $B$
for all large $R$, uniformly in $x$. Since $\sup_{B_{2R}}w\le CR$,
\[
 P(x)\le CR^{-p}(\sup_{B_{2R}}w)^{p-1}\le C/R .
\]

\proofstep{3}{From the minimum to pointwise decay}
By Step~1 we have $w\le Cr$ at infinity. Combining Step~2
with \eqref{eq:P} gives a uniform gradient bound there,
\[
                     |\nabla w|^p\le(q/n)wP\le C.
\]
Fix $0<\epsilon<1/4$ and put $r=r(x)$. By relative volume
comparison, $B_{\epsilon r}(x)$ occupies at least a fraction
$c\epsilon^n$ of $B_{2r}$. By \eqref{eq:meanK}, for all large
$r$ this ball contains $y$ with $K(y)\ge K_\infty/2$. Thus
$w(y)\ge K(y)/P(y)\ge c r$ with $c$ independent of $\epsilon$.
A minimizing segment from $y$ to $x$ stays outside $B_{3r/4}$.
Integrating the gradient bound along it gives
\[
              w(x)\ge w(y)-C d(x,y)\ge(c-C\epsilon)r .
\]
Fixing $\epsilon$ sufficiently small yields $cr\le w\le Cr$.
Since $|\nabla u|=ku|\nabla w|/w$, we obtain \eqref{eq:slow-assume}. In view of \eqref{eq:lowerboth}, this
contradicts Proposition~\ref{prop:tor-slow}. Therefore $K$ is constant,
and by \eqref{eq:potential} this constant is positive.
\end{proof}

\medskip
\subsection{Finite energy and constancy of the pressure}

\begin{prop}\label{prop:constP}
There is a constant $\lambda>0$ such that $P=n\lambda$ and
\begin{equation}\label{eq:homothetic}
                     \nabla_XW=\lambda X
\end{equation}
for every smooth vector field $X$ on $M$.
\end{prop}

\begin{proof}
\proofstep{1}{An energy estimate}
By Proposition~\ref{prop:constant}, $\cL(B)=0$ for every ball $B$.
Lemma~\ref{lem:pack-press} gives
\begin{equation}\label{eq:local-constant}
 s^p\sup_{B_s(z)}P\le C\big(\sup_{B_{2s}(z)}w\big)^{p-1}.
\end{equation}
At $z=o$ the bound $w\le C_u(1+r)^q$ from \eqref{eq:lower} and
$q(p-1)=p$ imply $\sup_M P<\infty$. Next we use $P\ge K/w$ and
\eqref{eq:pressure} in \eqref{eq:local-constant} and raise both
sides to the power $k$. With
$U_s=\sup_{B_s}u$, this yields
\begin{equation}\label{eq:exterior}
 s^{n-p}K^k U_s\,m(2s)^{p-1}\le C.
\end{equation}
This product controls both terms of the energy. Put
$\en=|\nabla u|^p+Ku^{p^*}$ and take a cut-off $0\leq\eta\leq1$
equal to one on $B_{s/2}$, supported in $B_s$ with
$|\nabla\eta|\leq C/s$. Testing \eqref{eq:pde} with $\eta u$
and using both terms of \eqref{eq:allp-proj-source} at radius
$s/2$ gives
\[
 \begin{aligned}
 \int_{B_{s/2}}\en
 &\leq 2\int_{B_s}\eta Ku^{p^*}
               -\int_{B_s}u\ip{A_p(\nabla u)}{\nabla\eta}\\
 &\leq C U_s\int_{B_s}\big(Ku^\sigma+s^{-1}|\nabla u|^{p-1}\big)\\
 &\leq C U_s s^{n-p}m(s/2)^{p-1}.
 \end{aligned}
\]
By \eqref{eq:growmin}, $m(s/2)\leq4^\alpha m(2s)$. Hence
\eqref{eq:exterior} bounds the last line independently of $s$.
Letting $s\to\infty$ yields
\begin{equation}\label{eq:const-ann}
                    \int_M\en\,d\mu<\infty .
\end{equation}

\proofstep{2}{The trace-free part of $\nabla W$}
Since $K$ is constant, the identity at the end of
Subsection~\ref{sec:field} reduces to
\[
       n(p-1)\cJ=\cB\nabla P\quad\text{on }\{\nabla w\ne0\}.
\]
The positive definiteness of $\cB$ implies
$\ip{\cJ}{\nabla P}\ge0$ there. On the critical set $\cJ=0$
almost everywhere. By Proposition~\ref{prop:pressure}, we may
use $\eta^2P$ as a test function in \eqref{eq:basic}. Thus
\[
 \begin{aligned}
     c_p\int_M\eta^2P w^{1-n}|E|^2
      &\le -\int_M\eta^2\ip{\cJ}{\nabla P}
             -2\int_M\eta P\ip{\cJ}{\nabla\eta}\\
      &\le 2\int_M|\eta| P w^{1-n}|E|\,|W|\,|\nabla\eta| .
 \end{aligned}
\]
By Young's inequality,
\begin{equation}\label{eq:const-en}
 \int\eta^2 P w^{1-n}|E|^2
 \le C\int|\nabla\eta|^2 P w^{1-n}|W|^2.
\end{equation}
On $R<r<2R$ with $R\ge1$, using \eqref{eq:P}, \eqref{eq:den} and the bounds on $P$ and $w$, we obtain
\[
 |W|^2\le C(wP)^{2/q}\le C_u R^2,\qquad
 P w^{1-n}=D w^{-n}\le C\en .
\]
We choose $\eta$ equal to one on $B_R$, supported in $B_{2R}$,
with $|\nabla\eta|\le C/R$. The right side of \eqref{eq:const-en}
is bounded by $C_u\int_{M\setminus B_R}\en\to0$.
Since $P\ge K/w>0$, we have $E=0$ almost everywhere. By
\eqref{eq:gradP} and connectedness, $P$ is constant.

Writing $P=n\lambda$ with $\lambda>0$, we obtain \eqref{eq:homothetic}
weakly. In local coordinates,
\[
      \partial_iW^j=\lambda\delta_i^j-\Gamma^j_{i\ell}W^\ell .
\]
The right hand side is continuous, so $W$ is $C^1$. Repeating
the argument shows that $W$ is smooth.
\end{proof}

\medskip
\subsection{Radial symmetry and the metric}

\begin{proof}[Completion of the proof of Theorem~\ref{thm:p}]
By Proposition~\ref{prop:constP}, $W$ is a smooth vector field
satisfying \eqref{eq:homothetic}.
Choose $x$ with $W(x)\ne0$ and let $\gamma$ be the unit speed
geodesic starting at $x$ with velocity $-W(x)/|W(x)|$.
Completeness gives its existence up to time $|W(x)|/\lambda$.
Along it, \eqref{eq:homothetic} gives
\[
 W(\gamma(t))=(\lambda t-|W(x)|)\dot\gamma(t).
\]
Thus $W$ has a zero $x_0$. On any minimizing geodesic $\xi$
from $x_0$ to any other point, parametrized by arc length, the same
equation yields
\[
 W(\xi(t))=\lambda t\dot\xi(t).
\]
In particular, this zero is unique.

Inverting $A_p$ on a unit speed minimizing segment from $x_0$
gives
\[
 (w\circ\xi)'(t)=(\lambda t)^{1/(p-1)} .
\]
Integrating up to $t=d(x_0,x)$, we obtain
\[
 w(x)=w(x_0)+\frac{\lambda^{1/(p-1)}}{q}\,d(x_0,x)^q .
\]
It follows that $u$ is radial about $x_0$ and attains its maximum
only at $x_0$. Up to this point we have not used the smoothness
of the distance function.

Put $r=d(x_0,\cdot)$. The formula for $W$ along each minimizing
segment implies $|W|=\lambda r$. Thus $r$ is smooth off $x_0$.
Differentiating and using \eqref{eq:homothetic} gives
\[
 \nabla r=\frac{W}{\lambda r},\qquad
 \nabla^2r=\frac1r(g-dr\otimes dr).
\]
The outward unit gradient flow consists of geodesics. It exists
between any two positive radii by compactness of the intervening
closed annulus, and it identifies each small normal sphere diffeomorphically
with every larger sphere. In a normal ball the flow is radial.
Uniqueness of geodesics therefore identifies the flow coordinates
with the exponential map and shows that $x_0$ is a pole. In the resulting polar coordinates write $g=dr^2+g_r$.
The Hessian formula gives
\[
 \partial_r g_r=\frac{2}{r}g_r,\qquad
 \partial_r\big(r^{-2}g_r\big)=0 .
\]
Thus $r^{-2}g_r$ is independent of $r$. Its limit at the center is the
standard unit sphere metric in $T_{x_0}M$. This proves the global
isometry.

It remains to identify the constants. By \eqref{eq:pressure}
and the radial formula, $u=(a+br^q)^{-k}$ with
\[
 a=k^{-1/q}w(x_0),\qquad
 b=\frac{\lambda^{1/(p-1)}}{q k^{1/q}}.
\]
At the center $\nabla w=0$, so evaluating $P=n\lambda$ there gives
\[
 K=n\lambda w(x_0)=n\alpha^{p-1}ab^{p-1}.
\]
This proves Theorem~\ref{thm:p}.
\end{proof}

As a consequence of the classification, we obtain the following
energy identity. We denote by $\mathrm B$ the Euler beta function
and by $|\mathbb S^{n-1}|$ the area of the Euclidean unit sphere.

\begin{cor}\label{cor:energy}
Under the assumptions of Theorem~\ref{thm:p}, we have
\[
 \int_M|\nabla u|^p\,d\mu=\int_M K u^{p^*}\,d\mu
   =\frac{|\mathbb S^{n-1}|}{q}
      (n\alpha^{p-1})^{n/p} K_0^{1-n/p}
      \mathrm B\left(\frac nq,\frac np\right).
\]
\end{cor}

\begin{proof}
By Theorem~\ref{thm:p}, in Euclidean coordinates centered at $x_0$
we have $u=(a+br^q)^{-k}$ and
\[
    -r^{n-1}|u'|^{p-2}u'=(\alpha b)^{p-1}r^n(a+br^q)^{-n/q}.
\]
This flux vanishes at zero and stays bounded at infinity. Since
$u\to0$ at infinity, multiplication of the radial equation by $u$
and integration by parts give the first equality. Setting $y=br^q/a$
and using $kp^*=n$, we obtain
\[
   \int_M K u^{p^*}\,d\mu
     =\frac{K_0|\mathbb S^{n-1}|}{q}\,
        a^{-n/p}b^{-n/q}\int_0^\infty
                      \frac{y^{n/q-1}}{(1+y)^n}\,dy .
\]
The conclusion follows from $K_0=n\alpha^{p-1}ab^{p-1}$.
\end{proof}

\medskip
\subsection*{Use of generative AI}
ChatGPT was used to assist in developing and checking the arguments
and in preparing the manuscript.

\end{document}